\documentclass[11pt,letterpaper]{article}

\usepackage[margin=1in]{geometry}
\usepackage{amsmath,amssymb,amsthm,mathtools,mathrsfs}
\usepackage{booktabs,enumitem,microtype,placeins,needspace}
\usepackage{float}
\usepackage[hidelinks]{hyperref}

\numberwithin{equation}{section}
\theoremstyle{plain}
\newtheorem{theorem}{Theorem}[section]
\newtheorem{lemma}[theorem]{Lemma}
\newtheorem{proposition}[theorem]{Proposition}
\newtheorem{corollary}[theorem]{Corollary}

\theoremstyle{remark}
\newtheorem{remark}[theorem]{Remark}

\floatstyle{ruled}
\newfloat{algorithm}{htbp}{loa}
\floatname{algorithm}{Algorithm}

\newenvironment{keywords}{\par\smallskip\noindent\textbf{Keywords: }\ignorespaces}{\par}
\newenvironment{MSCcodes}{\par\smallskip\noindent\textbf{Mathematics Subject Classification: }\ignorespaces}{\par\medskip}
\allowdisplaybreaks[1]
\newcommand{\R}{\mathbb R}
\newcommand{\C}{\mathbb C}

\newcommand{\Sone}{\mathbb S^1}
\newcommand{\ii}{\mathrm i}
\newcommand{\dd}{\,\mathrm d}
\newcommand{\G}{\Gamma}
\newcommand{\Om}{\Omega}

\newcommand{\lam}{\lambda}
\newcommand{\nuo}{\nu_0}
\newcommand{\tauo}{\tau_0}

\newcommand{\norm}[1]{\lVert#1\rVert}

\title{Hann-Focused Shape and Robin Impedance Reconstruction from Single-Frequency Far-Field Data}
\author{Deyue Zhang \and Huaian Diao \and Weisheng Zhou}
\date{\small School of Mathematics, Jilin University, Changchun 130012, China}

\begin{document}
\maketitle
\begin{abstract}
We develop Hann-FIRE (Hann-Focused Imaging and Robin Impedance
Estimation) to recover a convex obstacle and its spatially varying
real or complex Robin impedance from one noisy, coherent plane-wave
far-field matrix at a fixed wavenumber, with discrete full-aperture
grids for incidence and reception. Hann weights combine the measured
columns to approximate the far-field patterns for directional
Hann--Herglotz illumination. Tangential localization and quadratic
tapering at grazing motivate a two-sided
auxiliary far-field template derived from the Robin half-plane problem.
For a fixed convex $C^{2,\alpha}$ boundary and uniformly dissipative
$W^{1,\infty}$ impedance with wavenumber-independent bounds, we prove
absolute and relative $L^2(\mathbb S^1)$ errors of $O(k^{-9/14})$ and
$O(k^{-1/7})$ for the tangent approximation as $k\to\infty$, uniformly
for bounded scaled normal defocus with true-normal alignment. The
displacement phase yields a conditional local position bound with an
$O(k^{-8/7})$ model-error contribution. Antipodal receiving pairs yield
local impedance estimates. We track the errors through Fourier
boundary fitting, local circle corrections and periodic impedance
spline fitting.
\end{abstract}
\begin{keywords}
inverse acoustic scattering, single-frequency far-field data,
Hann--Herglotz illumination, Robin impedance, high-frequency analysis, boundary reconstruction
\end{keywords}
\begin{MSCcodes}
35R30, 35J05, 35P25, 78A45
\end{MSCcodes}
\section{Introduction}\label{sec:intro}
We consider the simultaneous reconstruction of an obstacle boundary
and its impedance from acoustic far-field measurements.
Let $D\subset\R^2$ be a nonempty bounded open convex obstacle with boundary
$\Gamma=\partial D\in C^{2,\alpha}$, where $0<\alpha\le1$ is fixed, and
exterior $\Omega=\R^2\setminus\overline D$. The unit normal $\nu$ points
into $\Omega$, and $\lambda:\Gamma\to\C$ is the Robin impedance. At
wavenumber $k>0$, the incident plane waves have propagation direction
$d\in\Sone=\{d\in\R^2:|d|=1\}$:
\begin{equation}\label{eq:entire-incident}
 u^i(x,d)=e^{\ii kx\cdot d},\qquad (\Delta+k^2)u^i=0\quad\text{in }\R^2.
\end{equation}
The direct problem also allows any entire Helmholtz solution
$u^i\in C^\infty(\R^2;\C)$, including superpositions of these waves.
The total field $u=u^i+u^s$ satisfies
\begin{align}
 \Delta u+k^2u&=0\quad\text{in }\Omega,\label{eq:forward}\\
 \partial_\nu u+\ii k\lambda u&=0\quad\text{on }\Gamma,\label{eq:boundary-condition}\\
 \partial_r u^s-\ii k u^s
&=o(r^{-1/2})\quad(r\to\infty),\label{eq:sommerfeld}
\end{align}
where $r=|x|$ and the radiation condition is uniform in direction.
The direct problem determines $u^s$ from $D$, $\lambda$, and $u^i$;
it is well posed under the impedance assumptions in
Section~\ref{sec:setup} \cite{cakoni2014,ColtonKress2019}.
For the plane wave in \eqref{eq:entire-incident}, the radiating scattered
field has the expansion
\begin{equation}\label{eq:farconvention}
 u^s(x,d)=\frac{e^{\ii k|x|}}{\sqrt{|x|}}
 \left(u^\infty(\widehat x,d)+O(|x|^{-1})\right),
 \qquad\widehat x=x/|x|.
\end{equation}
The coefficient $u^\infty(\widehat x,d)$ is the far-field pattern
in receiving direction $\widehat x$. The expansion holds at fixed $k$, uniformly in $\widehat x$.

At a fixed wavenumber $k>0$, we measure the complex far-field pattern
$u^\infty(\widehat x,d)$ on two discrete full-aperture grids.
The incident directions $d_m\in\Sone$, $m=1,\ldots,M$, index the columns,
and the receiving directions $\widehat x_\ell\in\Sone$, $\ell=1,\ldots,N$,
index the rows. The sampled forward map gives the ideal matrix
\[
 \mathsf M^{\rm exact}:=\mathcal F_{k;N,M}(D,\lambda)
 =\bigl(u^\infty(\widehat x_\ell,d_m;D,\lambda,k)\bigr)_{
 1\le\ell\le N,\;1\le m\le M}
 \in\C^{N\times M}.
\]
In the presence of measurement errors, the measured far-field
matrix takes the form
\begin{equation}\label{eq:inverse-data}
 \mathsf M^{\rm meas}
 =\mathsf M^{\rm exact}+\mathsf E^{\rm meas},
\end{equation}
where $\mathsf E^{\rm meas}\in\C^{N\times M}$ denotes the unknown
measurement error matrix. The inverse problem is to recover
the obstacle $D$ and its impedance $\lambda$ from the measured
matrix $\mathsf M^{\rm meas}$. The impedance assumptions and the
relative matrix-noise bound are given in Section~\ref{subsec:direct}.

Let $p\in\R^2$ be a trial boundary point and $\mu\in\Sone$ a trial outward
unit normal. The Hann-focused incident wave is the Herglotz superposition
\cite{ColtonKress2001}
\begin{equation}\label{eq:misfocused}
 u^i_{k;p,\mu}(x)=\frac2\pi\int_{\mathbb S^1}
 (-d\cdot\mu)_+^2e^{\ii k d\cdot(x-p)}\dd s(d).
\end{equation}
Here $t_+=\max\{t,0\}$ and $\dd s(d)$ is arclength measure on $\Sone$,
with total mass $2\pi$. The incident semicircle $d\cdot\mu<0$ is
centered at $-\mu$, and the phases agree at $p$, where
$u^i_{k;p,\mu}(p)=1$. The angular weight on this semicircle is a centered
Hann taper. This raised-cosine window is used for sidelobe control in
signal processing and for apodization in ultrasound arrays
\cite{Harris1978,HeEtAl2015}.

For each trial pair $(p,\mu)$, discretizing \eqref{eq:misfocused}
gives the complex weights used to combine the columns of
$\mathsf M^{\rm meas}$. Proposition~\ref{prop:coherent-synthesis}
relates the resulting column to the sampled far field for continuous
Hann incidence.

At a boundary point $y_0\in\Gamma$ with $p=y_0$ and $\mu=\nu(y_0)$,
the selected directions approach the tangent line from the exterior
half-plane. The Hann taper vanishes quadratically at grazing. On the
tangent line the incident trace has a wavelength-scale main lobe and
tails that decay faster than with uniform weighting on the same
semicircle (Proposition~\ref{prop:hann-localization}). Along a short arc
near $y_0$, the distance from the boundary to its tangent is bounded by
a constant times the squared tangential distance, and the impedance
varies little. This motivates a Robin half-plane model
with the impedance fixed at $\lambda(y_0)$. Section~\ref{sec:models}
estimates the error of its far-field template for the curved obstacle.
For a focus $p=y_0+s\nu(y_0)$, the tangent template of
Theorem~\ref{thm:uniform-defocus} has the known translation factor
$e^{-\ii k\widehat x\cdot p}$. After its removal, the reflected branch
on $a=\widehat x\cdot\nu(y_0)>0$ carries the phase $e^{2\ii aks}$.
The branch on $a<0$ provides a reference independent of $s$ and
of the impedance parameter.

Hann-FIRE uses scans of the synthesized data to initialize the trial points
$p$ and normals $\mu$. In each tangent-template fit, variable projection
\cite{GolubPereyra1973,GolubPereyra2003} estimates the normal displacement
using the data column synthesized at the current $(p,\mu)$. After the
geometry is updated, the next fit uses a column synthesized at the
updated pair. A local circle model incorporates curvature at selected
points before the final synthesis.
At exact focus in the tangent model, pairing the reflected branch
with its antipodal reference cancels the common complex scale and
gives a local relation for the impedance. A periodic spline combines
the resulting local estimates into the recovered profile. All these
updates use the same measured matrix and explicit local responses.

\subsection{Related work and contributions}
The boundary and Robin impedance of a planar obstacle have been
reconstructed from plane-wave far fields by regularized Newton iteration
\cite{KressRundell2001} and nonlinear boundary integral equations
\cite{KressRundell2018}. For real Robin impedances, fixed-wavenumber
examples have been reported for a hybrid method using one incident wave
\cite{Serranho2006} and for alternating shape and impedance updates
using four incident directions \cite{HeKindermannSini2009}. For
mixed Dirichlet--Robin obstacles, pointwise formulas for the boundary,
the boundary partition and the coating impedance have been derived
from continuous far-field data
\cite{NakamuraSini2007,LiuNakamuraSini2007}.

For a prescribed geometry, electromagnetic far fields have been used
to determine the essential supremum of the coating impedance on a
partially coated conductor \cite{CakoniColton2004}. Logarithmic
stability has been proved for the impedance of a partially coated
acoustic obstacle from the far field for one incident wave \cite{Sincich2006},
and impedance recovery on a flat boundary has been studied in
\cite{GodinVainberg2010}. Scattering supports have been imaged by direct
sampling of plane-wave far fields \cite{LiZou2013}, and obstacle
boundaries have been recovered by direct imaging of near fields
under localized illumination \cite{ZhangBaiChangGuo2026}.

Frequency continuation has been used to recover sound-soft boundaries
from plane-wave far fields \cite{BorgesGreengard2015} and to fit shape
and Robin impedance jointly to exterior receiver data from multiple
incident directions and frequencies \cite{BorgesRachh2022}.
For penetrable dissipative obstacles,
shape and acoustic medium parameters have been estimated from
multifrequency receiver data using a curvature-dependent effective
impedance model \cite{AskhamBorges2024}. High-frequency asymptotics have
also been used to study recovery of both the boundary and its boundary
condition from multifrequency point-source near-field backscattering
under convexity assumptions \cite{LiLiu2026}, and from multifrequency
far-field backscattering for strictly convex obstacles \cite{LiLiuShi2025}.
Numerical-asymptotic boundary integral methods and wavenumber-explicit
estimates address high-frequency forward scattering
\cite{ChandlerWildeGrahamLangdonSpence2012,Spence2014,BaskinSpenceWunsch2016}.

In this work, the data consist of one noisy plane-wave far-field matrix
$\mathsf M^{\rm meas}$ acquired at a fixed wavenumber with discrete
full-aperture incidence and reception. We use Hann weights to synthesize
far-field columns for illuminations localized at different trial
points and oriented by their trial normals. For a convex obstacle
with spatially varying Robin impedance, Hann-FIRE uses these columns
in local tangent and circle fits for the boundary and in an antipodal
receiving-pair fit for the impedance on the reconstructed boundary.

The main contributions of this work can be summarized as follows.
\begin{itemize}
\item Proposition~\ref{prop:coherent-synthesis} shows that
$\mathsf M^{\rm exact}\boldsymbol\alpha_{\rm syn}(p,\mu)$ gives
the exact far-field samples for the finite superposition.
Equation~\eqref{eq:setup-synthesized-error-decomposition} separates
incident-angle quadrature from measurement error in the corresponding
measured column. The Hann taper gives both tangential localization
and the endpoint decay used in the far-field comparison.

\item We construct a two-sided auxiliary far-field template on the
receiving circle from the Fourier solution of the tangent Robin
half-plane problem. We compare it with the physical far field of the
curved obstacle for continuous Hann illumination. For the convex
obstacle class above and the impedance bounds \eqref{eq:admissible},
we prove absolute and template-relative $L^2(\mathbb S^1)$ errors of
$O(k^{-9/14})$ and $O(k^{-1/7})$, respectively, as $k\to\infty$.
The bounds are uniform over bounded scaled normal defocus under
true-normal alignment
(Theorems~\ref{thm:physical-consistency} and~\ref{thm:uniform-defocus}).
The proof transfers a truncated layer density to the curved boundary.
Maue regularization and Hann endpoint estimates control the Robin
residual, and a dissipative energy estimate controls the physical
far-field error. The geometric class permits vanishing curvature.

\item After dephasing, the tangent template provides an impedance-independent
reference on one receiving semicircle. The other semicircle carries
the displacement phase and the local Robin factor. Starting from
the scans, Hann-FIRE fits normal displacement by variable projection
with the local impedance parameter as an auxiliary unknown. A circle correction
incorporates curvature at selected nodes. We then re-synthesize on
the corrected geometry and use the antipodal identity to estimate
impedance. This identity cancels the common complex scale in the
correctly focused template.
Section~\ref{sec:inverse} quantifies the propagation of model,
measurement, angular sampling, and fitting errors to the boundary
and impedance estimates. The conditional local position bound includes an
$O(k^{-8/7})$ model-error contribution
(Corollary~\ref{cor:vp-frequency}).
\end{itemize}

Section~\ref{sec:setup} specifies the grids and impedance bounds,
derives the Hann trace and gives the synthesis error estimates.
Section~\ref{sec:models} derives and analyzes the local scattering
responses. Section~\ref{sec:algorithm} presents the algorithm, and
Section~\ref{sec:inverse} gives the reconstruction error estimates.
Section~\ref{sec:conclusion} concludes the paper.

\section{Discrete inverse problem and Hann synthesis}\label{sec:setup}
\subsection{Discrete data and admissible impedance}\label{subsec:direct}\label{subsec:inverse}
For the obstacle class of Section~\ref{sec:intro}, the impedance satisfies
\begin{equation}\label{eq:admissible}
 \lambda\in W^{1,\infty}(\Gamma;\C),\qquad
 \Re\lambda\ge\lambda_*>0,\qquad
 \|\lambda\|_\infty\le\Lambda,\qquad
 \|\lambda\|_{W^{1,\infty}}\le C_\lambda.
\end{equation}
The pointwise impedance prior used for local constant-impedance models
and numerical fits is
\begin{equation}\label{eq:Klambda}
 \mathcal A_\lambda=\{\lambda\in\C:\Re\lambda\ge\lambda_*,\ |\lambda|\le\Lambda\}.
\end{equation}
The obstacle and these bounds are independent of $k\ge k_0>0$.
We write $\mathbb T=\R/(2\pi\mathbb Z)$.

For the sampled forward map underlying \eqref{eq:inverse-data},
we use uniform grids with global angles
$\theta_m=2\pi(m-1)/M$ and $\varphi_\ell=2\pi(\ell-1)/N$, so
\[
 d_m=(\cos\theta_m,\sin\theta_m),
 \qquad
 \widehat x_\ell=(\cos\varphi_\ell,\sin\varphi_\ell).
\]
We assume that $N$ is even. For the explicit Hann moment identities
below we use even incident grids with $M\ge6$.
The antipodal receiving index is
\[
 \bar\ell=1+\bigl((\ell-1+N/2)\bmod N\bigr),
 \qquad \widehat x_{\bar\ell}=-\widehat x_\ell.
\]
Assume the relative Frobenius-norm bound
\begin{equation}\label{eq:setup-relative-matrix-noise}
 \|\mathsf E^{\rm meas}\|_{\rm F}
 \le\delta\|\mathsf M^{\rm exact}\|_{\rm F},
 \qquad 0\le\delta<1,
\end{equation}
where $\|\cdot\|_{\rm F}$ denotes the Frobenius norm.
If $\|\mathsf M^{\rm exact}\|_{\rm F}>0$, define
$\rho_{\rm mat}=\|\mathsf E^{\rm meas}\|_{\rm F}/
\|\mathsf M^{\rm exact}\|_{\rm F}\le\delta$; otherwise the
perturbation is zero and we set $\rho_{\rm mat}=0$.
Define the computable reference noise scale
\[
 d_\delta=\frac{\delta\|\mathsf M^{\rm meas}\|_{\rm F}}{\sqrt M}.
\]
For vectors, $\|\cdot\|_2$ denotes the Euclidean norm, and the sampled
far-field norm is $\|v\|_N=\sqrt{2\pi/N}\,\|v\|_2$.
For continuous far fields, $\|\cdot\|_2$ denotes the
$L^2(\mathbb S^1)$ norm. For boundary functions it denotes
$L^2(\Gamma)$. The integration set is stated explicitly in the main
residual-to-far-field estimate.

\subsection{Hann-focused illumination and its analytical properties}\label{subsec:hann-profile}
At a comparison point $y_0\in\Gamma$, set
$\nu_0=\nu(y_0)$ and $\lambda_0=\lambda(y_0)$. Choose a unit tangent
$\tau_0\perp\nu_0$ at $y_0$ and use the coordinates
\begin{equation}\label{eq:coords}
 s=(x-y_0)\cdot\tau_0,\qquad n=(x-y_0)\cdot\nu_0.
\end{equation}
Convexity gives $\Gamma\subset\{n\le0\}$. The synthesis uses a trial
pair $(p,\mu)$, and the analysis compares it with $(y_0,\nu_0)$.
For $(p,\mu)=(y_0,\nu_0)$, parameterize the incident semicircle by
$d=\sin\theta\,\tau_0-\cos\theta\,\nu_0$. Then \eqref{eq:misfocused}
becomes
\begin{equation}\label{eq:hann}
 u^i_{k;y_0,\nu_0}(s,n)=\frac2\pi\int_{-\pi/2}^{\pi/2}
 \cos^2\theta\,e^{\ii k(s\sin\theta-n\cos\theta)}\dd\theta.
\end{equation}
The Hann field is an entire Helmholtz solution by differentiation
under the plane-wave integral.

The trace of \eqref{eq:hann} at $n=0$ fixes the tangential scale used
in the local comparison.
\begin{proposition}\label{prop:hann-localization}
Let $s$ be the tangent coordinate in \eqref{eq:coords}, and let $J_1$
be the Bessel function of the first kind of order one. The trace of
\eqref{eq:hann} on $n=0$ is
\begin{equation}\label{eq:hann-tangential-profile}
 f_k(s):=u^i_{k;y_0,\nu_0}(s,0)
 =\frac2\pi\int_{-1}^{1}\sqrt{1-\eta^2}\,e^{\ii ks\eta}\dd\eta
 =\begin{cases}
     2J_1(ks)/(ks),&s\ne0,\\
     1,&s=0.
   \end{cases}
\end{equation}
For a constant $C$ independent of $k$ and $L$,
\begin{equation}\label{eq:hann-tangent-localization}
 \begin{aligned}
  |f_k(s)|&\le C(1+k|s|)^{-3/2} && (s\in\R),\\
  \frac{\displaystyle\int_{|s|>L/k}|f_k(s)|^2\dd s}
       {\displaystyle\int_{\R}|f_k(s)|^2\dd s}
       &\le C(1+L)^{-2} && (L\ge1).
 \end{aligned}
\end{equation}
\end{proposition}
\begin{proof}
Setting $n=0$ in \eqref{eq:hann} and substituting $\eta=\sin\theta$
gives the integral in \eqref{eq:hann-tangential-profile}. The Poisson
formula gives the Bessel quotient, and the integral is one at $s=0$.
Let $t=ks$ and $F(t)=2J_1(t)/t$ with $F(0)=1$. Continuity near
zero and the large-argument bound $J_1(t)=O(|t|^{-1/2})$
\cite[Sections 10.9 and 10.17]{DLMF} give
\[
 f_k(s)=F(ks),\qquad |F(t)|\le C(1+|t|)^{-3/2}.
\]
With $c_0=\int_{\R}|F(t)|^2\dd t\in(0,\infty)$, the change of variables
$t=ks$ gives
\[
 \int_{\R}|f_k(s)|^2\dd s=\frac{c_0}{k},\qquad
 \int_{|s|>L/k}|f_k(s)|^2\dd s
 =\frac{1}{k}\int_{|t|>L}|F(t)|^2\dd t
 \le \frac{C}{k}(1+L)^{-2}.
\]
Dividing the squared tail norm by $c_0/k$ gives
\eqref{eq:hann-tangent-localization}.
\end{proof}

With normalized uniform weights on the same semicircle, the
tangential profile is $J_0(ks)$, with envelope $O((1+k|s|)^{-1/2})$
\cite[Sections 10.9 and 10.17]{DLMF}. The Hann taper gives faster
tangential decay and vanishes quadratically at grazing.

\subsection{Coherent synthesis and discretization errors}\label{subsec:synthesis}
By linearity of the scattering problem, the scattered field and
far-field pattern for \eqref{eq:misfocused} are
\[
 U^s(x;p,\mu)
 =\frac2\pi\int_{\mathbb S^1}u^s(x,d)
 (-d\cdot\mu)_+^2e^{-\ii k d\cdot p}\dd s(d)
\]
and
\[
 U(\widehat x;p,\mu)
 =\frac2\pi\int_{\mathbb S^1}u^\infty(\widehat x,d)
 (-d\cdot\mu)_+^2e^{-\ii k d\cdot p}\dd s(d).
\]
For $(p,\mu)=(y_0,\nu_0)$, we write $U^s(x)$ and $U(\widehat x)$.

To discretize \eqref{eq:misfocused}, set
\begin{equation}\label{eq:discreteweights}
 w_m(\mu)=\frac{(-d_m\cdot\mu)_+^2}
 {\sum_{j=1}^M(-d_j\cdot\mu)_+^2},
 \qquad
 \alpha_m(p,\mu)=w_m(\mu)e^{-\ii k d_m\cdot p},
\end{equation}
provided the denominator is nonzero. Let
$\boldsymbol\alpha_{\rm syn}(p,\mu)=(\alpha_m(p,\mu))_{m=1}^M$ and
$w(\mu)=(w_m(\mu))_{m=1}^M$. The discrete incident field
\[
 u^i_M(x;p,\mu)=\sum_{m=1}^M\alpha_m(p,\mu)e^{\ii k d_m\cdot x}
\]
satisfies $u^i_M(p;p,\mu)=1$ because the weights sum to one.
Let $U_M(\widehat x;p,\mu)$ be its far-field pattern, and set
\[
 \begin{aligned}
 \mathbf U_N(p,\mu)
 &=\bigl(U(\widehat x_\ell;p,\mu)\bigr)_{\ell=1}^N,\\
 \mathbf e^{\rm ang}_{M,N}(p,\mu)
 &=\bigl(U_M(\widehat x_\ell;p,\mu)-U(\widehat x_\ell;p,\mu)\bigr)_{\ell=1}^N,\\
 \mathbf e^{\rm syn}_N(p,\mu)
 &=\mathsf E^{\rm meas}\boldsymbol\alpha_{\rm syn}(p,\mu).
 \end{aligned}
\]

\begin{proposition}\label{prop:coherent-synthesis}
For the weights in \eqref{eq:discreteweights}, the far-field pattern
for the finite plane-wave superposition is
\begin{equation}\label{eq:finite-synthesis-field}
 U_M(\widehat x;p,\mu)
 =\sum_{m=1}^M\alpha_m(p,\mu)u^\infty(\widehat x,d_m).
\end{equation}
Its exact samples form the column
$\mathsf M^{\rm exact}\boldsymbol\alpha_{\rm syn}(p,\mu)$.
The synthesized far-field data column
\begin{equation}\label{eq:discretesynthesis}
 \mathbf U_N^{\rm meas}(p,\mu)
 :=\mathsf M^{\rm meas}\boldsymbol\alpha_{\rm syn}(p,\mu)
\end{equation}
satisfies
\begin{equation}\label{eq:setup-synthesized-error-decomposition}
 \mathbf U_N^{\rm meas}(p,\mu)
 =\mathbf U_N(p,\mu)+\mathbf e^{\rm ang}_{M,N}(p,\mu)
                      +\mathbf e^{\rm syn}_N(p,\mu).
\end{equation}
The measurement term obeys
\begin{equation}\label{eq:error-synthesis}
 \|\mathsf E^{\rm meas}\boldsymbol\alpha_{\rm syn}(p,\mu)\|_N
 \le \sqrt{2\pi/N}\,\|\mathsf E^{\rm meas}\|_{\rm F}\|w(\mu)\|_2.
\end{equation}
On an even uniform incident grid with $M\ge6$,
$\sum_m(-d_m\cdot\mu)_+^2=M/4$ and
$\sum_m(-d_m\cdot\mu)_+^4=3M/16$. Consequently,
\begin{equation}\label{eq:error-raw-matrix-budget}
 \|\mathsf E^{\rm meas}\boldsymbol\alpha_{\rm syn}(p,\mu)\|_N
 \le e_{\rm mat}:=\sqrt{\frac{6\pi}{MN}}\,\|\mathsf E^{\rm meas}\|_{\rm F}
 =\rho_{\rm mat}\sqrt{\frac{6\pi}{MN}}\,\|\mathsf M^{\rm exact}\|_{\rm F}.
\end{equation}
Moreover, $e_{\rm mat}\le\sqrt{6\pi/N}\,d_\delta/(1-\delta)$.
\end{proposition}
\begin{proof}
Linearity gives \eqref{eq:finite-synthesis-field}. Sampling it and
adding the perturbation column gives
\eqref{eq:setup-synthesized-error-decomposition}.
Since $\|\boldsymbol\alpha_{\rm syn}(p,\mu)\|_2=\|w(\mu)\|_2$,
the Frobenius bound for the matrix--vector product gives
\eqref{eq:error-synthesis}.
Antipodal pairing halves the sums of $(d_m\cdot\mu)^2$ and
$(d_m\cdot\mu)^4$. The angular averages of these powers are $1/2$
and $3/8$ because their harmonics of orders two and four average to
zero on the incident grid. Thus $\|w(\mu)\|_2=\sqrt{3/M}$.
Substitution gives \eqref{eq:error-raw-matrix-budget}. By the reverse
triangle inequality and \eqref{eq:setup-relative-matrix-noise},
$(1-\delta)\|\mathsf M^{\rm exact}\|_{\rm F}
\le\|\mathsf M^{\rm meas}\|_{\rm F}$. Applying the same noise bound
in $e_{\rm mat}$ gives the estimate in terms of $d_\delta$.
\end{proof}

Stacking columns from $J$ trial pairs $(p_j,\mu_j)$ gives the
synthesized far-field matrix
\begin{equation}\label{eq:synthesized-matrix}
 \bigl[\mathbf U_N^{\rm meas}(p_j,\mu_j)\bigr]_{j=0}^{J-1}
 =\mathsf M^{\rm meas}
 \bigl[\boldsymbol\alpha_{\rm syn}(p_j,\mu_j)\bigr]_{j=0}^{J-1}
 \in\C^{N\times J}.
\end{equation}
The incident-angle quadrature term $\mathbf e^{\rm ang}_{M,N}$ in
\eqref{eq:setup-synthesized-error-decomposition} is the difference
between the samples of $U_M$ and those of $U$ at the same receiving
directions. Every column in \eqref{eq:synthesized-matrix} uses the
same noisy matrix, so the terms $\mathbf e^{\rm syn}_N$ share the
same matrix perturbation. The synthesized columns are the inputs to
the scans and fits of Section~\ref{sec:algorithm}.
Section~\ref{sec:models} compares the continuous far-field pattern
$U$ with the local templates.

\Needspace{6\baselineskip}
\section{Local scattering models and high-frequency approximation}\label{sec:models}
The tangential localization in Proposition~\ref{prop:hann-localization}
motivates replacing the boundary near $y_0$ by its tangent line and
freezing the impedance at $\lambda(y_0)$. We derive the resulting
half-plane template and compare it with the continuous far field $U$
for correct focus and bounded scaled normal defocus. We then derive
the local circle response and its comparison estimate.

\subsection{Exact tangent half-plane response}
We introduce the standard single- and double-layer potentials
\cite{ColtonKress2019}
\begin{align*}
	(\mathcal S_k^\Gamma\psi)(x)
	=\int_\Gamma\Phi_k(x,y)\psi(y)\,ds_y,\quad
	(\mathcal D_k^\Gamma\varphi)(x)
	=\int_\Gamma\partial_{\nu(y)}\Phi_k(x,y)\varphi(y)\,ds_y,
	\quad x\in\Omega,
\end{align*}
where $\varphi,\psi$ are boundary densities, and  
$\Phi_k(x,y)=\frac{\ii}{4}H_0^{(1)}(k|x-y|)$ is 
the outgoing free-space fundamental solution.
At $y_0\in\Gamma$, let $T_0=\{y_0+s\tau_0:s\in\R\}$ be the
supporting tangent line and let $H_+=\{n>0\}$ in the coordinates
\eqref{eq:coords}. Freeze the impedance at $\lambda_0=\lambda(y_0)$.
Write $u^i=u^i_{k;y_0,\nu_0}$ for the incident field in \eqref{eq:hann}.
The physical reflected field $w^+$ solves
\begin{equation}\label{eq:robin-half-plane}
 \begin{aligned}
  (\Delta+k^2)w^+&=0 &&(n>0),\\
  (\partial_n+\ii k\lambda_0)(u^i+w^+)&=0 &&(n=0^+).
 \end{aligned}
\end{equation}
We use the Fourier convention
\[
 \widehat q(\xi)=\int_{\R}q(s)e^{-\ii s\xi}\dd s,\qquad
 q(s)=\frac1{2\pi}\int_{\R}\widehat q(\xi)e^{\ii s\xi}\dd\xi.
\]
The outgoing angular-spectrum condition is
\begin{equation}\label{eq:outgoing-half-plane}
 \widehat w^+(\xi,n)=c(\xi)e^{\ii\kappa(\xi)n},\qquad
 c\in L^2(\R),\qquad \kappa(\xi)=\sqrt{k^2-\xi^2},\qquad n>0,
\end{equation}
where $\kappa$ is positive for $|\xi|<k$, positive imaginary for
$|\xi|>k$, and zero for $|\xi|=k$.
Set $q(s)=f_k(s)+w^+(s,0^+)$ with $f_k$ from
\eqref{eq:hann-tangential-profile}. For comparison with obstacle data
on the full receiving circle, use this trace in the auxiliary potential
\begin{equation}\label{eq:flat-auxiliary-potential}
 w^{\rm aux}=\mathcal T_{k,\lambda_0}^{\mathrm{flat}}q
 :=(\mathcal D_k^{T_0}+\ii k\lambda_0\mathcal S_k^{T_0})q,
 \qquad x\notin T_0.
\end{equation}
The flat layers use the free-space fundamental solution and source
normal $\nu_0$. Their multipliers are given in equation~\eqref{eq:flatoperators}.

\begin{lemma}\label{lem:density}
Let $w^+$ satisfy \eqref{eq:robin-half-plane} and
\eqref{eq:outgoing-half-plane}. The trace $q$ in
\eqref{eq:flat-auxiliary-potential} is
\begin{equation}\label{eq:qR-trace}
 q(s)=f_k(s)+w^+(s,0^+)
 =\frac8\pi\int_0^{\pi/2}
 \frac{\cos^3\theta}{\cos\theta+\lambda_0}
 \cos(ks\sin\theta)\dd\theta.
\end{equation}
For $\xi\in\R$, the Fourier transforms are
\begin{equation}\label{eq:fh}
 \widehat f_k(\xi)=
 \begin{cases}
  4\kappa(\xi)/k^2,&|\xi|<k,\\
  0,&|\xi|\ge k,
 \end{cases}
\end{equation}
and
\begin{equation}\label{eq:qR}
 \widehat q(\xi)=
 \begin{cases}
  \displaystyle\frac8k\frac{1-(\xi/k)^2}
  {\sqrt{1-(\xi/k)^2}+\lambda_0},&|\xi|<k,\\
  0,&|\xi|\ge k.
 \end{cases}
\end{equation}
The auxiliary potential in \eqref{eq:flat-auxiliary-potential} satisfies
\begin{equation}\label{eq:exactflat}
 w^{\rm aux}(s,n)=
 \begin{cases}
  w^+(s,n),&n>0,\\
  -u^i_{k;y_0,\nu_0}(s,n),&n<0.
 \end{cases}
\end{equation}
\end{lemma}
\begin{proof}
The substitution $\xi=k\sin\theta$ in \eqref{eq:hann} gives
\eqref{eq:fh} and
\[
 \widehat{u^i}(\xi,n)=
 \begin{cases}
  \widehat f_k(\xi)e^{-\ii\kappa n},&|\xi|<k,\\
  0,&|\xi|\ge k.
 \end{cases}
\]
The Robin condition \eqref{eq:robin-half-plane} applied to
\eqref{eq:outgoing-half-plane} gives, for almost every $\xi\in\R$,
\[
 \begin{aligned}
 (\kappa+k\lambda_0)c&=(\kappa-k\lambda_0)\widehat f_k,
 &\Re(\kappa+k\lambda_0)&\ge k\lambda_*>0,\\
 \widehat q&=\widehat f_k+c
 =\frac{2\kappa\widehat f_k}{\kappa+k\lambda_0}.
 \end{aligned}
\]
The positive real part fixes $c$ uniquely and gives $c=0$ for
$|\xi|>k$. Substituting \eqref{eq:fh} yields \eqref{eq:qR}.
Fourier inversion with $\xi=k\sin\theta$ and evenness gives
\eqref{eq:qR-trace}.

With $\eta=\xi/k$, the scaled symbol in \eqref{eq:qR} is
$W_{\lambda_0}(\eta)=(1-\eta^2)/(\sqrt{1-\eta^2}+\lambda_0)$. On $(-1,1)$,
\[
 W_{\lambda_0}'(\eta)=-\frac{2\eta}{\sqrt{1-\eta^2}+\lambda_0}
  +\frac{\eta\sqrt{1-\eta^2}}{(\sqrt{1-\eta^2}+\lambda_0)^2}.
\]
The denominator is bounded below in modulus by $\lambda_*$.
Together with $W_{\lambda_0}(\pm1)=0$, the bound on $W_{\lambda_0}'$ gives
the zero-extension regularity. Plancherel and Cauchy--Schwarz then give
\[
 \widehat q\in H^1(\R)\quad\Longrightarrow\quad
 q,sq\in L^2(\R)\quad\Longrightarrow\quad q\in L^1(\R).
\]
The layer integrals converge absolutely at each fixed point off $T_0$.

To apply equation~\eqref{eq:flatoperators} to the full-line
density $q$, use $k+\ii\epsilon$ in the fundamental solution and let
$\epsilon\downarrow0$, holding $q$ and $\ii k\lambda_0$ fixed. For fixed
$n\ne0$, the kernels and source-normal derivatives are bounded uniformly
in the tangential separation and small $\epsilon$. For
$\kappa_\epsilon=\sqrt{(k+\ii\epsilon)^2-\xi^2}$ with
$\Im\kappa_\epsilon\ge0$, the spectral bound is
\[
 |\kappa_\epsilon|^{-1}
 =\bigl((k^2-\xi^2)^2+2\epsilon^2(k^2+\xi^2)+\epsilon^4\bigr)^{-1/4}
 \le |k^2-\xi^2|^{-1/2}\qquad (|\xi|<k).
\]
Since $q\in L^1(\R)$ and $\widehat q$ is bounded and supported on
$[-k,k]$, dominated convergence applies to the layer integrals and
the spectral integrals. For $|\xi|<k$, the multiplier in
equation~\eqref{eq:flatoperators} and \eqref{eq:qR} give
\[
 \begin{aligned}
 \widehat w^{\rm aux}(\xi,n)
 &=\tfrac12\bigl(\operatorname{sgn} n-k\lambda_0/\kappa\bigr)
   e^{\ii\kappa|n|}\widehat q(\xi)\\
 &=\begin{cases}
     c(\xi)e^{\ii\kappa n},&n>0,\\
     -\widehat f_k(\xi)e^{-\ii\kappa n},&n<0.
   \end{cases}
 \end{aligned}
\]
The spectra vanish for $|\xi|>k$. Inverting proves \eqref{eq:exactflat},
including the cancellation of $u^i+w^{\rm aux}$ on the lower side.
\end{proof}

\subsection{Auxiliary far-field template and its properties}
To define a full-circle template from the auxiliary potential
\eqref{eq:flat-auxiliary-potential}, truncate the trace $q$ in
\eqref{eq:qR-trace} at fixed $k$. The far fields of the resulting
compactly supported layers have a uniform limit on $\mathbb S^1$.
Put
$\gamma_k=\frac{e^{\ii\pi/4}}{\sqrt{8\pi k}}$,
$a=\widehat x\cdot\nuo$, $b=\widehat x\cdot\tauo$.
\begin{theorem}\label{thm:tangent-far-field}
The auxiliary potential satisfies $w^{\rm aux}=w^+$ for $n>0$ and
$w^{\rm aux}=-u^i$ for $n<0$. Let $\chi\in C_c^\infty((-2,2))$
equal one on $[-1,1]$, put $q_L(s)=\chi(s/L)q(s)$ and
$w_L^{\rm aux}=\mathcal T_{k,\lambda_0}^{\mathrm{flat}}q_L$.
For fixed $k$, the far fields of $w_L^{\rm aux}$ converge uniformly
on $\mathbb S^1$ as $L\to\infty$ to the auxiliary template
\begin{equation}\label{eq:BR}
 B(\widehat x;y_0,\nu_0,\lambda_0)
 =8\ii\gamma_k A_{\lambda_0}(a)e^{-\ii k\widehat x\cdot y_0},
 \qquad A_\lambda(a)=a^2\frac{\lambda-a}{\lambda+|a|}.
\end{equation}
This template is also the outgoing radial asymptotic coefficient of
$w^{\rm aux}$ in each fixed nongrazing direction, with
$\sqrt r\,e^{-\ii kr}w^{\rm aux}(r\,\cdot)\to B$ in
$L^2(\mathbb S^1)$ as $r\to\infty$ (values on $T_0$ are immaterial).
Moreover,
\begin{equation}\label{eq:norms}
 \frac3k\le\|B\|_2^2\le\frac6k,
 \qquad A_\lambda(a)=a^2\quad(a<0).
\end{equation}
\end{theorem}
\begin{proof}
The two-sided identity follows from Lemma~\ref{lem:density}.
The density estimate in Lemma~\ref{lem:Rdens} gives
$|q(s)|\le C(1+k|s|)^{-2}$. In particular $q\in L^1(\R)$ and
$\|q_L-q\|_{L^1(\R)}\to0$. The standard far-field expansion for
compactly supported layers, including the source-normal derivative,
gives
\[
 (w_L^{\rm aux})^\infty(\widehat x)
 =\ii k\gamma_k(\lambda_0-a)e^{-\ii k\widehat x\cdot y_0}
 \widehat q_L(kb).
\]
Since $\sup_\xi|\widehat q_L(\xi)-\widehat q(\xi)|
\le\|q_L-q\|_{L^1(\R)}$, the limit is uniform and equals
$\ii k\gamma_k(\lambda_0-a)e^{-\ii k\widehat x\cdot y_0}\widehat q(kb)$.
By \eqref{eq:qR} and $\sqrt{1-b^2}=|a|$,
$\widehat q(kb)=8a^2/[k(|a|+\lambda_0)]$, including the zero
endpoint values. This proves \eqref{eq:BR}. The independent
angular-spectrum argument in Appendix~\ref{app:aux-asymptotics}
identifies this cutoff limit with the stated radial asymptotics.
The cutoff limit is taken at fixed $k$; it is distinct from the local
high-frequency cutoff of length $h$ used below.

For $a<0$, $A_{\lambda_0}(a)=a^2$. For $a>0$,
$|\lambda_0+a|^2-|\lambda_0-a|^2=4a\Re\lambda_0\ge0$, so
$|A_{\lambda_0}(a)|\le a^2$. Since $64|\gamma_k|^2=8/(\pi k)$,
\[
 \frac3k=\frac8{\pi k}\int_{a<0}a^4\,ds
 \le\|B\|_2^2\le\frac8{\pi k}\int_{\mathbb S^1}a^4\,ds=\frac6k.
\]
\end{proof}

For $a>0$, define the normalized far-field reflection factor
associated with the auxiliary template by
\begin{equation}\label{eq:reflection-factor}
 r_\lambda(a)=\frac{\lambda-a}{\lambda+a}.
\end{equation}
This factor is the negative of the physical plane-wave reflection
coefficient of the tangent half-plane Robin problem, owing to the
common far-field prefactor $8\ii\gamma_k$ in \eqref{eq:BR}.
Write $\lambda_R=\Re\lambda$ and $\lambda_I=\Im\lambda$.
On the positive
receiving semicircle the normalized reflection factor in \eqref{eq:reflection-factor}
satisfies
\begin{equation}\label{eq:amplitude-identifiability}
 |r_\lambda(a)|^2=
 \frac{(\lambda_R-a)^2+\lambda_I^2}{(\lambda_R+a)^2+\lambda_I^2},
 \qquad a>0 .
\end{equation}
At a correctly focused tangent point, the dephased
fields in an antipodal pair are $V_+=ca^2(\lambda-a)/(\lambda+a)$
and $V_-=ca^2$, where $a=\widehat x\cdot\nu>0$ and $c$ is a common
complex scalar. Substitution into $D=V_+-V_-$ and $H=-a(V_++V_-)$ gives
\begin{equation}\label{eq:paired-reflection-identity}
 D=-\frac{2ca^3}{\lambda+a},\qquad H=\lambda D .
\end{equation}
Equation~\eqref{eq:amplitude-identifiability} gives the reflected
amplitude used in the prior selection \eqref{eq:amplitude-type-decision}.
The identity \eqref{eq:paired-reflection-identity} gives the linear
impedance estimate \eqref{eq:current-material-initial} in Step~3.

\begin{lemma}\label{lem:tangent-far-field-lip}
	For $y,y'\in\R^2$, $\nu,\nu'\in\mathbb S^1$, and
	$\lambda,\lambda'\in\mathcal A_\lambda$, we have
	\begin{equation}\label{eq:RLip}
		\norm{B(\cdot;y,\nu,\lambda)-B(\cdot;y',\nu',\lambda')}_2
		\le C_{\mathcal A_\lambda}k^{-1/2}
		\bigl(k|y-y'|+|\nu-\nu'|+|\lambda-\lambda'|\bigr).
	\end{equation}
\end{lemma}
\begin{proof}
The denominator satisfies $|\lambda+|a||\ge\lambda_*$, so $A_\lambda(a)$
is uniformly Lipschitz on $[-1,1]\times\mathcal A_\lambda$. Write
$a=\widehat x\cdot\nu$, $a'=\widehat x\cdot\nu'$, and let $B,B'$ denote the two patterns in \eqref{eq:RLip}. By \eqref{eq:BR},
\[
\begin{aligned}
 |B-B'|&\le 8|\gamma_k|\bigl(|A_\lambda(a)-A_{\lambda'}(a')|
 +|A_{\lambda'}(a')|\,|e^{-\ii k\widehat x\cdot y}-e^{-\ii k\widehat x\cdot y'}|\bigr)\\
 &\le C_{\mathcal A_\lambda}k^{-1/2}
 \bigl(|\nu-\nu'|+|\lambda-\lambda'|+k|y-y'|\bigr).
\end{aligned}
\]
We used $|a-a'|\le|\nu-\nu'|$ and $|A_{\lambda'}(a')|\le1$.
Taking the $L^2(\Sone)$ norm proves the claim.
\end{proof}

\subsection{Curved-boundary proxy and high-frequency error}\label{sec:forward}
The upper trace and lower-side cancellation of the auxiliary potential
allow us to transport its cutoff density to the physical boundary.
Convexity places the remaining arc on or below the tangent line;
the two-sided cancellation, rather than a continuation of $w^+$,
is used in controlling its residual.

Choose a fixed embedded tangent chart and $h_0>0$ sufficiently small
that $|t|\le4h$ is in the chart for $h\le h_0$. In this chart write
\[
 y(t)=y_0+t\tau_0+f_\Gamma(t)\nu_0,\qquad J_\Gamma(t)=\sqrt{1+f_\Gamma'(t)^2}.
\]
The tangent graph satisfies $f_\Gamma(0)=f_\Gamma'(0)=0$.
Its $C^{2,\alpha}$ regularity gives $\|f_\Gamma''\|_\infty\le C$ on the
fixed chart, hence $|f_\Gamma(t)|\le Ct^2$ and $|f_\Gamma'(t)|\le C|t|$.
These bounds apply at flat contact with the tangent line.
The smooth cutoff $\zeta_h(t)=\chi(t/h)$ uses
$\chi\in C_c^\infty((-2,2))$ with $\chi=1$ on $[-1,1]$. The local
density is $q_h=\zeta_h q$ and the omitted density is
$q^{\rm tail}=(1-\zeta_h)q$. The double- and single-layer densities are
\[
 \varphi(y(t))=q_{h}(t),\qquad \psi(y(t))=\frac{q_{h}(t)}{J_\Gamma(t)}=\frac{\varphi(y(t))}{J_\Gamma(t)}.
\]
Both densities are extended by zero off the local arc. The outgoing
proxy and its Robin residual are
\begin{equation}\label{eq:wRproxy}
 w_{h}=\mathcal D_k^\Gamma\varphi+\ii k\lambda_0\mathcal S_k^\Gamma\psi,
 \qquad
 \mathfrak r_\lambda=-\bigl(\partial_\nu+\ii k\lambda\bigr)(u^i+w_{h})\big|_\Gamma.
\end{equation}

The outgoing error field $U^s-w_h$ has Robin datum
$\mathfrak r_\lambda$ from \eqref{eq:wRproxy}. The energy identity
relates this datum to the far field of $U^s-w_h$.

\begin{proposition}\label{prop:energy}
Let $v$ be any outgoing solution in $\Om$ with
\[ (\partial_\nu+\ii k\lam)v=r\in L^2(\G).\]
Then
\begin{equation}\label{eq:energy}
 k\norm{v^\infty}_2^2+k\int_\G\operatorname{Re}\lam|v|^2\dd s
 =\operatorname{Im}\int_\G r\overline v\dd s,
\end{equation}
and hence
\begin{equation}\label{eq:enorm}
 \norm{v^\infty}_2\le\frac{\norm r_{L^2(\G)}}{2k\sqrt{\lam_*}},\qquad
 \|v|_\Gamma\|_{L^2(\Gamma)}\le\frac{\norm r_{L^2(\G)}}{k\lam_*}.
\end{equation}
\end{proposition}
\begin{proof}
Green's identity on $B_R\setminus\overline D$ (normal $-\nu$ on $\Gamma$)
and the outgoing flux limit \cite{ColtonKress2019} give
\[
 k\|v^\infty\|_2^2=\Im\int_\Gamma\partial_\nu v\,\overline v\dd s
 =\Im\int_\Gamma r\overline v\dd s-k\int_\Gamma\Re\lambda|v|^2\dd s.
\]
With $X=\|v|_\Gamma\|_{L^2(\Gamma)}$, $T=\|r\|_{L^2(\Gamma)}$, we have
$k\|v^\infty\|_2^2+k\lambda_*X^2\le TX$, hence $X\le T/(k\lambda_*)$ and
$k\|v^\infty\|_2^2\le TX-k\lambda_*X^2\le T^2/(4k\lambda_*)$.
This proves \eqref{eq:enorm}.
\end{proof}

Write $\mathfrak L_k=\log(2+k)$ and denote the off-arc curvature budget by
\begin{equation}\label{eq:offarc-budget}
\begin{aligned}
\mathcal C(k,h)&=k^{-2}h^{-3/2}\mathfrak L_k+k^{-1}h^{-1/2}\mathfrak L_k
 \\ &+h^{1/2}+k^{1/2}h\sqrt{\mathfrak L_k}+k^{-1/2}\mathfrak L_k^{3/2}.
\end{aligned}
\end{equation}
\begin{proposition}\label{prop:Rfullres}
Under the assumptions of Section~\ref{sec:setup} and the local chart
bounds above, for $k\ge2$ and $k^{-1}\le h\le h_0$ (with $h_0$ sufficiently
small), the near-arc, propagating, evanescent and displacement estimates
of Lemma~\ref{lem:Rnear}, Proposition~\ref{prop:Rprop},
and Lemmas~\ref{lem:Rgrazing} and~\ref{lem:Rcurv} imply
\begin{equation}\label{eq:Rfullres}
\begin{aligned}
 \|\mathfrak r_\lambda\|_{L^2(\Gamma)}\le C\mathfrak R(k,h),\qquad
 \mathfrak R(k,h):={}&k^{3/2}h^2+k^{-1/2}h^{-1}+kh^{3/2}\\
 &+k^{-1/2}h^{-5/4}+k^{-1/2}h^{-3/2}+\mathcal C(k,h).
\end{aligned}
\end{equation}
The five displayed powers are, respectively, the dominant near-arc curvature/incident term, the local flat single-layer tail, the variable-impedance term, the propagating tail, and the evanescent grazing tail; $\mathcal C$ is the off-arc curvature displacement.
\end{proposition}
The proof, including the treatment of flat contact points and the
physical Robin trace, is given in Appendix~\ref{app:correct-focus-section}.

On $\widetilde\Gamma_h$, the Maue identity regularizes the
hypersingular trace of $w_h$. The curved graph, flat single-layer tail
and impedance variation give the first three terms in \eqref{eq:Rfullres}.
On $\Gamma\setminus\widetilde\Gamma_h$, the lower branch of
\eqref{eq:exactflat} expresses $u^i+w_h$ as the curved-to-flat layer
displacement minus $\mathcal T_{k,\lambda_0}^{\mathrm{flat}}q^{\rm tail}$.
The fourth and fifth terms in \eqref{eq:Rfullres} bound the propagating
and evanescent parts of this flat tail. The term $\mathcal C(k,h)$ bounds
the layer displacement on $\Gamma\setminus\widetilde\Gamma_h$.

For $k^{-1}\le h\le h_0$, the near-arc term $k^{3/2}h^2$
and the evanescent tail $k^{-1/2}h^{-3/2}$ bound the other three
explicit terms in \eqref{eq:Rfullres} up to a constant. Balancing
these terms gives
\[
 k^{3/2}h^2\asymp k^{-1/2}h^{-3/2}
 \quad\Longleftrightarrow\quad k^2h^{7/2}\asymp1.
\]
Set $h=c_hk^{-4/7}$ with fixed $c_h>0$. This cutoff is admissible
for sufficiently large $k$. At this scale, \eqref{eq:offarc-budget}
gives $\mathcal C(k,h)=O(1)$, and hence $\mathfrak R(k,h)=O(k^{5/14})$.

Constants in the physical comparison estimates below may depend on the
fixed obstacle, $k_0$, and the impedance bounds in \eqref{eq:admissible},
but are independent of $k$. A subscript $Z$ records additional
dependence on the fixed scaled-defocus range.
\begin{theorem}\label{thm:physical-consistency}
Under the geometric assumptions of Section~\ref{sec:intro} and the
impedance bounds \eqref{eq:admissible}, let $U=U(\cdot;y_0,\nu_0)$ be
the correctly focused continuous Hann
far field and $B=B(\cdot;y_0,\nu_0,\lambda(y_0))$ the tangent template
in \eqref{eq:BR}. Then
\begin{equation}\label{eq:RHF}
 \|U-B\|_2\le Ck^{-9/14},\qquad
 \frac{\|U-B\|_2}{\|B\|_2}
 \le Ck^{-1/7}.
\end{equation}
\end{theorem}
\begin{proof}
Use the proxy $w_h$ and residual $\mathfrak r_\lambda$ in
\eqref{eq:wRproxy}. The field $U^s-w_h$ is outgoing with Robin datum
$\mathfrak r_\lambda$. For the cutoff $h=c_hk^{-4/7}$ chosen above,
Propositions~\ref{prop:Rfullres} and~\ref{prop:energy} give
\[
 \|\mathfrak r_\lambda\|_{L^2(\Gamma)}\le C\mathfrak R(k,h)\le Ck^{5/14},\quad
 \|U-w_h^\infty\|_2\le\frac{\|\mathfrak r_\lambda\|_{L^2(\Gamma)}}{2k\sqrt{\lambda_*}}\le Ck^{-9/14}.
\]
By Appendix~\ref{app:correct-focus-section},
\[
 \|w_h^\infty-B\|_2\le C(k^{-3/2}h^{-1}+k^{-1}+k^{-1/2}h)\le Ck^{-9/14}.
\]
Combining these estimates with \eqref{eq:norms}, we get
\[
 \|U-B\|_2\le\|U-w_h^\infty\|_2+\|w_h^\infty-B\|_2\le Ck^{-9/14},
\]
\[
 \frac{\|U-B\|_2}{\|B\|_2}\le Ck^{-9/14}\sqrt{k/3}\le C'k^{-1/7}.
\]
For $k\in[k_0,k_1]$, \eqref{eq:misfocused} gives $\|u^i\|_\infty\le1$ and
$\|\nabla u^i\|_\infty\le k$. By \eqref{eq:admissible} and \eqref{eq:enorm},
$\|U\|_2\le\|(\partial_\nu+\ii k\lambda)u^i\|_{L^2(\Gamma)}/(2k\sqrt{\lambda_*})\le C$.
Thus $\|U-B\|_2\le C+\sqrt{6/k_0}\le C'k^{-9/14}$ on this interval;
\eqref{eq:norms} gives the relative bound there as well.
\end{proof}

\subsection{Uniform approximation under normal defocus}
Each tangent-template position fit in Algorithm~\ref{alg:main},
Step~2 keeps the synthesis pair $(p_j^{(r)},n_j^{(r)})$ fixed and
varies the trial boundary point $p_j^{(r)}-sn_j^{(r)}$ in
\eqref{eq:vp-objective}. The following comparison retains the phase
for the scaled displacement $\zeta=ks$ when the synthesis axis
is the true normal.

\begin{theorem}\label{thm:uniform-defocus}
	Assume that the hypotheses of Theorem~\ref{thm:physical-consistency} hold.
	For fixed $Z>0$ and $|\zeta|\le Z$, set $p=y_0+(\zeta/k)\nu_0$ and define
	\[
	B_\zeta(\widehat x)
	=8\ii\gamma_k A_{\lambda_0}(a)e^{-\ii k\widehat x\cdot p}
	e^{\ii(a+|a|)\zeta},
	\qquad a=\widehat x\cdot\nu_0.
	\]
	Then, uniformly in $\zeta$,
	\begin{equation}\label{eq:uniform-defocus}
		\|U(\cdot;p,\nu_0)-B_\zeta\|_2\le C_Zk^{-9/14},
		\qquad
		\frac{\|U(\cdot;p,\nu_0)-B_\zeta\|_2}{\|B_\zeta\|_2}
		\le C_Zk^{-1/7},
	\end{equation}
	with $3/k\le\|B_\zeta\|_2^2\le6/k$.	
\end{theorem}
\begin{proof}
By Appendix~\ref{app:defocus-density},
$\widehat q_\zeta(\xi)=e^{\ii\zeta\sqrt{1-(\xi/k)^2}}\widehat q(\xi)$ for
$|\xi|<k$, and zero otherwise. The cutoff proof of
Theorem~\ref{thm:tangent-far-field} is uniform by Lemma~\ref{lem:defocus-symbol}. Since $\sqrt{1-b^2}=|a|$,
\[
 \begin{aligned}
 B_\zeta&=\ii k\gamma_k(\lambda_0-a)e^{-\ii k\widehat x\cdot y_0}\widehat q_\zeta(kb)\\
 &=8\ii\gamma_k A_{\lambda_0}(a)e^{-\ii k\widehat x\cdot y_0}e^{\ii\zeta|a|}
 =8\ii\gamma_k A_{\lambda_0}(a)e^{-\ii k\widehat x\cdot p}e^{\ii(a+|a|)\zeta}.
 \end{aligned}
\]
Proposition~\ref{prop:defocus-physical} gives the absolute
bound, including the compact-frequency interval. Since $|B_\zeta|=|B_0|$,
\eqref{eq:norms} gives $3/k\le\|B_\zeta\|_2^2\le6/k$, hence
$\|U(\cdot;p,\nu_0)-B_\zeta\|_2/\|B_\zeta\|_2\le C_Z k^{-9/14}\sqrt{k/3}\le C_Z' k^{-1/7}$.
\end{proof}

\subsection{Analytic circle response and local comparison}\label{subsec:local-circle}
The tangent template uses a flat interface. A bounded circular
comparison obstacle incorporates a prescribed radius while retaining
an analytic response. At a fixed synthesis pair $(p_j,n_j)$, let
$R_j>0$ be the comparison radius, $s$ the trial normal displacement,
$K_j=kR_j$, $\zeta=ks$ and $a_{j,\ell}=\widehat x_\ell\cdot n_j$.
The trial point and center are $p_j-sn_j$ and $p_j-(R_j+s)n_j$.
The algorithm selects the pair $(p_j,n_j)$ and radius $R_j$ in
Step~2. For the finite incident field $u^i_M(\cdot;p_j,n_j)$
with weights \eqref{eq:discreteweights}, the dephased far-field
samples of the comparison circle with constant impedance $\lambda$ are
\begin{equation}\label{eq:circle-field}
	W_{j,\ell}=C_k e^{\ii(K_j+\zeta)a_{j,\ell}}
	\sum_{m\in\mathbb Z}T_m(K_j,\lambda)F_{j,m}(\zeta)e^{\ii m\varphi_\ell},
	\qquad C_k=\sqrt{\frac2{\pi k}}e^{-\ii\pi/4},
\end{equation}
where $\theta_h,\varphi_\ell$ are the angles in
Section~\ref{subsec:direct}, and
\begin{equation}\label{eq:circle-modes}
 \begin{aligned}
 T_m(K,\lambda)&=-\frac{J_m'(K)+\ii\lambda J_m(K)}
 {H_m^{(1)\prime}(K)+\ii\lambda H_m^{(1)}(K)},\\
 F_{j,m}(\zeta)&=\sum_{h=1}^M w_h(n_j)
 e^{-\ii(K_j+\zeta)d_h\cdot n_j}e^{-\ii m\theta_h}.
 \end{aligned}
\end{equation}
Here $J_m,H_m^{(1)}$ are Bessel and outgoing Hankel functions.
The dephasing is multiplication of the physical far field by
$e^{\ii k\widehat x_\ell\cdot p_j}$.
The modal derivation and the justified far-field limit are given in
Appendix~\ref{app:circle-details}. For the comparison
with the true obstacle we first consider continuous Hann incidence.

\begin{proposition}\label{prop:circle-comparison}
Let $y_*=p-sn\in\Gamma$, $|ks|\le Z$ and $|n|=1$, and put
$\delta_\nu=|n-\nu(y_*)|$. Let the comparison circle have radius
$R\in[R_-,R_+]$, $0<R_-\le R_+<\infty$, center $y_*-Rn$ and
constant impedance $\lambda(y_*)$. Under the hypotheses of
Theorem~\ref{thm:uniform-defocus}, its physical far field $U_R$
and the obstacle field under the same Hann incidence obey
\begin{equation}\label{eq:circle-comparison}
 \|U(\cdot;p,n)-U_R(\cdot;p,n)\|_2
 \le C_Z(k^{-9/14}+\delta_\nu).
\end{equation}
The constant is uniform over the stated radius family, including
radii that differ from the true curvature radius.
\end{proposition}
\begin{proof}
Let $B_\zeta$ be the tangent template at $y_*$ with normal $n$ and impedance
$\lambda(y_*)$. Appendix~\ref{app:uniform-defocus} gives
$\|U(\cdot;p,n)-B_\zeta\|_2\le C_Z(k^{-9/14}+\delta_\nu)$.
Under $x=y_*-Rn+Rz$, the circle has unit radius, $K=kR$ and
$K(s/R)=ks$. The far field scales by $\sqrt R$ and the translation phase;
$\sqrt R\gamma_{kR}=\gamma_k$, so the rescaled tangent template is $B_\zeta$.
Since $K=kR\ge k_0R_->0$, apply Theorem~\ref{thm:uniform-defocus}
on the unit circle with the fixed lower threshold $k_0R_-$ to obtain
$\|U_R-B_\zeta\|_2\le C_Z\sqrt R(kR)^{-9/14}$.
Thus, since $R\ge R_-$,
\[
 \|U-U_R\|_2\le C_Z(k^{-9/14}+\delta_\nu)+C_ZR^{-1/7}k^{-9/14}\le C_Z'(k^{-9/14}+\delta_\nu).
\]
\end{proof}

For $n=\nu(y_*)$, the continuous comparison \eqref{eq:circle-comparison}
has the same $k^{-9/14}$ absolute-error order as
\eqref{eq:uniform-defocus}, uniformly over the stated radius family.
The circle-pair position correction in
Algorithm~\ref{alg:main}, Step~2 compares the dephased synthesized data
$V_{j,\ell}$ with the circle values $W_{j,\ell}$ in
\eqref{eq:circle-pair-objective}. Replacing continuous Hann incidence
by the $M$-direction superposition with weights \eqref{eq:discreteweights}
changes both the obstacle and circle far fields. Truncating the sum
over $m$ in \eqref{eq:circle-field} further changes the evaluated
circle values. In \eqref{eq:circle-residual-budget},
$\epsilon^{\rm c}_{{\rm disc},j}$ accounts for these discretization
errors, and $\epsilon^{\rm c}_{{\rm data},j}$ accounts for the propagated
matrix perturbation.

\section{The Hann-FIRE reconstruction method}\label{sec:algorithm}
\subsection{Reconstruction outline and notation}\label{subsec:workflow}
We present Hann-FIRE (Hann-Focused Imaging and Robin Impedance
Estimation) in three steps: initial boundary and normal reconstruction,
local boundary refinement, and variable impedance reconstruction.
For Step~1, prescribe the search window and parallel-scan grids.
The threshold $\eta_{\rm c}$ selects the retained peaks in
\eqref{eq:algorithm-Hann-region}, and the padding $b$ and radial
fraction $\gamma$ determine the scan radii in
\eqref{eq:algorithm-center-radius}. Use $N_1$ radial rays in
\eqref{eq:algorithm-first-scan} and $N_2$ normal segments of
halfwidth $h_k$ in \eqref{eq:algorithm-second-scan}. The Fourier fits
\eqref{eq:algorithm-radial-fit} after the two scans use degrees
$m_1$ and $m_2$, respectively.

The local position and impedance fits use the $J=N_2$ common angles
$t_j=2\pi j/J$, $j=0,\ldots,J-1$. The degree $m_{\rm v}<J/2$ is
used in the two boundary refits \eqref{eq:complex-two-vp} and in
the final refit after \eqref{eq:circle-pair-objective}.
The radius cap $R_{\max}$ determines the curvature threshold in
\eqref{eq:algorithm-curvature-screen}. The same threshold is
used to select nodes for the impedance bias correction
\eqref{eq:circle-material-correction}. The threshold $\eta_Q$ sets
the minimum relative pair-difference energy in
\eqref{eq:algorithm-pair-energy}. The periodic cubic impedance spline
\eqref{eq:variable-material-family} has $K_{\rm spl}\ge4$ control coefficients.

The geometric stages are denoted by
\[
 y^{\rm rad}\ \longrightarrow\ y^{(0)}\ \longrightarrow\ y^{(1)}
 \ \longrightarrow\ y^{(2)}\ \longrightarrow\ \widehat y.
\]
They are the radial fit, normal-scan fit, two variable-projection
fits and final circle-corrected fit, respectively. At each $t_j$,
write $p_j^{(r)}=y^{(r)}(t_j)$ and $n_j^{(r)}=\nu^{(r)}(t_j)$ for
$r=0,1,2$. The final pair is
$(\widehat p_j,\widehat n_j)=(\widehat y(t_j),\widehat\nu(t_j))$.
The normal formula in Section~\ref{subsec:hann-indicator} gives
$\nu^{(r)}$ and $\widehat\nu$ from their respective fitted curves.
For each such pair, $\alpha_j^{(r)}=\boldsymbol\alpha_{\rm syn}(p_j^{(r)},n_j^{(r)})$
and $U_j^{(r)}=\mathsf M^{\rm meas}\alpha_j^{(r)}$ denote the coefficient
vector and the synthesized data column, respectively.
The final vectors are denoted by $\widehat\alpha_j,\widehat U_j$.

The scans give $y^{(0)}$ and $\nu^{(0)}$. The tangent reference
indicator can have a displaced peak, with bias $b_{\rm pk}$ in
\eqref{eq:error-line-position}. Each position fit
\eqref{eq:vp-objective} holds $U_j^{(r)}$ fixed and varies the trial
point $p_j^{(r)}-sn_j^{(r)}$ and an auxiliary impedance parameter in
the template \eqref{eq:vp-defocus}. The update \eqref{eq:complex-two-vp}
provides the point and normal for the next synthesis. Step~3
uses the antipodal identity \eqref{eq:paired-reflection-identity}
with the columns $\widehat U_j$ synthesized at the final pairs.
Theorems~\ref{thm:physical-consistency} and~\ref{thm:uniform-defocus}
bound the error of the tangent template for continuous Hann incidence.

Each candidate focus uses the matrix--vector product
\eqref{eq:discretesynthesis}, costing $O(NM)$ arithmetic operations.
The columns for multiple candidates can be formed in one matrix
product by \eqref{eq:synthesized-matrix}.
The subsequent geometric and impedance updates evaluate explicit
tangent templates and analytic circle series, followed by small
constrained fits. These operations reuse the measured matrix
throughout the reconstruction.

\subsection{Initial boundary and normal reconstruction}\label{subsec:hann-indicator}
At focus $z$, synthesize the data with central propagation direction
$d_\beta=(\cos\beta,\sin\beta)$. In the continuous formulation,
write $U^{\rm meas}=U+e_{\rm meas}$ for the perturbed far field
at the synthesis pair $(z,-d_\beta)$. The normalized indicator is

\begin{equation}\label{eq:focused-boundary-indicator}
 \mathcal I_F(z;\beta)
 =\frac{\displaystyle\left|\int_{\Sone}
 U^{\rm meas}(\widehat x;z,-d_\beta)
 e^{\ii k\widehat x\cdot z}\,\dd s(\widehat x)\right|^2}
 {\displaystyle2\pi\int_{\Sone}
 |U^{\rm meas}(\widehat x;z,-d_\beta)|^2\,\dd s(\widehat x)}.
\end{equation}
The implemented indicator uses the column
$\mathbf U_N^{\rm meas}(z,-d_\beta)$ and uniform sums over the
receiving directions in place of the integrals.
\begin{equation}\label{eq:focused-boundary-discrete}
 \mathcal I_{F,N}(z;\beta)
 =\frac{\left|\sum_{\ell=1}^N U_\ell(z)e^{\ii k\widehat x_\ell\cdot z}\right|^2}
 {N\sum_{\ell=1}^N|U_\ell(z)|^2},\qquad
 U_\ell(z)=[\mathbf U_{N}^{\rm meas}(z,-d_\beta)]_\ell.
\end{equation}

Before evaluating the normalized indicator, prescribe $c_{\rm noise}>0$
and $c_{\rm floor}>0$ and use the energy threshold
\begin{equation}\label{eq:algorithm-energy-tolerance}
 E_{\min}(\mu)=\left(\sum_m w_m(\mu)^2\right)
 \max\{c_{\rm noise}d_\delta^2,c_{\rm floor}\|\mathsf M^{\rm meas}\|_{\rm F}^2\}.
\end{equation}
Only candidates with $\sum_{\ell=1}^N|U_\ell(z)|^2>E_{\min}(-d_\beta)$
are eligible. Theorem~\ref{thm:scan-error} assumes the separate
relative-error condition $\epsilon_{\rm total}\le S_*/4$, where $S_*$
is a lower bound on the norm of the sampled reference field.

For $e_1=(1,0)^T$ and $e_2=(0,1)^T$, we scan in directions
$\pm e_1,\pm e_2$. For each direction $v\in\{\pm e_1,\pm e_2\}$,
let $z_{v,j}^h$ be the retained maximizer on the $j$th scan line,
with value $m_{v,j}$, and set $m_{\max}=\max_{v,j}m_{v,j}$.
The index $h$ labels the parallel-scan discretization. Select peaks
among eligible nodes in the prescribed scan window. A local refinement
can follow the coarse scan. Theorem~\ref{thm:scan-error} measures
the coarse peak selection by its objective gap $\omega_{\rm scan}$
and bounds the physical refinement displacement by $\Delta_f/2$
in \eqref{eq:error-line-position}.
For $0<\eta_{\rm c}<1$, set
\begin{equation}\label{eq:algorithm-Hann-region}
	P_h=\{z_{v,j}^h:m_{v,j}\ge\eta_{\rm c}m_{\max}\},\qquad
	K_h=\operatorname{conv}P_h.
\end{equation}
Require $|K_h|>0$. Use the centroid of $K_h$ as the reference
center $z_{\rm c}$, and define the outer and inner scan radii by
\begin{equation}\label{eq:algorithm-center-radius}
	z_{\rm c}=\frac1{|K_h|}\int_{K_h}z\,dz,\qquad
	R_h=\max_{z\in P_h}|z-z_{\rm c}|+b,\qquad
	r_{\min}=\gamma R_h,
\end{equation}
where $b>0$ is a prescribed padding distance, and $0<\gamma<1$.

Let $e(t)=(\cos t,\sin t)^T$ and use the radial angles
$t_j=2\pi j/N_1$, $j=0,\ldots,N_1-1$, for the first scan.
Scan each ray with inward propagation direction $d_\beta=-e(t_j)$
and select
\begin{equation}\label{eq:algorithm-first-scan}
	L_j^{(1)}=\{z_{\rm c}+r e(t_j):r\in[r_{\min},R_h]\},\qquad
	z_j^{(1)}=z_{\rm c}+\widehat r_j e(t_j),
\end{equation}
where $\widehat r_j$ maximizes \eqref{eq:focused-boundary-discrete}
over the eligible scan nodes on $L_j^{(1)}$.
For ordered nodes $z_j$, periodically linearly interpolate their polar radii about
$z_{\rm c}$ to obtain $\widetilde\rho_\ell$ at $t_\ell=2\pi\ell/N_\Gamma$.
For an integer $0\le m<N_\Gamma/2$, set
\begin{equation}\label{eq:algorithm-radial-fit}
 \widehat\rho_n=\frac1{N_\Gamma}\sum_{\ell=0}^{N_\Gamma-1}
 \widetilde\rho_\ell e^{-\ii n t_\ell},\quad |n|\le m,\qquad
 r_m(t)=\sum_{|n|\le m}\widehat\rho_n e^{\ii nt},\quad
 y_{\rm fit}(t)=z_{\rm c}+r_m(t)e(t).
\end{equation}
Denote this interpolation and Fourier fitting operation by
$\operatorname{Fit}_{m,N_\Gamma}$, with the nodes as its argument and
$z_{\rm c}$ fixed. Use the following normal formula on a positive-radius
regular fitted curve. The outward unit normal is $\mu=(y_{{\rm fit},2}',-y_{{\rm fit},1}')^T/\|y_{\rm fit}'\|$.
With $(N_\Gamma,m)=(N_1,m_1)$, denote the fit and normal by
$y^{\rm rad},\nu^{\rm rad}$. At the $J=N_2$ common angles, define the
normal segments of halfwidth $h_k>0$. Here $s$ is signed distance
from the point $q_j$ on the radial fit.
\begin{equation}\label{eq:algorithm-second-scan}
 q_j=y^{\rm rad}(t_j),\quad \mu_j=\nu^{\rm rad}(t_j),\quad
 L_j^{(2)}=\{q_j+s\mu_j:s\in[-h_k,h_k]\}.
\end{equation}
On each segment use the inward propagation direction $d_\beta=-\mu_j$.
Select a peak of \eqref{eq:focused-boundary-discrete} among the eligible
nodes and apply \eqref{eq:algorithm-radial-fit} with
$(N_\Gamma,m)=(N_2,m_2)$.
This gives the initial boundary
$\Gamma^{(0)}=\{y^{(0)}(t):0\le t<2\pi\}$ and its
outward normal $\nu^{(0)}$.

\subsection{Local boundary refinement}
At each common angle $t_j$ on the normal-scan fit $y^{(0)}$,
form
\begin{equation}\label{eq:step5-initial-data}
 \alpha_j^{(0)}=\boldsymbol\alpha_{\rm syn}(p_j^{(0)},n_j^{(0)}),\quad
 U_j^{(0)}=\mathsf M^{\rm meas}\alpha_j^{(0)},\quad
 a_{j,\ell}^{(0)}=\widehat x_\ell\cdot n_j^{(0)}.
\end{equation}
We use the pointwise impedance prior \eqref{eq:Klambda} and the angular
factor $A_\lambda$ in \eqref{eq:BR}.

We select the impedance prior by comparing normalized amplitudes.
For each $j$, require $U_j^{(0)}\ne0$. For
$f_j^{\rm amp}=|U_j^{(0)}|/\|U_j^{(0)}\|_2$ and
$b_j^{\rm amp}(\lambda)=(|A_\lambda(a_{j,\ell}^{(0)})|)_{\ell=1}^N$,
let $\rho_j(\lambda)=\|f_j^{\rm amp}-g_j(\lambda)b_j^{\rm amp}(\lambda)\|_2$
with $g_j(\lambda)=(b_j^{\rm amp})^Tf_j^{\rm amp}/\|b_j^{\rm amp}\|_2^2$.
The real and complex residuals are
\begin{equation}\label{eq:amplitude-type-fits}
	\rho_{R,j}^2=\min_{\lambda\in[\lambda_*,\Lambda]}\rho_j(\lambda)^2,\qquad
	\rho_{C,j}^2=\min_{\substack{\lambda\in\mathcal A_\lambda\\ \Im\lambda\ge0}}
	\rho_j(\lambda)^2.
\end{equation}
Conjugation symmetry permits the restriction $\Im\lambda\ge0$
in this amplitude test. The test selects a real or complex prior;
the subsequent coherent fits allow either sign of $\Im\lambda$
on the complex branch.
For cyclic node indices, define $\ell_j^{(0)}=|p_j^{(0)}-p_{j-1}^{(0)}|+
|p_{j+1}^{(0)}-p_j^{(0)}|$ and the normalized chord-length weights
$\omega_j^{(0)}=\ell_j^{(0)}/\sum_r\ell_r^{(0)}$.
Set
\begin{equation}\label{eq:amplitude-type-decision}
 \begin{aligned}
 R_{\rm amp}&=\sum_j \omega_j^{(0)}\rho_{R,j}^2,\qquad
 C_{\rm amp}=\sum_j \omega_j^{(0)}\rho_{C,j}^2,\\
 G&=\frac{R_{\rm amp}-C_{\rm amp}}{R_{\rm amp}},\qquad
 \gamma_N=\frac{9d_\delta^2}{N}\sum_j \omega_j^{(0)}
 \frac{\|\alpha_j^{(0)}\|_2^2}{\|U_j^{(0)}\|_2^2}.
 \end{aligned}
\end{equation}
If $R_{\rm amp}=0$, set $G=0$.
Set $\mathcal K=\mathcal A_\lambda$ if $G>0.10$ and
$R_{\rm amp}-C_{\rm amp}>\gamma_N$. Otherwise, set $\mathcal K=[\lambda_*,\Lambda]$.

We refine the positions in two rounds of variable projection.
In round $r=0,1$, synthesize $U_j^{(r)}$ at the pair
$(p_j^{(r)},n_j^{(r)})$ and hold the pair and column fixed
during the fit. The signed normal displacement $s$ determines the
trial point $p_j^{(r)}-sn_j^{(r)}$. With
$a_{j,\ell}^{(r)}=\widehat x_\ell\cdot n_j^{(r)}$, define the template
$v_j(s,\lambda)=(v_{j,\ell}(s,\lambda))_{\ell=1}^N$ by
\begin{equation}\label{eq:vp-defocus}
 v_{j,\ell}(s,\lambda)=A_\lambda(a_{j,\ell}^{(r)})
 e^{-\ii k\widehat x_\ell\cdot p_j^{(r)}}
 e^{\ii k(a_{j,\ell}^{(r)}+|a_{j,\ell}^{(r)}|)s}.
\end{equation}
For fixed $(s,\lambda)$, set $v_j=v_j(s,\lambda)$ and minimize
$\|U_j^{(r)}-c_jv_j\|_2^2$ over $c_j\in\C$
\cite{GolubPereyra1973,GolubPereyra2003}:
\begin{equation}\label{eq:vp-objective}
 c_j=\frac{v_j^*U_j^{(r)}}{\|v_j\|_2^2},\qquad \Phi_j=\|U_j^{(r)}\|_2^2-\frac{|v_j^*U_j^{(r)}|^2}{\|v_j\|_2^2},\quad \underset{|s|\le3/k,\ \lambda\in\mathcal K}{\operatorname{minimize}} \Phi_j(s,\lambda).
\end{equation}
For each $(s,\lambda)$, the coefficient $c_j$ in
\eqref{eq:vp-objective} projects $U_j^{(r)}$ onto the span of
$v_j(s,\lambda)$. The remaining fit uses the variation of the
template across the receiving directions to estimate $s$ and
$\lambda$. Use coordinates $\zeta=ks$, $\lambda_R=\Re\lambda$ and
$\lambda_I=\Im\lambda$, with $\lambda_I=0$ on the real branch.
Let $(\widehat s_j^{(r)},\lambda_j^{{\rm aux},(r)})$ be the computed
solution on the selected local branch of \eqref{eq:vp-objective}.
The auxiliary impedance enters the template \eqref{eq:vp-defocus}.
Section~\ref{sec:error-vp} bounds the displacement error from
the data perturbation and the attained residual. Update the points
using $\widehat s_j^{(r)}$ and refit by
\begin{equation}\label{eq:complex-two-vp}
	q_j^{(r+1)}=p_j^{(r)}-\widehat s_j^{(r)}n_j^{(r)},\qquad
	y^{(r+1)}=\operatorname{Fit}_{m_{\rm v},J}
	\bigl((q_j^{(r+1)})_{j=0}^{J-1}\bigr).
\end{equation}
Here $\operatorname{Fit}_{m_{\rm v},J}$ is the fit in
\eqref{eq:algorithm-radial-fit} with $(N_\Gamma,m)=(J,m_{\rm v})$.
Set $p_j^{(r+1)}=y^{(r+1)}(t_j)$ and obtain
$n_j^{(r+1)}$ by analytically differentiating the fitted curve.

The circle-pair correction uses the point $p_j=p_j^{(2)}$ and
normal $n_j=n_j^{(2)}$ after two tangent-template fits. The synthesized
obstacle column and the circle template at this pair use the same
finite incident field $u^i_M(\cdot;p_j,n_j)$ with weights
\eqref{eq:discreteweights}. Let $r_{\rm v}(t)$ be the polar radius
of the second fit $y^{(2)}$ about $z_{\rm c}$. Its curvature
at $t_j$ is
\begin{equation}\label{eq:circle-radius}
 \kappa_j=\frac{r_{\rm v}^2+2(r_{\rm v}')^2-r_{\rm v}r_{\rm v}''}
 {(r_{\rm v}^2+(r_{\rm v}')^2)^{3/2}}(t_j).
\end{equation}
For a radius cap $R_{\max}>0$, define
\begin{equation}\label{eq:algorithm-curvature-screen}
 \kappa_{\min}=\frac1{R_{\max}},\qquad
 \mathcal J_{\rm c}=\{j:\kappa_j\ge\kappa_{\min}\}.
\end{equation}
Nodes outside $\mathcal J_{\rm c}$ retain their positions on $y^{(2)}$.
For $j\in\mathcal J_{\rm c}$, set $R_j=\kappa_j^{-1}$. A signed
normal displacement $s$ gives the trial point $q_j(s)=p_j-sn_j$
and circle center $c_j^{\rm circ}(s)=p_j-(R_j+s)n_j$.
Re-synthesize $U_j^{(2)}=\mathsf M^{\rm meas}\boldsymbol\alpha_{\rm syn}(p_j,n_j)$
at the fixed pair and set
$V_{j,\ell}=e^{\ii k\widehat x_\ell\cdot p_j}U_{j,\ell}^{(2)}$.
Evaluate the circle values $W_{j,\ell}$ from
\eqref{eq:circle-field}--\eqref{eq:circle-modes} with $K_j=kR_j$
and $\zeta=ks$.
Let $I_j=\{\ell:a_{j,\ell}\ge1/2\}$, where
$a_{j,\ell}=\widehat x_\ell\cdot n_j$ and $\bar\ell$ is the
antipodal index. Set $E_j=\sum_{\ell\in I_j}(|V_{j,\ell}|^2+|V_{j,\bar\ell}|^2)$.
Minimization over a complex scale for each pair gives
\begin{equation}\label{eq:circle-pair-objective}
 \Psi_j(\zeta,\lambda)=\frac1{E_j}\sum_{\ell\in I_j}
 \frac{|V_{j,\ell}W_{j,\bar\ell}-V_{j,\bar\ell}W_{j,\ell}|^2}
 {|W_{j,\ell}|^2+|W_{j,\bar\ell}|^2}.
\end{equation}
Let $(\widehat\zeta_j,\lambda_j^{\rm circ})$ be the computed solution
selected on a local optimization branch over $|\zeta|\le3$,
$\lambda\in\mathcal K$. The objective in
\eqref{eq:circle-pair-objective} requires $E_j>0$ and
$|W_{j,\ell}|^2+|W_{j,\bar\ell}|^2>0$ for each $\ell\in I_j$.
The auxiliary impedance $\lambda_j^{\rm circ}$ enters the circle
template. Theorem~\ref{thm:circle-position} bounds the displacement
error on the selected branch.
Fit the corrected and retained nodes together,
\[
 q_j^{\rm c}=\begin{cases}
 p_j-(\widehat\zeta_j/k)n_j,&j\in\mathcal J_{\rm c},\\
 p_j,&j\notin\mathcal J_{\rm c},
 \end{cases}
 \qquad
 \widehat y=\operatorname{Fit}_{m_{\rm v},J}
 \bigl((q_j^{\rm c})_{j=0}^{J-1}\bigr).
\]
The final pairs are $(\widehat p_j,\widehat n_j)=(\widehat y(t_j),\widehat\nu(t_j))$,
where $\widehat\nu=(\widehat y_2',-\widehat y_1')^T/|\widehat y'|$.
\subsection{Variable impedance reconstruction}
Re-synthesize at the final pairs,
\[
 \begin{aligned}
 \widehat\alpha_j&=\boldsymbol\alpha_{\rm syn}(\widehat p_j,\widehat n_j),\quad
 \widehat U_j=\mathsf M^{\rm meas}\widehat\alpha_j,\quad \widehat U_{j,\ell}=(\widehat U_j)_\ell,\\
 \widehat\alpha&=[\widehat\alpha_j]_{j=0}^{J-1}\in\C^{M\times J},\qquad
 \widehat U=[\widehat U_j]_{j=0}^{J-1}\in\C^{N\times J}.
 \end{aligned}
\]
Set $a_{j,\ell}=\widehat x_\ell\cdot \widehat n_j$ and
$\mathcal S_j=\{\ell:a_{j,\ell}\ge1/2\}$. The dephased pairs are

\begin{equation}\label{eq:vp-pairs}
	\begin{aligned}
		V_{+,j,\ell}&=e^{\ii k\widehat x_\ell\cdot \widehat p_j}\widehat U_{j,\ell},
		& V_{-,j,\ell}&=e^{-\ii k\widehat x_\ell\cdot \widehat p_j}\widehat U_{j,\bar\ell},\\
		D_{j,\ell}&=V_{+,j,\ell}-V_{-,j,\ell},
		& H_{j,\ell}&=-a_{j,\ell}(V_{+,j,\ell}+V_{-,j,\ell}).
	\end{aligned}
\end{equation}
We denote $D_j=(D_{j,\ell})_{\ell\in\mathcal S_j}$ and
$H_j=(H_{j,\ell})_{\ell\in\mathcal S_j}$.
For the exactly focused tangent template, the paired-reflection
identity \eqref{eq:paired-reflection-identity} gives
$H_j=\lambda_0D_j$ with local impedance $\lambda_0$. This relation
eliminates the common complex scale. Section~\ref{sec:error-pairing}
estimates its defect for $D_j,H_j$ formed from the re-synthesized
data on the final geometry. Use the prior $\mathcal K$ selected
in Step~2. At each node, require the denominator $Q_j$ of the
linear estimate to pass the test with prescribed $\eta_Q>0$,
\begin{equation}\label{eq:algorithm-pair-energy}
 Q_j=\|D_j\|_2^2>\eta_Q\|\widehat U_j\|_2^2.
\end{equation}
If any node fails \eqref{eq:algorithm-pair-energy}, return the
reconstructed boundary and normal. When all nodes pass, set
\begin{equation}\label{eq:current-material-initial}
 \lambda_j^{\rm raw}=\frac{\sum_{\ell\in\mathcal S_j}\overline{D_{j,\ell}}H_{j,\ell}}{Q_j},\quad \lambda_j^{(0)}=\Pi_{\mathcal K}\lambda_j^{\rm raw},
\end{equation}
where $\Pi_{\mathcal K}$ denotes Euclidean projection onto $\mathcal K$.
Recompute the curvature $\widehat\kappa$ on the final Fourier curve
and set $\mathcal J_{\rm m}=\{j:\widehat\kappa(t_j)\ge\kappa_{\min}\}$,
with the threshold from \eqref{eq:algorithm-curvature-screen}.
For $j\in\mathcal J_{\rm m}$, set $\widehat R_j=1/\widehat\kappa(t_j)$
and $\widehat K_j=k\widehat R_j$. For the circle with impedance
$\lambda$, evaluate \eqref{eq:circle-field} at the final pair
$(\widehat p_j,\widehat n_j)$ with $K_j=\widehat K_j$ and $\zeta=0$.
Use its dephased samples $W_{j,\ell},W_{j,\bar\ell}$ in place of
$V_{+,j,\ell},V_{-,j,\ell}$ in \eqref{eq:vp-pairs}. Denote the
resulting unprojected estimate in \eqref{eq:current-material-initial}
by $\mathcal P_j(\lambda)$, and set
$b_j^{\rm c}(\lambda)=\mathcal P_j(\lambda)-\lambda$.
The denominator of $\mathcal P_j(\lambda)$ is
$\sum_{\ell\in\mathcal S_j}|W_{j,\ell}-W_{j,\bar\ell}|^2$.
If it vanishes at $\lambda=\lambda_j^{(0)}$ for any
$j\in\mathcal J_{\rm m}$, return the reconstructed boundary and normal.
When the required circle denominators are positive, the inputs to
the impedance spline fit are
\begin{equation}\label{eq:circle-material-correction}
 \widetilde\lambda_j=\begin{cases}
 \Pi_{\mathcal K}[\lambda_j^{(0)}-b_j^{\rm c}(\lambda_j^{(0)})],
       &j\in\mathcal J_{\rm m},\\
 \lambda_j^{(0)},&j\notin\mathcal J_{\rm m}.
 \end{cases}
\end{equation}
For an integer $K_{\rm spl}\ge4$ and $\boldsymbol\eta\in\mathcal K^{K_{\rm spl}}$, define the periodic cubic spline
\cite{deBoor2001}
on $\mathbb T=\R/(2\pi\mathbb Z)$ by
\begin{equation}\label{eq:variable-material-family}
	\begin{aligned}
 \ell_{\boldsymbol\eta}(t)
		&=\sum_{r=0}^{K_{\rm spl}-1}\psi_r(t)\eta_r,\quad \psi_r(t)=\sum_{m\in\mathbb Z}\beta_3\bigl(K_{\rm spl}t/(2\pi)-r-mK_{\rm spl}\bigr),\\
 \beta_3(u)
		&=\frac{(2-|u|)_+^3-4(1-|u|)_+^3}{6},\qquad
		P_{jr}=\psi_r(t_j).
\end{aligned}
\end{equation}
Here $P\in\R^{J\times K_{\rm spl}}$ is the sampling matrix.
With the cyclic-difference matrix $L\in\R^{K_{\rm spl}\times K_{\rm spl}}$
defined by $(L\boldsymbol\eta)_r=\eta_{r-1}-2\eta_r+\eta_{r+1}$ and weights
$\bar\omega_j=\tfrac12\bigl(|\widehat p_j-\widehat p_{j-1}|+|\widehat p_{j+1}-\widehat p_j|\bigr)$, $\omega_j=\bar\omega_j/\sum_{r=0}^{J-1}\bar\omega_r$,
we fit $\widetilde\lambda_j$ by regularized least squares
\cite{Bjorck1996}:
\begin{equation}\label{eq:spline-material-objective}
 \underset{\boldsymbol\eta\in\mathcal K^{K_{\rm spl}}}{\operatorname{minimize}} \left[ \sum_j \omega_j|(P\boldsymbol\eta)_j-\widetilde\lambda_j|^2 +\frac{\tau_{\rm reg}^2}{K_{\rm spl}}\|L\boldsymbol\eta\|_2^2 \right],\quad \tau_{\rm reg}=\sqrt{0.1}\,d_\delta \frac{\|\widehat\alpha\|_{\rm F}}{\|\widehat U\|_{\rm F}}.
\end{equation}
Let $\widehat{\boldsymbol\eta}$ be the computed control vector for
\eqref{eq:spline-material-objective}. Proposition~\ref{prop:spline-error}
bounds the fit error using the objective excess relative to an
admissible comparison spline. Return the boundary
$\widehat\Gamma=\widehat y(\mathbb T)$ and its outward normal
$\widehat\nu$. When the data and circle denominator tests both pass,
also return $\widehat\lambda(\widehat y(t))=\ell_{\widehat{\boldsymbol\eta}}(t)$.

\begin{algorithm}[!htbp]
\caption{Hann-FIRE: joint shape and Robin impedance reconstruction}\label{alg:main}
\normalfont
\textbf{Input:} $\mathsf M^{\rm meas}$, $k$, angular grids, $\delta$,
prior $\mathcal A_\lambda$ and the parameters in
Sections~\ref{subsec:workflow} and~\ref{subsec:hann-indicator}.
\begin{enumerate}[label=\textup{\arabic*.},leftmargin=*,itemsep=2pt]
\item \emph{Initial geometry:} evaluate the scan indicator
\eqref{eq:focused-boundary-discrete} using \eqref{eq:discretesynthesis}
and the energy test \eqref{eq:algorithm-energy-tolerance}. Obtain
$P_h,K_h,z_{\rm c},R_h,r_{\min}$ by
\eqref{eq:algorithm-Hann-region}--\eqref{eq:algorithm-center-radius}.
Scan by \eqref{eq:algorithm-first-scan} and \eqref{eq:algorithm-second-scan},
fitting by \eqref{eq:algorithm-radial-fit} and differentiating after each scan
to obtain the initial pairs $(p_j^{(0)},n_j^{(0)})$.
\item \emph{Classification and refinement:} form $U_j^{(0)}$ by
\eqref{eq:step5-initial-data} and select $\mathcal K$ by
\eqref{eq:amplitude-type-fits}--\eqref{eq:amplitude-type-decision}.
In rounds $r=0,1$, fit the fixed synthesized column $U_j^{(r)}$ by
\eqref{eq:vp-objective} and update by \eqref{eq:complex-two-vp}.
For $j\in\mathcal J_{\rm c}$ in \eqref{eq:algorithm-curvature-screen},
re-synthesize at $(p_j,n_j)=(p_j^{(2)},n_j^{(2)})$ and fit by
\eqref{eq:circle-pair-objective} with $E_j>0$ and positive
model-pair energies. Set $q_j^{\rm c}=p_j-(\widehat\zeta_j/k)n_j$
on $\mathcal J_{\rm c}$ and $q_j^{\rm c}=p_j$ elsewhere. Refit these
points to obtain $(\widehat p_j,\widehat n_j)$.
\item \emph{Impedance recovery:} re-synthesize at the final pairs and
form $D_j,H_j$ by \eqref{eq:vp-pairs}. Test \eqref{eq:algorithm-pair-energy}
before computing $\lambda_j^{(0)}$ by \eqref{eq:current-material-initial}.
Apply \eqref{eq:circle-material-correction} with indices $\mathcal J_{\rm m}$
from the final curve and positive denominators for
$\mathcal P_j(\lambda_j^{(0)})$. If either denominator test fails at
any required node, return the boundary and normal. Otherwise
fit $\widehat{\boldsymbol\eta}$ by \eqref{eq:spline-material-objective}.
\end{enumerate}
\textbf{Output:} The boundary $\widehat\Gamma=\widehat y(\mathbb T)$
and its outward normal $\widehat\nu$. If both Step~3 tests pass, also
return $\widehat\lambda(\widehat y(t))=\ell_{\widehat{\boldsymbol\eta}}(t)$.
\end{algorithm}

\FloatBarrier
\section{Stability and error propagation of Hann-FIRE}\label{sec:inverse}
We derive error bounds for the reconstructed boundary, normals, and
impedance, accounting separately for the continuous model error in
Section~\ref{sec:models} and the synthesis errors in
Proposition~\ref{prop:coherent-synthesis}. The analysis follows the three steps of
Algorithm~\ref{alg:main}: scan localization and Fourier fitting,
local position corrections, and antipodal impedance estimation.
The scan estimates require separated reference peaks and adequate
scan coverage. The subsequent corrections require the computed
solutions to lie on the specified local branches, with sufficiently
accurate angular sampling and nondegenerate paired denominators.
The results quantify error propagation under these conditions;
they do not assert that every initialization reaches such a branch.
Assume that the reference center $c=z_{\rm c}$ is in $D$. Parameterize
the true boundary about this center by
\begin{equation}\label{eq:error-radial-truth}
 y(t)=c+r(t)e(t),\qquad r\in C^{2,\alpha}(\mathbb T),\qquad
 r_*=\min_{\mathbb T}r>0.
\end{equation}
Then $|y'(t)|\ge r_*$. We first estimate the scan and Fourier fitting
errors in Step~1 of Algorithm~\ref{alg:main}. These estimates provide
the initial boundary and normals for Step~2.

\subsection{Data perturbations and scan localization}\label{sec:error-scans}
We use the sampled norm of Section~\ref{subsec:direct}.
On even uniform incident grids with $M\ge6$, the term $e_{\rm mat}$
in \eqref{eq:error-raw-matrix-budget} bounds the propagated matrix
perturbation $\mathsf E^{\rm meas}\boldsymbol\alpha_{\rm syn}$.
The scan estimate also uses the differences defined in
\eqref{eq:scan-error-components}.

Let $z(s)$, $s\in I$, parameterize a scan line by arclength, with
fixed Hann axis $\mu=-d_\beta$ and intersection $y_0=z(s_0)\in\Gamma$.
Here $s$ is the local scan-line arclength coordinate.
For $\xi=k(s-s_0)\in I_\xi=k(I-s_0)$, the measured profile is
\[
 I_N(\xi)=\mathcal I_{F,N}
 \bigl(z(s_0+\xi/k);\beta\bigr).
\]
Let $I_{\rm ref}$ be the continuous tangent reference indicator
on the same scan line. In \eqref{eq:scan-error-components},
$\epsilon_{\rm mod}$ compares the samples of the continuous obstacle
far field and the tangent template, and $\epsilon_{\rm ang}$ compares
the noiseless finite-incidence column with the samples under continuous
incidence. Both use $\|\cdot\|_N$ and are uniform on $I$. The term
$\epsilon_{\rm rec}$ compares the values of the tangent indicator
computed by the sums in \eqref{eq:focused-boundary-discrete} and the
integrals in \eqref{eq:focused-boundary-indicator}.

\begin{theorem}\label{thm:scan-error}
Set $\epsilon_{\rm total}=\epsilon_{\rm mod}+\epsilon_{\rm ang}+e_{\rm mat}$.
If the sampled reference field has norm at least $S_*>0$ on $I$ and
$\epsilon_{\rm total}\le S_*/4$, then
\begin{equation}\label{eq:error-scan-budget}
 \|I_N-I_{\rm ref}\|_{L^\infty(I_\xi)}
 \le\epsilon_{\rm scan}:=4\epsilon_{\rm total}/S_*+\epsilon_{\rm rec}.
\end{equation}
Let $\xi_*$ be an interior maximum of $I_{\rm ref}$. Assume that
on an interval $I_{\rm pk}\subset I_\xi$ containing $\xi_*$,
\[
 I_{\rm ref}(\xi_*)-I_{\rm ref}(\xi)\ge c_{\rm pk}|\xi-\xi_*|^2,
 \qquad |I_{\rm ref}''(\xi)|\le L_{\rm pk},\qquad c_{\rm pk}>0,
\]
and that $I_{\rm ref}(\xi_*)-I_{\rm ref}(\xi)\ge g_{\rm pk}>0$
outside $I_{\rm pk}$ in $I_\xi$. Suppose $I_{\rm pk}$ contains an
eligible coarse node, and let $h_g$ be the distance from $\xi_*$
to the nearest such node. Let the selected coarse node
$\widehat\xi_{\rm node}$ attain the largest eligible $I_N$ value
to within $\omega_{\rm scan}\ge0$. If
\[
 \epsilon_{\rm pk}:=2\epsilon_{\rm scan}
           +\tfrac12 L_{\rm pk}h_g^2+\omega_{\rm scan}<g_{\rm pk},
\]
then $\widehat\xi_{\rm node}\in I_{\rm pk}$. If the final refinement
moves this node by at most $\Delta_f/2$ in physical distance, the
returned point satisfies
\begin{equation}\label{eq:error-line-position}
 |\widehat z-y_0|
 \le b_{\rm pk}+\frac1k\sqrt{\frac{\epsilon_{\rm pk}}{c_{\rm pk}}}
       +\frac{\Delta_f}{2},\qquad b_{\rm pk}=|\xi_*|/k .
\end{equation}
\end{theorem}
\begin{proof}
By \eqref{eq:error-raw-matrix-budget}, the two field error bounds,
Lemma~\ref{lem:normalized} and receiving quadrature,
$\|I_N-I_{\rm ref}\|_\infty\le4\epsilon_{\rm total}/S_*+\epsilon_{\rm rec}$.
For a nearest eligible node $\xi_g\in I_{\rm pk}$, Taylor's formula gives
$I_{\rm ref}(\xi_*)-I_{\rm ref}(\xi_g)\le L_{\rm pk}h_g^2/2$ since
$I_{\rm ref}'(\xi_*)=0$. With $I_N(\xi_g)-I_N(\widehat\xi_{\rm node})\le\omega_{\rm scan}$,
\[
 I_{\rm ref}(\xi_*)-I_{\rm ref}(\widehat\xi_{\rm node})
 \le L_{\rm pk}h_g^2/2+2\epsilon_{\rm scan}+\omega_{\rm scan}=\epsilon_{\rm pk}<g_{\rm pk}.
\]
Thus $\widehat\xi_{\rm node}\in I_{\rm pk}$ and
$c_{\rm pk}|\widehat\xi_{\rm node}-\xi_*|^2\le\epsilon_{\rm pk}$. Refinement gives
\[
 |\widehat z-y_0|\le\frac{|\widehat\xi_{\rm node}|}{k}+\frac{\Delta_f}{2}
 \le\frac{|\xi_*|}{k}+\frac1k\sqrt{\epsilon_{\rm pk}/c_{\rm pk}}+\frac{\Delta_f}{2}.
\]
\end{proof}

For an aligned scan $z(s)=y_0+(s-s_0)\nu_0$ with $-d_\beta=\nu_0$,
the reference profile is $I_{\rm ref}=I_{\rm tan}$, where
\begin{equation}\label{eq:error-changing-focus-profile}
 I_{\rm tan}(\xi)=
 \frac{\left|\int_{\mathbb S^1}A_{\lambda_0}(a)e^{\ii(|a|+a)\xi}\,ds\right|^2}
 {2\pi\int_{\mathbb S^1}|A_{\lambda_0}(a)|^2\,ds},
 \qquad a=\widehat x\cdot\nu_0 .
\end{equation}
For $|\xi|\le Z$ and the sampling conditions of Lemma~\ref{lem:defocus-sampling}, Theorem~\ref{thm:uniform-defocus} gives
$\epsilon_{\rm mod}\le C_Zk^{-9/14}$. Other scan directions require
a bound on the normal mismatch. As real $\lambda_0\downarrow0$,
$A_{\lambda_0}(a)\to-\operatorname{sgn}(a)a^2$,
$I_{\rm tan}(0)\to0$ and $I_{\rm tan}''(0)\to256/(27\pi^2)>0$.
The peak can therefore be displaced from the intersection.
For finitely many equal maxima, the proof bounds the distance to their
set $\mathcal P$ under the same quadratic drop in distance to $\mathcal P$
and a positive gap outside its peak neighborhoods. One may use
$b_{\rm pk}=k^{-1}\max_{\xi_*\in\mathcal P}|\xi_*|$.

\subsection{Initial boundary and normal estimates}\label{sec:error-initial}
For the parallel scans in Step~1, take $\epsilon_I$ to be the largest
bound in \eqref{eq:error-scan-budget}. Under its geometric and peak
assumptions, Proposition~\ref{prop:parallel-center-stability}
then bounds the error in the hull and its centroid $z_{\rm c}$.
In particular, $z_{\rm c}\in D$ if the reference centroid $c_0\in D$
and $|z_{\rm c}-c_0|<\operatorname{dist}(c_0,\partial D)$.

For the radial Fourier fit \eqref{eq:algorithm-radial-fit}, set
$t_\ell=2\pi\ell/N_\Gamma$ and
\[
 (\mathcal T_{m,N_\Gamma}r)(t)=
 \sum_{|n|\le m}\left(\frac1{N_\Gamma}
 \sum_{\ell=0}^{N_\Gamma-1}r(t_\ell)e^{-\ii nt_\ell}\right)e^{\ii nt},
 \qquad m<N_\Gamma/2 .
\]
Write $A_{m,N_\Gamma}^{(q)}=\|(\mathcal T_{m,N_\Gamma}r-r)^{(q)}\|_\infty$
for $q=0,1,2$, with the norm over $\mathbb T$.
For the polar radius $r\in C^{2,\alpha}(\mathbb T)$ in
\eqref{eq:error-radial-truth}, the H\"older regularity of $r''$ gives
the Fourier approximation rates in Lemma~\ref{lem:holder-Fourier} \cite{DeVoreLorentz1993,Trefethen2019}.

\begin{lemma}\label{lem:fit-normal}
Suppose the reconstructed nodes lie within $e_{\rm node}<r_*/2$ of
$\Gamma$. Let $h_\theta$ be the largest gap between successive polar
angles about $c$, including the gap across $2\pi$. Set
\[
 \begin{aligned}
 \varepsilon_r&=C_r e_{\rm node}+\tfrac18\|r''\|_\infty h_\theta^2,
 & C_r&=1+\pi\|r'\|_\infty/r_*,\\
 E_{m,N_\Gamma}&=A_{m,N_\Gamma}^{(0)}+(2m+1)\varepsilon_r,
 & T_{m,N_\Gamma}&=A_{m,N_\Gamma}^{(1)}+m(m+1)\varepsilon_r .
 \end{aligned}
\]
The fitted curve satisfies
\[
 \|\widehat y-y\|_\infty\le E_{m,N_\Gamma},\qquad
 \|\widehat y'-y'\|_\infty\le E_{m,N_\Gamma}+T_{m,N_\Gamma}.
\]
If $E_{m,N_\Gamma}+T_{m,N_\Gamma}<r_*/2$, its outward normal satisfies
\begin{equation}\label{eq:error-fit-normal}
 \|\widehat\nu-\nu\|_\infty\le\epsilon_{\nu,m,N_\Gamma}
 :=2(E_{m,N_\Gamma}+T_{m,N_\Gamma})/r_* .
\end{equation}
\end{lemma}
\begin{proof}
The nodal radius error is at most $C_r e_{\rm node}$; interpolation adds
$\|r''\|_\infty h_\theta^2/8$ (Appendix~\ref{app:numerical-error-details}).
Thus $\max_\ell|\widetilde\rho_\ell-r(t_\ell)|\le\varepsilon_r$, and each
Fourier coefficient of the perturbation has modulus at most $\varepsilon_r$.
Summing the retained modes and their derivatives yields
\[
 \|r_m-r\|_\infty\le A_{m,N_\Gamma}^{(0)}+(2m+1)\varepsilon_r=E_{m,N_\Gamma},
\]
\[
 \|r_m'-r'\|_\infty\le A_{m,N_\Gamma}^{(1)}+\varepsilon_r\sum_{|n|\le m}|n|=T_{m,N_\Gamma}.
\]
Since $y'=r'e+re'$, $\|\widehat y'-y'\|_\infty\le E_{m,N_\Gamma}+T_{m,N_\Gamma}$.
Rotation and normalization of the nonzero tangents give
$\|\widehat\nu-\nu\|_\infty\le2\|\widehat y'-y'\|_\infty/r_*$, proving the claim.
\end{proof}

For the radial scans in \eqref{eq:algorithm-first-scan}, suppose
$r(t_j)\in[r_{\min},R_h]$ and Theorem~\ref{thm:scan-error} applies.
Let $\varepsilon_{\rm rad}$ be the largest bound in \eqref{eq:error-line-position} and
$h_{\theta,1}$ the largest cyclic gap of the selected nodes. Under the
hypotheses of Lemma~\ref{lem:fit-normal}, the first fit has errors
\[
 E_1=E_{m_1,N_1}(\varepsilon_{\rm rad},h_{\theta,1}),\qquad
 \epsilon_{\nu,1}=\epsilon_{\nu,m_1,N_1}(\varepsilon_{\rm rad},h_{\theta,1}).
\]
If each normal scan in \eqref{eq:algorithm-second-scan} covers
$[-E_1/\sigma,E_1/\sigma]$ and its signed-distance derivative is
at least $\sigma>0$ there, it intersects $\Gamma$ within $E_1/\sigma$
of its starting point (Appendix~\ref{app:numerical-error-details}).
When the same scan and fit hypotheses hold, let $\varepsilon_{\rm nor}$ and $h_{\theta,2}$
be the corresponding bounds for the normal scans. The initial pairs
$(p_j^{(0)},n_j^{(0)})$ of Step~2 then have position and normal errors bounded by
\[
 E_2=E_{m_2,N_2}(\varepsilon_{\rm nor},h_{\theta,2}),\qquad
 \epsilon_{\nu,2}=\epsilon_{\nu,m_2,N_2}(\varepsilon_{\rm nor},h_{\theta,2}).
\]

\subsection{Amplitude classification}\label{sec:error-amplitude}
Step~2 selects the impedance constraint from the normalized amplitudes
$f=(f_j^{\rm amp})_j$ on the initial boundary. By
\eqref{eq:amplitude-identifiability}, the amplitudes are invariant
under conjugation. In the norm $\|u\|^2=\sum_j \omega_j^{(0)}\|u_j\|_2^2$, let $d_R$ and $d_C$
be the distances to the amplitude families for real and complex
impedance in \eqref{eq:amplitude-type-fits}, respectively.
Each family consists of vectors
$(g_j b_j^{\rm amp}(\lambda_j))_j$ with $g_j\ge0$ and each $\lambda_j$
in the corresponding admissible set. Exact minimization gives
$R_{\rm amp}=d_R(f)^2$ and $C_{\rm amp}=d_C(f)^2$.

For an admissible comparison impedance $\lambda_j^\dagger$, set
\[
 f_j^\dagger=b_j^{\rm amp}(\lambda_j^\dagger)/
              \|b_j^{\rm amp}(\lambda_j^\dagger)\|_2 .
\]
The vector $f^\dagger=(f_j^\dagger)_j$ belongs to the complex amplitude
family, since $\lambda$ and $\overline\lambda$ give the same amplitudes
in \eqref{eq:amplitude-identifiability}. Hence $d_C(f^\dagger)=0$.
Let $\|f-f^\dagger\|\le\epsilon_A$, where $\epsilon_A$ includes the
model, geometry, discretization and measurement errors, and set
$\Delta_R=d_R(f^\dagger)$. The triangle inequality gives
\begin{equation}\label{eq:amplitude-margin}
 d_R(f)\ge(\Delta_R-\epsilon_A)_+,\qquad d_C(f)\le\epsilon_A .
\end{equation}
With $L_R=(\Delta_R-\epsilon_A)_+^2$, the complex constraint is selected if
\[
 L_R-\epsilon_A^2>\max\{\gamma_N,0.10L_R\}.
\]
Indeed, $R_{\rm amp}\ge L_R>0$ and $C_{\rm amp}\le\epsilon_A^2$, so $R_{\rm amp}-C_{\rm amp}>\gamma_N$ and
$G=1-C_{\rm amp}/R_{\rm amp}\ge1-\epsilon_A^2/L_R>0.10$ in \eqref{eq:amplitude-type-decision}.
For real comparison data, $d_R(f^\dagger)=0$ gives $R_{\rm amp}-C_{\rm amp}\le R_{\rm amp}\le\epsilon_A^2$.
Thus $\epsilon_A^2\le\gamma_N$ suffices for the real constraint.
Appendix~\ref{app:numerical-error-details} treats finite
optimization errors.

\subsection{Two position VP corrections}\label{sec:error-vp}
At node $j$ in round $r=0,1$, let $(p,n)=(p_j^{(r)},n_j^{(r)})$
and $U=\mathsf M^{\rm meas}\boldsymbol\alpha_{\rm syn}(p,n)$.
With $v_j$ given by \eqref{eq:vp-defocus} at pair $(p,n)$,
we set
\[
 \beta_j=\|U\|_N>0,\qquad f=\frac{\sqrt{2\pi/N}}{\beta_j}U,\qquad
 v(\theta)=\sqrt{2\pi/N}\,v_j(\zeta/k,\lambda).
\]
Here $\theta$ denotes a real optimization vector (not an angular grid
coordinate): $\theta=(\zeta,\lambda_R)$ on the real branch and
$\theta=(\zeta,\lambda_R,\lambda_I)$ on the complex branch, with $\zeta=ks$.
For $P_v=vv^*/\|v\|_2^2$, the normalized objective
is $\|(I-P_{v(\theta)})f\|_2^2=(2\pi/N)\Phi_j/\beta_j^2$
with $\Phi_j$ from \eqref{eq:vp-objective}.
For an admissible comparison parameter $\theta^\dagger$ and complex
scalar $c^\dagger$, define
$R_0(\theta)=(I-P_{v(\theta)})c^\dagger v(\theta^\dagger)$.

\begin{theorem}\label{thm:vp-local}
	Suppose $f=c^\dagger v(\theta^\dagger)+e$ with $\|e\|_2\le\epsilon$.
	Let $\widehat\theta$ be the VP estimate, with residual
	$\rho=\|(I-P_{v(\widehat\theta)})f\|_2$.
	Let $\sigma>0$ be the smallest singular value of the real Jacobian
	$DR_0(\theta^\dagger)$, formed by stacking the real and imaginary parts.
	If $DR_0$ is $L$-Lipschitz on the segment joining $\theta^\dagger$
	and $\widehat\theta$, and $L\|\widehat\theta-\theta^\dagger\|\le\sigma$,
	then
	\begin{equation}\label{eq:vp-local-bound}
		\|\widehat\theta-\theta^\dagger\|
		\le\frac{2}{\sigma}(\rho+\epsilon),\qquad
		|\widehat s-s^\dagger|\le\frac{2}{k\sigma}(\rho+\epsilon).
	\end{equation}
	If the normalized objective at $\widehat\theta$ is at most its value
	at $\theta^\dagger$ plus $\omega_{\rm opt}\ge0$, then
	$\rho\le\sqrt{\epsilon^2+\omega_{\rm opt}}$.
\end{theorem}
\begin{proof}
Put $d=\|\widehat\theta-\theta^\dagger\|$. Since $R_0(\theta^\dagger)=0$,
Taylor's formula and $Ld\le\sigma$ give
\[
 \sigma d/2\le\sigma d-Ld^2/2\le\|R_0(\widehat\theta)\|_2
 =\|(I-P_{v(\widehat\theta)})(f-e)\|_2\le\rho+\epsilon.
\]
This gives \eqref{eq:vp-local-bound} since $|\widehat s-s^\dagger|\le d/k$.
Orthogonal projection \cite{Bjorck1996} also gives
\[
 \|(I-P_{v(\theta^\dagger)})f\|_2^2
 =\|(I-P_{v(\theta^\dagger)})e\|_2^2\le\epsilon^2,
 \qquad \rho^2\le\epsilon^2+\omega_{\rm opt}.
\]
\end{proof}

\begin{corollary}\label{cor:vp-frequency}
	Let $y_j^\dagger=p-s_j^\dagger n\in\Gamma$, with $|ks_j^\dagger|\le3$
	and $\lambda(y_j^\dagger)\in\mathcal K$.
	Let $\theta^\dagger$ correspond to $(ks_j^\dagger,\lambda(y_j^\dagger))$
	and set $\delta_{\nu,j}=|n-\nu(y_j^\dagger)|$.	
	Suppose $\Gamma\subset\overline{B(x_c,R)}$, the receiving grid is
	even and uniform with $N\ge\max\{12,4kR+4\}$, and
	$\beta_j\asymp k^{-1/2}$. Assume the local hypotheses of
	Theorem~\ref{thm:vp-local} and that the normalized objective at
	$\widehat\theta$ exceeds its value at $\theta^\dagger$ by at most
	$\omega_{{\rm opt},j}\ge0$. Then
	\begin{equation}\label{eq:vp-frequency-bound}
		|\widehat s_j-s_j^\dagger|\le C\left[
		k^{-8/7}+k^{-1/2}\delta_{\nu,j}+
		\frac{\epsilon_{{\rm data},j}+\epsilon_{{\rm ang},j}
			+\sqrt{\omega_{{\rm opt},j}}}{k}\right].
	\end{equation}
	Here $\epsilon_{{\rm data},j}$ and $\epsilon_{{\rm ang},j}$ denote
	the measurement and incident discretization errors, respectively,
	in the norm $\|\cdot\|_N/\beta_j$.
\end{corollary}
\begin{proof}
Here $c^\dagger=8\ii\gamma_k/\beta_j$ and $|c^\dagger|\asymp1$.
Differentiating $P_vv=v$ at $\theta^\dagger$ yields
$DR_0=-c^\dagger(I-P_v)Dv$. \eqref{eq:defocus-information-lower} gives $\sigma\ge c_*>0$.
By \eqref{eq:vp-local-bound} and \eqref{eq:defocus-normal-budget}, with $\rho\le\epsilon+\sqrt{\omega_{{\rm opt},j}}$,
\[
 \begin{aligned}
 |\widehat s_j-s_j^\dagger|&\le\frac{2}{k\sigma}(2\epsilon+\sqrt{\omega_{{\rm opt},j}})\\
 &\le C\left[k^{-8/7}+k^{-1/2}\delta_{\nu,j}
 +\frac{\epsilon_{{\rm data},j}+\epsilon_{{\rm ang},j}+\sqrt{\omega_{{\rm opt},j}}}{k}\right].
 \end{aligned}
\]
\end{proof}

In \eqref{eq:vp-frequency-bound}, the $O(k^{-8/7})$ term combines the
$O(k^{-1/7})$ aligned-model contribution to the normalized error with
the factor $k^{-1}$ that converts an error in $ks$ into an error in
the displacement $s$.

\begin{remark}\label{rem:subwavelength-localization}
Suppose the local conditioning constants in
Corollary~\ref{cor:vp-frequency} are uniform in $k$.
If $\delta_{\nu,j}=o(k^{-1/2})$ and
$\epsilon_{{\rm data},j}+\epsilon_{{\rm ang},j}
+\sqrt{\omega_{{\rm opt},j}}=o(1)$, then
\eqref{eq:vp-frequency-bound} gives
$|\widehat s_j-s_j^\dagger|=o(k^{-1})$.
For $\delta_{\nu,j}=\epsilon_{{\rm data},j}=\epsilon_{{\rm ang},j}
=\omega_{{\rm opt},j}=0$, \eqref{eq:vp-frequency-bound} gives the
local displacement bound $O(k^{-8/7})$.
This is a local boundary-position estimate; the errors in the fitted
curve and its normals are subsequently controlled by the Fourier estimates.
The factor $k^{-1}$ comes from converting the scaled phase parameter
$\zeta=ks$ to physical displacement. A fixed relative matrix-noise
level alone does not imply the required decay of the normalized
column errors.
\end{remark}

If the current fit has position and normal error bounds $E$ and
$\epsilon_\nu$ at $t_j$, then $|y(t_j)-y_j^\dagger|\le E+|s_j^\dagger|$
and hence
\[
\delta_{\nu,j}\le\epsilon_\nu+
\operatorname{Lip}_\Gamma(\nu)(E+|s_j^\dagger|),
\]
where $\operatorname{Lip}_\Gamma(\nu)$ is the Lipschitz constant of
$\nu$ in chord distance.

\subsection{Circle-pair correction and final geometry}\label{sec:error-circle}
For the circle correction, we use $(p_j,n_j)=(p_j^{(2)},n_j^{(2)})$
from the second VP fit for $j\in\mathcal J_{\rm c}$.
Let $\mathcal R_j(\theta)$ collect the real and imaginary parts of
the normalized pair residuals in \eqref{eq:circle-pair-objective}.
Then $\|\mathcal R_j(\theta)\|_2^2=\Psi_j(\zeta,\lambda)$.

\begin{theorem}\label{thm:circle-position}
For $j\in\mathcal J_{\rm c}$, let
$y_j^*=p_j-s_j^*n_j\in\Gamma$, with $|ks_j^*|\le3$ and
$\lambda(y_j^*)\in\mathcal K$, and denote the corresponding
parameter vector by $\theta_j^*$.
Let $\widehat\theta_j$ be the parameter vector for the computed pair
$(\widehat\zeta_j,\lambda_j^{\rm circ})$, and set
$\varepsilon_j=\|\mathcal R_j(\theta_j^*)\|_2$.
	
	Assume the model pairs are nonzero and $D\mathcal R_j$ is
	$L_j$-Lipschitz along the segment joining $\theta_j^*$ and
	$\widehat\theta_j$. Let $\sigma_j>0$ be the smallest singular value
	of $D\mathcal R_j(\theta_j^*)$. If
	$L_j\|\widehat\theta_j-\theta_j^*\|\le\sigma_j$ and
	$\Psi_j(\widehat\zeta_j,\lambda_j^{\rm circ})
	\le\varepsilon_j^2+\omega_{{\rm c},j}$ with $\omega_{{\rm c},j}\ge0$,
	then
	\begin{equation}\label{eq:circle-position-bound}
		|\widehat\zeta_j/k-s_j^*|\le\frac{2}{k\sigma_j}
		\left(\varepsilon_j+\sqrt{\varepsilon_j^2+\omega_{{\rm c},j}}\right).
	\end{equation}
	
	Assume $R_j\in[R_-,R_+]$ for fixed $0<R_-\le R_+<\infty$,
	the comparison and sampling hypotheses of
	Proposition~\ref{prop:circle-comparison} and Lemma~\ref{lem:defocus-sampling} hold for the obstacle and circles,
	and $(2\pi/N)E_j\ge c_E/k$ for some $c_E>0$. Then
	\begin{equation}\label{eq:circle-residual-budget}
		\varepsilon_j\le C(k^{-1/7}+\sqrt{k}\,\delta_{\nu,j})
		+\epsilon^{\rm c}_{{\rm data},j}+\epsilon^{\rm c}_{{\rm disc},j},
		\qquad \delta_{\nu,j}=|n_j-\nu(y_j^*)|.
	\end{equation}
Here $\epsilon^{\rm c}_{{\rm data},j}$ bounds the measurement
perturbation in the synthesized obstacle column. The term
$\epsilon^{\rm c}_{{\rm disc},j}$ includes the incident-angle quadrature
errors of both fields and the truncation error of the circle series.
Appendix~\ref{app:circle-details} gives the differences
in $\|\cdot\|_N/\sqrt{(2\pi/N)E_j}$ on the receiving pairs.	
\end{theorem}
\begin{proof}
	Let $d=\|\widehat\theta_j-\theta_j^*\|$. Taylor's formula and the
	triangle inequality give
	\[
	\frac{\sigma_jd}{2}
	\le \|\mathcal R_j(\widehat\theta_j)-\mathcal R_j(\theta_j^*)\|_2
	\le \varepsilon_j+\sqrt{\varepsilon_j^2+\omega_{{\rm c},j}}.
	\]
	Since $|\widehat\zeta_j/k-s_j^*|\le d/k$, this proves
	\eqref{eq:circle-position-bound}.
	
	At $\theta_j^*$, taking the scalar to be one in each pairwise
	least-squares problem bounds $\varepsilon_j$ by the sampled field
	difference on the paired directions divided by $\sqrt{(2\pi/N)E_j}$.
	The model contribution is bounded by $C(k^{-9/14}+\delta_{\nu,j})$
by Appendix~\ref{app:circle-details}. Thus
\[
\begin{aligned}
 \varepsilon_j&\le\frac{C(k^{-9/14}+\delta_{\nu,j})}{\sqrt{(2\pi/N)E_j}}
 +\epsilon^{\rm c}_{{\rm data},j}+\epsilon^{\rm c}_{{\rm disc},j}\\
 &\le C'(k^{-1/7}+\sqrt k\,\delta_{\nu,j})
 +\epsilon^{\rm c}_{{\rm data},j}+\epsilon^{\rm c}_{{\rm disc},j}.
\end{aligned}
\]
\end{proof}
The earlier $E_1,E_2$ refer to the radial and normal-scan fits;
$E^{(r)}$ below refers to VP round $r$. For $r=1,2$, let $b_r$ be the largest nodal bound in
\eqref{eq:vp-local-bound} for VP round $r-1$. The correction and its
comparison point lie on the same unit normal line, so
$\operatorname{dist}(q_j^{(r)},\Gamma)\le b_r$.
For the final fit, let $b_{\rm c}=\max_j b_{{\rm c},j}$, where
$b_{{\rm c},j}$ is the bound in \eqref{eq:circle-position-bound} for
$j\in\mathcal J_{\rm c}$ and equals $E^{(2)}$ otherwise, since
$q_j^{\rm c}=p_j^{(2)}$. Let $h_{\theta,r}$ and $h_{\theta,{\rm c}}$
be the largest cyclic gaps in the polar angles of the corresponding nodes.

If $b_1,b_2,b_{\rm c}<r_*/2$, Lemma~\ref{lem:fit-normal} gives
\begin{equation}\label{eq:two-vp-fourier-bound}
	\begin{aligned}
		E^{(r)}&=E_{m_{\rm v},J}(b_r,h_{\theta,r}),&
		T^{(r)}&=T_{m_{\rm v},J}(b_r,h_{\theta,r}),\quad r=1,2,\\
		E_\Gamma&=E_{m_{\rm v},J}(b_{\rm c},h_{\theta,{\rm c}}),&
		T_\Gamma&=T_{m_{\rm v},J}(b_{\rm c},h_{\theta,{\rm c}}).
	\end{aligned}
\end{equation}
Assume that $E+T<r_*/2$ for each fit. With
$\epsilon_{\nu,\Gamma}=2(E_\Gamma+T_\Gamma)/r_*$, the final fit satisfies
\begin{equation}\label{eq:vp-curve-bound}
	\|\widehat y-y\|_\infty\le E_\Gamma,\qquad
	\|\widehat y'-y'\|_\infty\le E_\Gamma+T_\Gamma,\qquad
	\|\widehat\nu-\nu\|_\infty\le\epsilon_{\nu,\Gamma}.
\end{equation}
For a nearest point $y_\pi\in\Gamma$ to $\widehat y(t)$,
$|y_\pi-y(t)|\le2E_\Gamma$. The corresponding normal error is thus
bounded by $\epsilon_{\nu,\Gamma}+2\operatorname{Lip}_\Gamma(\nu)E_\Gamma$.
Propositions~\ref{prop:curvature-error}
and~\ref{prop:curvature-screen-skip} give the curvature and cutoff estimates.

\subsection{Antipodal impedance recovery}\label{sec:error-pairing}
Step~3 re-synthesizes $\widehat U_j=\mathsf M^{\rm meas}\widehat\alpha_j$ at the
final pair $(\widehat p_j,\widehat n_j)$ and forms $D_j,H_j$ on $\mathcal S_j$ by
\eqref{eq:vp-pairs}. The defect $H_j-\lambda_j^\dagger D_j$ in the exact
identity \eqref{eq:paired-reflection-identity} controls the nodal
impedance estimate for a comparison impedance $\lambda_j^\dagger$.

\begin{lemma}\label{thm:paired-material}
Suppose the pair-energy test \eqref{eq:algorithm-pair-energy} holds
at node $j$.
For a comparison value $\lambda_j^\dagger$, set
$e_j=H_j-\lambda_j^\dagger D_j$ and $b_j=\|e_j\|_2/\sqrt{Q_j}$.
Then the estimate in \eqref{eq:current-material-initial} satisfies
\begin{equation}\label{eq:linear-material-bound}
 |\lambda_j^{\rm raw}-\lambda_j^\dagger|\le b_j .
\end{equation}
For $\lambda_j^\dagger\in\mathcal K$,
\begin{equation}\label{eq:paired-material-bound}
 |\lambda_j^{(0)}-\lambda_j^\dagger|\le b_j .
\end{equation}
For an arbitrary comparison value,
\begin{equation}\label{eq:paired-branch-bound}
 |\lambda_j^{(0)}-\lambda_j^\dagger|
 \le b_j+\operatorname{dist}(\lambda_j^\dagger,\mathcal K).
\end{equation}
\end{lemma}
\begin{proof}
The normal equation $D_j^*(H_j-\lambda_j^{\rm raw}D_j)=0$ gives
\[
 \lambda_j^{\rm raw}-\lambda_j^\dagger=D_j^*e_j/Q_j,\qquad
 |\lambda_j^{\rm raw}-\lambda_j^\dagger|\le\|e_j\|_2/\sqrt{Q_j}=b_j.
\]
Both priors are closed and convex; nonexpansive projection
\cite{BauschkeCombettes2017} gives
$|\lambda_j^{(0)}-\lambda_j^\dagger|\le b_j+|\Pi_{\mathcal K}\lambda_j^\dagger-\lambda_j^\dagger|$
$=b_j+\operatorname{dist}(\lambda_j^\dagger,\mathcal K)$, with the distance
zero for $\lambda_j^\dagger\in\mathcal K$.
\end{proof}
In \eqref{eq:reflection-defect-expansion}, the reference
defect $m_j$ contains the tangent-model and incident quadrature errors.
The differences $\delta V_\pm$ account for the matrix perturbation
and the changes in synthesis weights and receiving phases. The
difference $a-a^\dagger$ measures the change in normal projection.

\subsection{Circle-bias correction and impedance fitting}\label{sec:error-material}
Step~3 recomputes the curvature on the final Fourier curve to form
$\mathcal J_{\rm m}$. At these nodes, $\mathcal P_j(\lambda)$ is the
unconstrained estimate \eqref{eq:current-material-initial} evaluated
on the circle response with $\zeta=0$, radius $\widehat R_j$ and normal
$\widehat n_j$. Its bias is $b_j^{\rm c}(\lambda)=\mathcal P_j(\lambda)-\lambda$.

\begin{proposition}\label{prop:circle-material-error}
Let $\lambda_j^\dagger\in\mathcal K$ and
$e_{0,j}=|\lambda_j^{(0)}-\lambda_j^\dagger|$. For $j\in\mathcal J_{\rm m}$,
set $d_j=|\lambda_j^{\rm raw}-\mathcal P_j(\lambda_j^\dagger)|$ and
$a_j^{\rm proj}=|\lambda_j^{(0)}-\lambda_j^{\rm raw}|$. Assume the circle estimate
has positive denominator and $b_j^{\rm c}$ is $L_{b,j}$-Lipschitz
on the segment from $\lambda_j^\dagger$ to $\lambda_j^{(0)}$.
The corrected impedance satisfies
\begin{equation}\label{eq:corrected-material-bound}
 |\widetilde\lambda_j-\lambda_j^\dagger|\le
 \begin{cases}
 d_j+a_j^{\rm proj}+L_{b,j}e_{0,j},&j\in\mathcal J_{\rm m},\\
 e_{0,j},&j\notin\mathcal J_{\rm m}.
 \end{cases}
\end{equation}
\end{proposition}
\begin{proof}
For $j\in\mathcal J_{\rm m}$, projection fixes $\lambda_j^\dagger$ and
is nonexpansive. Using $b_j^{\rm c}(\lambda)=\mathcal P_j(\lambda)-\lambda$,
\[
\begin{aligned}
 |\widetilde\lambda_j-\lambda_j^\dagger|&\le
 |\lambda_j^{(0)}-b_j^{\rm c}(\lambda_j^{(0)})-\lambda_j^\dagger|\\
 &\le |\lambda_j^{(0)}-\lambda_j^{\rm raw}|+|\lambda_j^{\rm raw}-\mathcal P_j(\lambda_j^\dagger)|
 +|b_j^{\rm c}(\lambda_j^\dagger)-b_j^{\rm c}(\lambda_j^{(0)})|\\
 &\le a_j^{\rm proj}+d_j+L_{b,j}e_{0,j}.
\end{aligned}
\]
Otherwise $\widetilde\lambda_j=\lambda_j^{(0)}$, giving the second case.
\end{proof}

Let $\ell(t)=\lambda(y(t))$ and $\ell_J=(\ell(t_j))_{j=0}^{J-1}$.
Assume each impedance sampling node passes the denominator test and
$\ell(t_j)\in\mathcal K$. Take $\lambda_j^\dagger=\ell(t_j)$ in
\eqref{eq:corrected-material-bound}, and denote its right-hand side by $B_j$.
With the weights $\omega_j$ of the spline fit and $\|u\|_\omega^2=\sum_j \omega_j|u_j|^2$,
the corrected nodal errors satisfy
\begin{equation}\label{eq:material-to-spline-error}
 e:=\|\widetilde\lambda-\ell_J\|_\omega
 \le\left(\sum_j \omega_j B_j^2\right)^{1/2},
 \qquad \widetilde\lambda=(\widetilde\lambda_j)_{j=0}^{J-1}.
\end{equation}

\begin{proposition}\label{prop:spline-error}
Let $\boldsymbol\eta^\dagger\in\mathcal K^{K_{\rm spl}}$ be a comparison control,
and assume the computed objective in \eqref{eq:spline-material-objective}
is at most $\varepsilon_{\rm spl}\ge0$ above its value at $\boldsymbol\eta^\dagger$.
Set $a=\|P\boldsymbol\eta^\dagger-\ell_J\|_\omega$ and
$a_\infty=\|\ell_{\boldsymbol\eta^\dagger}-\ell\|_\infty$. Then
\begin{equation}\label{eq:spline-error}
 \|P\widehat{\boldsymbol\eta}-\ell_J\|_\omega\le e+B_s,\qquad
 B_s=\sqrt{(a+e)^2+\tau_{\rm reg}^2\|L\boldsymbol\eta^\dagger\|_2^2/K_{\rm spl}+\varepsilon_{\rm spl}}.
\end{equation}
If $\kappa_P:=\inf_{\|u\|_2=1}\|Pu\|_\omega>0$, the fitted impedance
also satisfies
\begin{equation}\label{eq:spline-uniform-error}
 \|\ell_{\widehat{\boldsymbol\eta}}-\ell\|_\infty
 \le a_\infty+(a+e+B_s)/\kappa_P .
\end{equation}
\end{proposition}
\begin{proof}
The comparison residual is at most $a+e$. Objective comparison yields
\[
 \|P\widehat{\boldsymbol\eta}-\widetilde\lambda\|_\omega^2
 \le (a+e)^2+\tau_{\rm reg}^2\|L\boldsymbol\eta^\dagger\|_2^2/K_{\rm spl}+\varepsilon_{\rm spl}=B_s^2.
\]
Thus $\|P\widehat{\boldsymbol\eta}-\ell_J\|_\omega\le B_s+e$ and
\[
 \kappa_P\|\widehat{\boldsymbol\eta}-\boldsymbol\eta^\dagger\|_2
 \le\|P(\widehat{\boldsymbol\eta}-\boldsymbol\eta^\dagger)\|_\omega\le B_s+e+a.
\]
The nonnegative spline basis sums to one \cite{deBoor2001}, so for $\kappa_P>0$,
$\|\ell_{\widehat{\boldsymbol\eta}}-\ell\|_\infty\le\|\widehat{\boldsymbol\eta}-\boldsymbol\eta^\dagger\|_2+a_\infty
\le (B_s+e+a)/\kappa_P+a_\infty$.
\end{proof}
For a Lipschitz $\ell$ taking values in $\mathcal K$, the choice
$\eta_r^\dagger=\ell(2\pi r/K_{\rm spl})$ gives $a_\infty\le2h\operatorname{Lip}(\ell)$,
where $h=2\pi/K_{\rm spl}$ and $2h$ is the support radius of each basis function.
Lemma~\ref{lem:spline-gap-certificate} gives computable
bounds for $\varepsilon_{\rm spl}$ and, when $J$ is a multiple of $K_{\rm spl}$, for $\kappa_P$.
If the reference impedance is evaluated at the closest point on
$\Gamma$, add $2\operatorname{Lip}_\Gamma(\lambda)E_\Gamma$ to
\eqref{eq:spline-uniform-error}, assuming the fitted curve lies in a
neighborhood with unique closest points. Since $|\lambda|\ge\lambda_*$,
dividing the resulting uniform bound by $\lambda_*$ bounds the relative
arclength-$L^2$ impedance error.

\section{Conclusions}\label{sec:conclusion}
We have developed Hann-FIRE for the simultaneous reconstruction of a
convex obstacle and its spatially varying Robin impedance from a single
noisy, coherent, full-aperture far-field matrix at a fixed wavenumber.
The localized Hann illumination leads to an explicit two-sided tangent
template. After dephasing, one receiving semicircle provides an
impedance-independent reference, while the other carries the
normal-displacement phase and the local impedance factor. For the
admissible obstacles and impedances, the absolute and template-relative
$L^2(\mathbb S^1)$ approximation errors are $O(k^{-9/14})$ and
$O(k^{-1/7})$, respectively, as $k\to\infty$, uniformly for bounded scaled
normal defocus under true-normal alignment.

The resulting conditional local position bound contains an $O(k^{-8/7})$
contribution from the model error. Under the stated local-branch,
conditioning and sampling assumptions, the local position error is
$o(k^{-1})$ if the normal mismatch is $o(k^{-1/2})$ and the normalized
data and angular-discretization errors and the optimization gap tend
to zero. The analysis also quantifies error propagation through the
Fourier boundary fits, circle correction, antipodal impedance estimation
and periodic spline fitting. The reconstruction uses explicit local
models and requires no repeated global scattering solves.

The present analysis is restricted to convex obstacles and
full-aperture data. The tangent and circle comparisons have the same
proved high-frequency upper-bound order. A sharper quantitative analysis
of the effect of the circle correction remains a direction for further work.
Extending Hann-FIRE and its error analysis to nonconvex geometries and
limited-aperture measurements is a further direction for research.

\FloatBarrier

\clearpage
\appendix
The appendices provide the technical derivations and estimates used in
Sections~\ref{sec:models} and~\ref{sec:inverse}.
Appendix~\ref{app:support} establishes the layer-potential identities and
radial asymptotics of the tangent template.
Appendix~\ref{app:robintech} derives the curved-boundary residual and
far-field estimates for correct focus.
Appendix~\ref{app:uniform-defocus} treats bounded normal defocus, receiving
samples and normal mismatch.
Appendix~\ref{app:circle-details} derives the analytic circle response
and analyzes the pairwise correction.
Appendix~\ref{app:numerical-error-details} supplies the auxiliary
estimates for the three reconstruction steps.

Under the assumptions of Section~\ref{sec:setup}, the physical
comparison uses classical layer-potential regularization. The Fourier
and curvature estimates in Appendix~\ref{app:numerical-error-details}
use H\"older regularity.

\section{Supporting layer-potential identities and radial asymptotics}\label{app:support}
\subsection{Free-space layer multipliers}
We use the layer-potential conventions of
\cite{ColtonKress2019,McLean2000}. The Fourier convention on the
tangent line $n=0$ is
\[\widehat f(\xi)=\int_{\R}f(t)e^{-\ii t\xi}\dd t,\qquad
 f(t)=\frac1{2\pi}\int_{\R}\widehat f(\xi)e^{\ii t\xi}\dd\xi.\]
For $\kappa(\xi)=\sqrt{k^2-\xi^2}$ with $\Im\kappa\ge0$ and
$\kappa>0$ for $|\xi|<k$, the single and double layers have symbols
\begin{equation}\label{eq:flatoperators}
 \widehat{\mathcal S_k^{\mathrm{flat}}q}(\xi,n)=\frac\ii{2\kappa}e^{\ii\kappa|n|}\widehat q(\xi),\qquad
 \widehat{\mathcal D_k^{\mathrm{flat}}q}(\xi,n)=\frac{\operatorname{sgn}n}{2}
 e^{\ii\kappa|n|}\widehat q(\xi).
\end{equation}
These are the free-space layer multipliers. Indeed, the tangential
transform of the outgoing
fundamental solution solves $(\partial_n^2+\kappa^2)\widehat\Phi=-\delta_0$
and has derivative jump $-1$, giving $\ii e^{\ii\kappa|n|}/(2\kappa)$.
Differentiation in the source normal is $-\partial_n$ and gives the
second multiplier. At $|\xi|=k$ the formulas are understood as outgoing
limiting multipliers, with values at single spectral points immaterial.
For the exact untruncated density $q$ in Lemma~\ref{lem:density}, the inverse transforms
are integrable there: $\widehat q=O(\kappa^2)$ as $|\xi|\uparrow k$,
and the spectrum is zero outside.
The formulas can equivalently be obtained by first taking a positive
imaginary part of the wavenumber and passing to the real limit; the
$|k^2-\xi^2|^{-1/2}$ singularity is locally integrable.
The indicated signs use the outward obstacle normal $+\partial_n$.

\subsection{Radial asymptotics of the auxiliary potential}\label{app:aux-asymptotics}
We verify the radial asymptotic assertion of
Theorem~\ref{thm:tangent-far-field} independently of the cutoff limit.
The argument also applies to the focus $p=y_0+(\zeta/k)\nu_0$ with
bounded real $\zeta$; in this subsection $w^+$ and $w^{\rm aux}$ also
denote the fields for that displaced incidence. In local coordinates the incident angular weight
is multiplied by $e^{\ii\zeta\cos\theta}$; the half-plane solution
and auxiliary identity follow from the same Fourier calculation.
Write $d_\pm(\theta)=\sin\theta\,\tau_0\pm\cos\theta\,\nu_0$ for
$-\pi/2\le\theta\le\pi/2$. The upper reflected field and the lower
negative incident field are respectively the angular integrals
\[
 \begin{aligned}
 w^+(x)&=\frac2\pi\int_{-\pi/2}^{\pi/2}
 \cos^2\theta\,\frac{\cos\theta-\lambda_0}{\cos\theta+\lambda_0}
 e^{\ii\zeta\cos\theta}e^{\ii k d_+(\theta)\cdot(x-y_0)}\dd\theta,
 \qquad n>0,\\
 w^{\rm aux}(x)&=-\frac2\pi\int_{-\pi/2}^{\pi/2}
 \cos^2\theta\,e^{\ii\zeta\cos\theta}
 e^{\ii k d_-(\theta)\cdot(x-y_0)}\dd\theta,
 \qquad n<0.
 \end{aligned}
\]
For correct focus take $\zeta=0$. With $x=r\widehat x$ and fixed
$a=\widehat x\cdot\nu_0\ne0$, the sign of $n$ is eventually the sign
of $a$. In the corresponding integral the phase
$\widehat x\cdot d_\pm(\theta)$ has exactly one interior stationary
point, where $d_\pm(\theta)=\widehat x$, and its second derivative
is $-1$. The opposite stationary direction is outside this
semicircle. The factor $e^{-\ii k d_\pm(\theta)\cdot y_0}$ is part
of the amplitude, so the global origin is accounted for directly.
Stationary phase gives the common multiplier
$\sqrt{2\pi/(kr)}\,e^{\ii kr-\ii\pi/4}$ times the amplitude at
that stationary point, with remainder $o(r^{-1/2})$ for fixed $k$
and direction. Since $8\ii\gamma_k=-\sqrt{8/(\pi k)}e^{-\ii\pi/4}$,
the resulting coefficient is
\[
 8\ii\gamma_k A_{\lambda_0}(a)e^{-\ii k\widehat x\cdot y_0}
 e^{\ii\zeta|a|}.
\]
In particular this equals \eqref{eq:BR} at $\zeta=0$.
For the radial $L^2$ limit, at fixed $k$ and $y_0$ both angular
amplitudes (including the translation factor) have bounded $C^1$
norms, uniformly for $|\zeta|\le Z$. The phase is a shifted cosine
on an interval of length $\pi$. Split it into a uniformly bounded
number of subintervals where either the first derivative is bounded
away from zero and monotone, or the second derivative is bounded
away from zero. Integration by parts or the van der Corput bound
then gives $|w^{\rm aux}(r\widehat x)|\le C_{k,y_0,Z}(kr)^{-1/2}$
for $kr\ge1$, in either half-plane. The finitely many intersections
of the observation circle with $T_0$ can be assigned arbitrary values
for this $L^2$ statement. Dominated convergence proves the asserted
radial limit for each fixed $\zeta$, including correct focus.
The coefficient is continuous at $a=0$ with value zero. No uniform
full-space Sommerfeld expansion across the unbounded line is assumed.

\subsection{Cutoff density and boundary proxy}
For a density $q^{\rm tail}$ on the tangent line, let
$\mathcal T_{k,\lambda_0}^{\mathrm{flat}}q^{\rm tail}=(\mathcal D_k^{\mathrm{flat}}+\ii k\lambda_0\mathcal S_k^{\mathrm{flat}})q^{\rm tail}$
be the two-sided auxiliary combined potential, evaluated below the
supporting line for the convex obstacle boundary (with lower traces
at contact points as specified in Appendix~\ref{app:robintech}). Its lower-side Fourier representation is
\begin{equation}\label{eq:T0symbol}
 \widehat{\mathcal T_{k,\lambda_0}^{\mathrm{flat}}q^{\rm tail}}(\xi,n)
 =-\frac{\kappa(\xi)+k\lambda_0}{2\kappa(\xi)}
 e^{\ii\kappa(\xi)|n|}\widehat q^{\rm tail}(\xi),\qquad n<0.
\end{equation}
We denote by $\mathcal T_{k,\lambda_0,\mathrm{pr}}^{\mathrm{flat}}q^{\rm tail}$ and $\mathcal T_{k,\lambda_0,\mathrm{ev}}^{\mathrm{flat}}q^{\rm tail}$ the restrictions of this Fourier representation to $|\xi|<k$ and $|\xi|>k$, respectively. The tail density $q^{\rm tail}=(1-\zeta_h)q$ and the transported
cutoff densities are defined in Section~\ref{sec:forward}.

\section{Correct-focus model error on the curved boundary}
\label{app:robintech}

The proof of Theorem~\ref{thm:physical-consistency} uses the near-arc
trace and the off-arc comparison of the proxy in \eqref{eq:wRproxy}.
The Fourier transform is as in Appendix~\ref{app:support}, with
$\mathfrak L_k$ defined in Section~\ref{sec:forward}.
Constants may depend on the fixed $C^2$ geometry, cutoff and
impedance bounds, and are uniform in $k,h$ for $kh\ge1$ and $h\le h_0$.

\subsection{Endpoint decay and the propagating tail}

The substitution $\eta=\sin\theta$ in the angular formula of
Lemma~\ref{lem:density} gives
\begin{equation}\label{eq:qRphysical}
 q(t)=\frac4\pi\int_{-1}^{1} W_{\lambda_0}(\eta)e^{\ii kt\eta}\,\dd\eta,
 \qquad W_\lambda(\eta)=\frac{1-\eta^2}{\sqrt{1-\eta^2}+\lambda}.
\end{equation}
For $\lambda$ in the compact prior \eqref{eq:Klambda},
all constants below are uniform in $\lambda$.

\begin{lemma}\label{lem:Rendpoint}
For every fixed integer $r\ge0$ and every $u_0\in(0,1)$,
\begin{equation}\label{eq:Rendsymbol}
 |\partial_u^r W_\lambda(1-u)|+|\partial_u^r W_\lambda(-1+u)|
 \le C_r u^{1-r},\qquad 0<u<u_0.
\end{equation}
Consequently, for each fixed integer $j\ge0$ and $|t|\ge k^{-1}$,
$q$ admits a decomposition
\begin{equation}\label{eq:Rcarrier}
 q(t)=e^{\ii kt}b_{+}(t)+e^{-\ii kt}b_{-}(t),\qquad
 |\partial_t^j b_{\pm}(t)|\le C_jk^{-2}|t|^{-2-j}.
\end{equation}
\end{lemma}
\begin{proof}
The smooth cutoffs $\chi_+$ and $\chi_-$ equal one near their respective
endpoints and vanish away from them. The interior cutoff is
$\chi_0=1-\chi_+-\chi_-$. Near the positive endpoint,
\[
 W_\lambda(1-u)=\frac{u(2-u)}{\sqrt{u(2-u)}+\lambda}.
\]
The condition $\operatorname{Re}\lambda\ge\lambda_*$ keeps the
denominator uniformly away from zero.  Differentiating the displayed
expression shows
$|\partial_u^r(\chi_+(1-u)W_\lambda(1-u))|
 \le C_ru^{1-r}$.  The same estimate holds at the negative endpoint.

For either endpoint, consider an amplitude $A$ supported in
$[0,u_0]$ and satisfying
$|A^{(r)}(u)|\le C_ru^{a-r}$ for all fixed $r$, where $a>-1$.
For $|t|\ge k^{-1}$, consider
$I(t)=\int_0^{u_0}A(u)e^{-\ii ktu}\,du$.
After $j$ differentiations in $t$, the integrand contains the factor
$k^ju^j$.  The interval $0<u<(k|t|)^{-1}$ contributes at most
$Ck^j(k|t|)^{-a-j-1}$ by direct integration.  On the remaining
interval, use a smooth dyadic partition with pieces
$u\asymp 2^m/(k|t|)$.  Integrating by parts $M>a+j+1$ times on
the $m$-th piece gives
\[
 C k^j(k|t|)^{-a-j-1}
       2^{m(a+j+1-M)}.
\]
The geometric series is summable, and hence
\[
 |I^{(j)}(t)|\le C_j k^{-a-1}|t|^{-a-j-1}.
\]
For the positive endpoint the phase is $e^{\ii kt}e^{-\ii ktu}$; for the
negative endpoint it is $e^{-\ii kt}e^{\ii kt u}$.  Thus these two pieces
produce the carriers and bounds in \eqref{eq:Rcarrier} with $a=1$.

The interior contribution
$I_0(t)=\int_{-1}^1\chi_0(q)W_\lambda(q)e^{\ii ktq}\,dq$
has a smooth compactly supported amplitude in $q$.  For every fixed
$j$ and every integer $M$,
$|I_0^{(j)}(t)|\le C_{j,M}k^j(k|t|)^{-M}$ by $M$ integrations
by parts in $q$.  The positive carrier absorbs the interior contribution through
$e^{-\ii kt}I_0$.
Leibniz' rule gives the same $k^{-2}|t|^{-2-j}$ bound when
$M\ge j+2$, because $k|t|\ge1$.  Finally,
$\partial_\lambda^r W_\lambda$ has the same endpoint symbol
order $a=1$ for every fixed $r$, so all constants are uniform on
$\mathcal A_\lambda$.  This proves \eqref{eq:Rcarrier}.
\end{proof}

\begin{lemma}\label{lem:Rtail}
With $q^{\rm tail}=(1-\zeta_h)q$ and the cutoff specified above, if $kh\ge1$, then for every fixed integer $m\ge4$,
\begin{equation}\label{eq:Rtail}
 |\widehat{q^{\rm tail}}(\xi)|\le C_mk^{-2}h^{-1}
 \sum_{\varsigma=\pm1}(1+h|\xi-\varsigma k|)^{-m}.
\end{equation}
The same estimate holds for $\partial_\lambda^r\widehat{q^{\rm tail}}$ for each fixed $r\ge0$, uniformly for $\lambda_0\in \mathcal A_\lambda$.
\end{lemma}
\begin{proof}
Since $h\ge k^{-1}$, the support of $1-\zeta_h$ lies in the
region where \eqref{eq:Rcarrier} is valid.  For each carrier,
Leibniz' rule and the bounds
$|\zeta_h^{(\ell)}|\le C_\ell h^{-\ell}$ give
\[
 \|(1-\zeta_h)b_{\pm}\|_{L^1}
 \le Ck^{-2}\int_h^\infty t^{-2}\,dt
 \le Ck^{-2}h^{-1}.
\]
For $m\ge1$, the term with no derivative on the cutoff is bounded
by $Ck^{-2}\int_h^\infty t^{-m-2}dt$.  A term with $\ell$
derivatives on the cutoff is supported where $h\le |t|\le2h$
and is bounded in $L^1$ by
$C h^{-\ell}k^{-2}h^{-2-(m-\ell)}h
 =Ck^{-2}h^{-m-1}$.  Consequently
\[
 \left\|\partial_t^m\big[(1-\zeta_h)b_{\pm}\big]
 \right\|_{L^1}
 \le C_mk^{-2}h^{-m-1}.
\]
The direct Fourier estimate and $m$ integrations by parts therefore
combine to give
$C_mk^{-2}h^{-1}(1+h|\xi\mp k|)^{-m}$ for each carrier.
The carrier factor shifts the Fourier variable by $\pm k$, which
proves \eqref{eq:Rtail}.  Differentiating $W_\lambda$ any fixed
number of times in $\lambda$ preserves the endpoint symbol order
$a=1$, so the same argument proves the parameter-derivative
assertion.
\end{proof}

\begin{lemma}\label{lem:Rdens}
Let $q_{h}=\zeta_hq$ and $q^{\rm tail}=(1-\zeta_h)q$. Uniformly for $\lambda_0$ in the compact dissipative set $\mathcal A_\lambda$ and $kh\ge1$,
\begin{align}
 \|q_{h}\|_{L^1}&\le Ck^{-1},&
 \|q_{h}\|_{L^2}&\le Ck^{-1/2},&
 \|q_{h}\|_{L^\infty}&\le C,\label{eq:Rdens1}\\
 \|q_{h}'\|_{L^1}&\le C,&
 \|q_{h}'\|_{L^2}&\le Ck^{1/2},\label{eq:Rdens2}\\
 \|q^{\rm tail}\|_{L^2}&\le Ck^{-2}h^{-3/2},&
 \|(q^{\rm tail})'\|_{L^2}&\le Ck^{-1}h^{-3/2}.\label{eq:Rdens3}
\end{align}
In particular, for the flat hypersingular trace $\mathcal W_k^{\mathrm{flat}} $ whose Fourier multiplier is $i\kappa(\xi)/2$,
\begin{equation}\label{eq:W0dens}
 \|\mathcal W_k^{\mathrm{flat}} q_{h}\|_{L^2(\mathbb R)}\le Ck^{1/2},\qquad
 \|\mathcal W_k^{\mathrm{flat}} q^{\rm tail}\|_{L^2(\mathbb R)}\le Ck^{-1}h^{-3/2}.
\end{equation}
\end{lemma}
\begin{proof}
Two integrations by parts in \eqref{eq:qRphysical} give
\[
 |q^{(j)}(t)|\le C_jk^j(1+k|t|)^{-2},\qquad j=0,1,2.
\]
Indeed, $\eta^jW_{\lambda_0}(\eta)$ vanishes at $\eta=\pm1$, its first derivative has finite endpoint limits, and its second derivative is uniformly integrable; for $|kt|\le1$ the estimate follows directly from the integral. Integrating these pointwise bounds gives the first two lines of \eqref{eq:Rdens1}--\eqref{eq:Rdens2}; the cutoff derivative is supported where $h\le|t|\le2h$ and contributes at most $Ck^{-2}h^{-2}\le C$ in $L^1$ and $Ck^{-2}h^{-5/2}\le Ck^{1/2}$ in $L^2$. Integrating the pointwise bounds over $|t|\ge h$ gives \eqref{eq:Rdens3}. Finally, $|\kappa(\xi)|\le k+|\xi|$ and Plancherel imply
\[
 \|\mathcal W_k^{\mathrm{flat}} f\|_2\le C\bigl(k\|f\|_2+\|f'\|_2\bigr),
\]
which proves \eqref{eq:W0dens}.
\end{proof}

\begin{lemma}\label{lem:Rherg}
For a fixed compact embedded $C^2$ curve $\Gamma$, define
\[
 (\mathcal H_k g_{\rm H})(x)=\int_{\mathbb S^1}e^{\ii kd\cdot x}g_{\rm H}(d)\,ds(d),\qquad x\in\Gamma.
\]
Then, for $k\ge1$,
\begin{equation}\label{eq:Rherg}
 \|\mathcal H_k\|_{L^2(\mathbb S^1)\to L^2(\Gamma)}\le C_\Gamma k^{-1/4}.
\end{equation}
No positive curvature lower bound is required.
\end{lemma}
\begin{proof}
The kernel of $\mathcal H_k\mathcal H_k^*$ is $2\pi J_0(k|x-y|)$, where $J_0$ is the Bessel function of the first kind of order zero. Use $|J_0(t)|\le C(1+t)^{-1/2}$ and Schur's test.
On a small arclength chart, $|x-y|\ge c|s-t|$; on its complement,
compact embeddedness gives separation $d_0>0$. Hence
\[
 \sup_{x\in\Gamma}\int_\Gamma(1+k|x-y|)^{-1/2}\,ds_y
 \le C\int_0^{r_0}(1+kr)^{-1/2}\,dr+C(1+kd_0)^{-1/2}\le Ck^{-1/2}.
\]
Schur's test gives $\|\mathcal H_k\|^2=\|\mathcal H_k\mathcal H_k^*\|\le Ck^{-1/2}$.
\end{proof}

\begin{proposition}\label{prop:Rprop}
For $q^{\rm tail}=(1-\zeta_h)q$, the propagating part of the flat Robin tail satisfies
\begin{equation}\label{eq:Rprop}
 \|\nabla \mathcal T_{k,\lambda_0,\mathrm{pr}}^{\mathrm{flat}} q^{\rm tail}\|_{L^2(\Gamma)}
 +k\|\mathcal T_{k,\lambda_0,\mathrm{pr}}^{\mathrm{flat}} q^{\rm tail}\|_{L^2(\Gamma)}
 \le Ck^{-1/2}h^{-5/4},\qquad kh\ge1.
\end{equation}
\end{proposition}
\begin{proof}
For $n<0$, the propagating part has the Fourier representation
\[
 \mathcal T_{k,\lambda_0,\mathrm{pr}}^{\mathrm{flat}} q^{\rm tail}(s,n)
 =-\frac1{4\pi}\int_{-k}^k
 \frac{\kappa(\xi)+k\lambda_0}{\kappa(\xi)}
 \widehat{q^{\rm tail}}(\xi)e^{i\xi s-i\kappa(\xi)n}\,d\xi.
\]
The substitution $\xi=k\sin\theta$ gives
$\kappa=k\cos\theta$ and $\dd\xi=\kappa\,\dd\theta$. The resulting
Herglotz wave has angular density
\[
 g_{\rm H}(d(\theta))=-\frac{\kappa(k\sin\theta)+k\lambda_0}{4\pi}
 \widehat{q^{\rm tail}}(k\sin\theta),\qquad -\frac\pi2<\theta<\frac\pi2,
\]
and $g_{\rm H}=0$ on the complementary semicircle. Since $|\kappa+k\lambda_0|\le Ck$,
\[
 \|g_{\rm H}\|_2^2\le Ck^2\int_{-k}^k
 \frac{|\widehat{q^{\rm tail}}(\xi)|^2}{\sqrt{k^2-\xi^2}}\,d\xi.
\]
To make the endpoint reduction explicit, first consider $k/2\le|\xi|\le k$
and put $\delta=k-|\xi|$.  The carrier centered at the nearer endpoint
is bounded by $Ck^{-2}h^{-1}(1+h\delta)^{-m}$, while the opposite
carrier is bounded by $Ck^{-2}h^{-1}(1+kh)^{-m}$.  Since
$\sqrt{k^2-\xi^2}\ge c\sqrt{k\delta}$ in this region, the
near-carrier contribution is at most
\[
 Ck^{-4}h^{-2}k^{-1/2}
       \int_0^{k/2}\delta^{-1/2}(1+h\delta)^{-2m}d\delta
 \le Ck^{-9/2}h^{-5/2}.
\]
The opposite-carrier contribution is bounded by
$Ck^{-4}h^{-2}(kh)^{-2m}$, which is no larger because $kh\ge1$.
On the middle interval $|\xi|\le k/2$, the weight
$(k^2-\xi^2)^{-1/2}$ is $O(k^{-1})$, the interval has length $k$,
and both carriers are separated from their centers by at least $k/2$.
This gives the same bound
$Ck^{-4}h^{-2}(kh)^{-2m}\le Ck^{-9/2}h^{-5/2}$.
Combining the three pieces proves
\[
 \int_{-k}^k\frac{|\widehat{q^{\rm tail}}(\xi)|^2}{\sqrt{k^2-\xi^2}}\,d\xi
 \le Ck^{-9/2}h^{-5/2}.
\]
The endpoint singularity $\delta^{-1/2}$ is integrable; no uniform
bound on $1/\kappa$ is used. Hence $\|g_{\rm H}\|_2\le Ck^{-5/4}h^{-5/4}$. Differentiating a Herglotz wave multiplies its angular density by a vector of length $k$, and Lemma~\ref{lem:Rherg} yields
\[
 \|\nabla \mathcal T_{k,\lambda_0,\mathrm{pr}}^{\mathrm{flat}} q^{\rm tail}\|_2+k\|\mathcal T_{k,\lambda_0,\mathrm{pr}}^{\mathrm{flat}} q^{\rm tail}\|_2
 \le Ck^{3/4}\|g_{\rm H}\|_2,
\]
which is \eqref{eq:Rprop}.
\end{proof}

\subsection{The evanescent tail at grazing}

Let $d(x)=-(x-y_0)\cdot\nu_0\ge0$ for $x\in\Gamma$. In the evanescent region $|\xi|=k+\delta$, $\delta>0$, set
\[
 \sigma=\sqrt{(k+\delta)^2-k^2}=\sqrt{\delta(2k+\delta)}.
\]
The factor $k/\sigma$ is singular at grazing. On the compact
boundary its contribution is integrable in $\delta$.

\begin{lemma}\label{lem:Rgrazing}
Under the convex $C^2$ assumptions, the evanescent part of the Robin tail obeys
\begin{equation}\label{eq:Rgrazing}
 \|\nabla \mathcal T_{k,\lambda_0,\mathrm{ev}}^{\mathrm{flat}} q^{\rm tail}\|_{L^2(\Gamma)}
 +k\|\mathcal T_{k,\lambda_0,\mathrm{ev}}^{\mathrm{flat}} q^{\rm tail}\|_{L^2(\Gamma)}
 \le Ck^{-1/2}h^{-3/2}.
\end{equation}
No positive curvature lower bound is required.
\end{lemma}
\begin{proof}
The Fourier envelope \eqref{eq:Rtail} and the flat multipliers give the following bound. In the evanescent region $\kappa=i\sigma$ with $|\xi|=k+\delta$, the combined-potential multiplier has modulus at most $C(1+k/\sigma)$. A tangential or normal derivative introduces a factor bounded by $k+\delta$, and the extra factor $k$ in the left-hand side is also bounded by $k+\delta$. Thus, by Minkowski's inequality, the left-hand side is at most
\[
 Ck^{-2}h^{-1}\int_0^\infty
 (k+\delta)\left(1+\frac{k}{\sigma}\right)(1+h\delta)^{-m}
 \|e^{-\sigma d}\|_{L^2(\Gamma)}\,d\delta.
\]
The two summands cover the bounded and singular parts of the multiplier.
Convexity gives $d\ge0$, so $\|e^{-\sigma d}\|_{L^2(\Gamma)}\le|\Gamma|^{1/2}$. Since $kh\ge1$ and $m\ge4$, the part without $k/\sigma$ is bounded by
\[
 Ck^{-2}h^{-1}\int_0^\infty(k+\delta)(1+h\delta)^{-m}\,d\delta
 \le Ck^{-1}h^{-2}.
\]
For the remaining part use $\sigma\ge\sqrt{k\delta}$ and $k+\delta\le k(1+h\delta)$ to obtain
\[
\begin{aligned}
 &Ck^{-2}h^{-1}\int_0^\infty
 \frac{k(k+\delta)}{\sigma}(1+h\delta)^{-m}\,d\delta\\
 &\quad\le Ck^{-1/2}h^{-1}\int_0^\infty
 \delta^{-1/2}(1+h\delta)^{-m+1}\,d\delta\\
 &\quad= Ck^{-1/2}h^{-3/2}
 B\!\left(\tfrac12,m-\tfrac32\right).
\end{aligned}
\]
Finally, $k^{-1}h^{-2}\le k^{-1/2}h^{-3/2}$ follows from $kh\ge1$. This bounds both contributions by $Ck^{-1/2}h^{-3/2}$.
\end{proof}

\subsection{Maue identity and Robin jumps}

\begin{lemma}\label{lem:Rmaue}
Let $I\Subset\mathbb R$ be a bounded interval in the tangent chart,
$y(s)=(s,f_\Gamma(s))$ with $f_\Gamma\in C^2$ on a neighborhood of
$\overline I$, and $J_\Gamma(s)=\sqrt{1+f_\Gamma'(s)^2}$.
For $\varphi\in H_0^1(I)$ extended by zero, set
$\mathcal V_{k,f_\Gamma}(s,t)=\Phi_k(y(s),y(t))$ and
$\mathcal W_{k,f_\Gamma}\varphi=\partial_\nu^+\mathcal D_k^\Gamma\varphi$.
Then, in distributions,
\begin{equation}\label{eq:Rmaue}
 J_\Gamma(s)\mathcal W_{k,f_\Gamma}\varphi(s)=k^2\int(1+f_\Gamma'(s)f_\Gamma'(t))\mathcal V_{k,f_\Gamma}(s,t)\varphi(t)\,dt
 +\partial_s\int\mathcal V_{k,f_\Gamma}(s,t)\varphi'(t)\,dt.
\end{equation}
Moreover, the right-hand side has an $L^2$ representative on compact
observation subintervals of the chart.
\end{lemma}
\begin{proof}
For smooth compactly supported densities, use the classical Maue
regularization \cite[eq.~(2.4)]{Kress1995}: with $\ell$ arclength,
$V$ the single-layer boundary operator (without a factor of two), and
$W=+\partial_\nu^+\mathcal D_k^\Gamma$ (the opposite of the negative
normal-derivative convention),
\[
 W\varphi=\partial_\ell V(\partial_\ell\varphi)
       +k^2\nu\cdot V(\nu\varphi).
\]
Indeed, off the boundary the mixed normal derivative of $\Phi_k$ is
$k^2(\nu(s)\cdot\nu(t))\Phi_k$ minus its mixed tangential derivative.
Tangential integration by parts and the classical continuous
single-layer value and tangential traces \cite{ColtonKress2019}
yield the displayed identity.
Substituting $\partial_\ell=J_\Gamma^{-1}\partial_s$ and
$\nu=(-f_\Gamma',1)/J_\Gamma$ gives \eqref{eq:Rmaue}.
At fixed $k$, write the local kernel as
$-(2\pi)^{-1}\log|s-t|+B_k(s,t)$.
The secant slope $m=\int_0^1 f_\Gamma'(t+\theta(s-t))\,d\theta$
is $C^1$ with bounded derivatives on compact charts. The logarithmic
remainder $-(4\pi)^{-1}\log(1+m^2)$ and the fixed-frequency Hankel
remainder have bounded $s$ derivatives (the latter is
$O_k(\rho(1+|\log\rho|))$ after radial differentiation, with
$\rho=|y(s)-y(t)|$).
Thus the differentiated integral is a Hilbert transform of the
zero-extended $\varphi'$ plus a bounded-kernel operator. The other
integral is logarithmically integrable and bounded on $L^2$ by Schur's
test, so the right-hand side is continuous from $H_0^1(I)$ to
local $L^2$. Zero extension maps $H_0^1(I)$ continuously into
$H^1(\Gamma)\subset H^{1/2}(\Gamma)$. The fixed-frequency mapping
$\partial_\nu^+\mathcal D_k^\Gamma:H^{1/2}(\Gamma)\to H^{-1/2}(\Gamma)$
\cite{McLean2000} identifies the distributional limit on the left;
density of $C_c^\infty(I)$ gives the asserted $L^2$ representative.
No wavenumber-uniform trace constant is invoked here.
\end{proof}

For variable impedance, the Robin trace has an additional jump.
The flat multipliers give
\[
 [\mathcal D_k^{\mathrm{flat}} \varphi]=\varphi,\quad [\mathcal S_k^{\mathrm{flat}} \varphi]=0,\quad [\partial_n\mathcal D_k^{\mathrm{flat}} \varphi]=0,
 \quad[\partial_n\mathcal S_k^{\mathrm{flat}} \varphi]=-\varphi.
\]
Consequently,
\begin{equation}\label{eq:Rjump}
 [ (\partial_n+\ii k\lam)\mathcal T_{k,\lambda_0}^{\mathrm{flat}} \varphi]_{0+}
 -[(\partial_n+\ii k\lam)\mathcal T_{k,\lambda_0}^{\mathrm{flat}} \varphi]_{0-}
 =\ii k(\lam-\lam_0)\varphi.
\end{equation}
For $\varphi=q_{h}=\zeta_hq$, the support is contained in $|s|\le2h$; hence the extra jump vanishes on the exterior contact set $|s|\ge4h$. Near contact points are covered by the physical exterior residual in Lemma~\ref{lem:Rnear}.

\subsection{Robin residual on the near arc}
\label{subsec:robin-local}

On the near arc, the Maue trace and the two exterior half-jumps
act on the densities in \eqref{eq:wRproxy}. The arclength factor in
the single-layer density produces a term in the Robin residual.

\begin{lemma}
\label{lem:Rnear}
Let $D$ be a fixed bounded convex obstacle with embedded $C^2$
boundary.  Assume $\lambda\in W^{1,\infty}(\Gamma;\mathbb C)$,
$\operatorname{Re}\lambda\ge\lambda_*>0$, and
$\|\lambda\|_{W^{1,\infty}}\le C_\lambda$.  Let
$y(s)=y_0+s\tau_0+f_\Gamma(s)\nu_0$ be an embedded tangent chart with
$f_\Gamma(0)=f_\Gamma'(0)=0$ and
$\|f_\Gamma''\|_{L^\infty}\le C_{f_\Gamma}$, and put
$\widetilde\Gamma_h=\{y(s):|s|\le4h\}$.  With the proxy
$w_{h}$ and residual $\mathfrak r_\lambda$ from \eqref{eq:wRproxy},
there exist $h_0>0$ and $C>0$, independent of $k\ge2$ and
$k^{-1}\le h\le h_0$, such that
\begin{equation}\label{eq:Rnear}
 \|\mathfrak r_\lambda\|_{L^2(\widetilde\Gamma_h)}
 \le C\bigl(k^{3/2}h^2+k^{-1/2}h^{-1}+kh^{3/2}\bigr).
\end{equation}
No sign or positive lower bound for $f_\Gamma''$ is used in this local estimate.
\end{lemma}
\begin{proof}
For $q_h=\zeta_hq$ and $q^{\rm tail}=q-q_h$, the local single-layer
operators in the graph and flat coordinates are
\[
 (\mathcal V_{k,f_\Gamma} q_{h})(s)=\int\Phi_k(y(s),y(t))q_{h}(t)\,dt,\; (\mathcal V_k^{\mathrm{flat}} q_{h})(s)=\int\Phi_k((s,0),(t,0))q_{h}(t)\,dt.
\]
Since $\psi=q_h/J_\Gamma$, the trace
$\mathcal S_k^\Gamma\psi|_\Gamma$ equals $\mathcal V_{k,f_\Gamma}q_h$
with integration in $t$.
The operators $\mathcal K_{k,f_\Gamma}  \varphi$ and $\mathcal K'_{k,f_\Gamma} \psi$ are the
regular (non-jump) exterior double-layer and adjoint
double-layer traces on the physical boundary, with their usual
arclength measures.  The hypersingular trace is
$\mathcal W_{k,f_\Gamma} q_{h}=\partial_\nu^+\mathcal D_k^\Gamma \varphi$.

The standard exterior jump relations, with $\nu$ pointing from
$D$ to $\Omega$, are used with the following signs:
\[
\begin{aligned}
\gamma^+\mathcal D_k^\Gamma\varphi
 &=\mathcal K_{k,f_\Gamma}\varphi+\tfrac12\varphi,
&\partial_\nu^+\mathcal D_k^\Gamma\varphi
 &=\mathcal W_{k,f_\Gamma}\varphi,\\
\gamma^+\mathcal S_k^\Gamma\psi
 &=\mathcal V_k^\Gamma\psi,
&\partial_\nu^+\mathcal S_k^\Gamma\psi
 &=\mathcal K'_{k,f_\Gamma}\psi-\tfrac12\psi.
\end{aligned}
\]
These conventions agree with the flat symbols in
\eqref{eq:flatoperators}: the upper-minus-lower jumps are
$[\mathcal D\varphi]=\varphi$ and
$[\partial_n\mathcal S\psi]=-\psi$.
Consequently, the \emph{exact} frozen-impedance exterior trace is
\begin{equation}\label{eq:near-jump}
 \begin{split}
 (\partial_\nu+\ii k\lambda_0)w_{h}
  ={}&\mathcal W_{k,f_\Gamma} q_{h}+\ii k\lambda_0(\mathcal K'_{k,f_\Gamma} \psi+\mathcal K_{k,f_\Gamma} \varphi)\\
   &+\frac{\ii k\lambda_0}{2}(\varphi-\psi)
       -k^2\lambda_0^2\mathcal V_{k,f_\Gamma} q_{h}.
 \end{split}
\end{equation}
The graph half-jump is proportional to $\varphi-\psi=q_h(1-J_\Gamma^{-1})$.
For the flat line the same expression reduces exactly to
$(\mathcal W_k^{\mathrm{flat}} -k^2\lambda_0^2\mathcal V_k^{\mathrm{flat}} )q_{h}$, because its regular
$\mathcal K_k^{\mathrm{flat}} ,\mathcal K_k^{\mathrm{flat}\prime} $ operators vanish.
The flat Robin trace is taken from the upper side, with the
double-layer jump included.
The Fourier multipliers in \eqref{eq:flatoperators} and
\eqref{eq:qR} yield
\begin{equation}\label{eq:Rflat-Robin}
 (\partial_n+\ii k\lambda_0)u^i(s,0)
 +(\mathcal W_k^{\mathrm{flat}} -k^2\lambda_0^2\mathcal V_k^{\mathrm{flat}} )q(s)=0.
\end{equation}
Indeed the second flat multiplier is
$i(\kappa^2-k^2\lambda_0^2)/(2\kappa)$ and multiplication
by $\widehat q=2\kappa\widehat f_k/(\kappa+k\lambda_0)$
reduces it to $i(\kappa-k\lambda_0)\widehat f_k$,
which cancels the incident Robin trace.

Consequently the residual, up to its global minus sign, is the
sum of the following \emph{seven} terms on $|s|\le4h$:
\begin{align}
 \mathcal E_1&=(\partial_\nu+\ii k\lambda_0)u^i(y(s))
                -(\partial_n+\ii k\lambda_0)u^i(s,0),\notag\\
 \mathcal E_2&=\mathcal W_{k,f_\Gamma} q_{h}-\mathcal W_k^{\mathrm{flat}} q_{h},\notag\\
 \mathcal E_3&=-k^2\lambda_0^2(\mathcal V_{k,f_\Gamma} q_{h}-\mathcal V_k^{\mathrm{flat}} q_{h}),\notag\\
 \mathcal E_4&=\ii k\lambda_0(\mathcal K'_{k,f_\Gamma} \psi+\mathcal K_{k,f_\Gamma} \varphi),\notag\\
 \mathcal E_5&=\frac{\ii k\lambda_0}{2}(\varphi-\psi),\notag\\
 \mathcal E_6&=-(\mathcal W_k^{\mathrm{flat}} -k^2\lambda_0^2\mathcal V_k^{\mathrm{flat}} )q^{\rm tail},\notag\\
 \mathcal E_7&=\ii k(\lambda(y(s))-\lambda_0)
                                      (u^i+w_{h})(y(s)).
 \label{eq:Rseven}
\end{align}
The norms in $s$ and on $\widetilde\Gamma_h$ are equivalent since $J_\Gamma\asymp1$.

\emph{(i) Incident graph displacement.}
The prescribed Hann angular integral and a one-dimensional
van der Corput estimate imply, for $j=0,1,2$,
\begin{equation}\label{eq:Rnear-incident}
 |\nabla^j u^i(x)|\le C_jk^j(1+k|x-y_0|)^{-1/2}.
\end{equation}
To see this, split the compact angular interval into finitely
many pieces on each of which either the first or second phase
derivative is uniformly nonzero, integrate by parts on the
former pieces, and use van der Corput on the latter.  The
bound is uniform in the observation direction.  Since
$|f_\Gamma(s)|\le Cs^2$ and $|f_\Gamma'(s)|\le C|s|$, the fundamental
theorem of calculus along the vertical graph segment gives
\[
 |\mathcal E_1(s)|\le
 C(k^2s^2+k|s|)(1+k|s|)^{-1/2}.
\]
Direct integration for $kh\ge1$ yields
$\|\mathcal E_1\|_2\le Ck^{3/2}h^2$.

\emph{(ii) Physical hypersingular trace.}
Write $r=|s-t|$, $m=\int_0^1 f_\Gamma'(t+\theta(s-t))\,d\theta$,
$u=(1+m^2)^{1/2}$ and $F_k(\rho)=\frac{\ii}{4}H_0^{(1)}(k\rho)$.
For $|s|\le4h$, $|t|\le2h$, the classical graph bounds give
$|m|\le Ch$, $|\partial_sm|\le C$, $1\le u\le2$,
$u-1\le Ch^2$ and $|\partial_s u|\le Ch$.
The kernel difference is
$\mathscr K_{k,f_\Gamma}^{\rm diff}(s,t)=F_k(ru)-F_k(r)$.
For $s\ne t$, the radial Helmholtz equation
$(\rho F_k'(\rho))'=-k^2\rho F_k(\rho)$ gives the exact identities
\[
\begin{aligned}
 \mathscr K_{k,f_\Gamma}^{\rm diff}(s,t)
 &=\int_1^u rF_k'(rv)\,dv,\\
 \partial_s\mathscr K_{k,f_\Gamma}^{\rm diff}(s,t)
 &=rF_k'(ru)\partial_su
 -\operatorname{sgn}(s-t)k^2r\int_1^u vF_k(rv)\,dv.
\end{aligned}
\]
In particular the logarithmic derivative cancels in the radial
Helmholtz equation before any absolute values are taken.
For $1\le v\le2$, the small- and large-argument Hankel bounds yield
\[
 |rF_k'(rv)|\le C(1+\sqrt{kr}),\qquad
 |k^2rvF_k(rv)|\le Ck(1+\sqrt{kr}).
\]
For small $kr$, use $z(1+|\log z|)\le C$ for $0<z\le2$;
for large $kr$ use $|H_j^{(1)}(z)|\le Cz^{-1/2}$, $j=0,1$.
With $kh\ge1$ these estimates imply
\begin{equation}\label{eq:Rnear-kernel}
 |\mathscr K_{k,f_\Gamma}^{\rm diff}(s,t)|\le Ch^2(1+\sqrt{k|s-t|}),\quad
 |\partial_s\mathscr K_{k,f_\Gamma}^{\rm diff}(s,t)|\le
 C\{h+kh^2(1+\sqrt{k|s-t|})\}.
\end{equation}
The difference extends continuously to $s=t$ with value
$-(2\pi)^{-1}\log J_\Gamma(t)$; hence the derivative bound also holds
in the weak sense, without a diagonal measure term. Integration by
parts on either side of $s=t$ has cancelling endpoint terms;
the bounded derivative permits passage under the integral below.
The Maue formula \eqref{eq:Rmaue} and its flat
counterpart therefore give the exact distributional identity
\[
\begin{aligned}
 J_\Gamma(s)\mathcal W_{k,f_\Gamma} q_{h}-\mathcal W_k^{\mathrm{flat}} q_{h}={}&k^2\int
   [\mathscr K_{k,f_\Gamma}^{\rm diff}(s,t)+f_\Gamma'(s)f_\Gamma'(t)\mathcal V_{k,f_\Gamma} (s,t)]q_{h}(t)\,dt\\
 &+\int\partial_s\mathscr K_{k,f_\Gamma}^{\rm diff}(s,t)q_{h}'(t)\,dt,
 \end{aligned}
\]
where here $\mathcal V_{k,f_\Gamma} (s,t)=\Phi_k(y(s),y(t))$ is a kernel.
From Lemma~\ref{lem:Rdens},
$\|q_{h}\|_1\le C/k$ and
$\|q_{h}'\|_1\le C$. We also have the uniform
logarithmic-kernel bound
\[
 \sup_{|s|\le4h}\int
 |\mathcal V_{k,f_\Gamma}(s,t)q_{h}(t)|\,dt
 \le C/k.
\]
To verify it, use the local estimate
$|\Phi_k(y(s),y(t))|\le C(1+|\log(k|s-t|)|)$ when
$k|s-t|\le1$ and
$|\Phi_k(y(s),y(t))|\le C(k|s-t|)^{-1/2}$ otherwise.
In the first region, the substitution $u=kt$, $X=ks$ reduces
the bound to the uniform integrability of
$(1+|u|)^{-2}(1+|\log|X-u||)$ on $|X-u|\le1$;
in the second region the kernel is bounded and
$\|q_{h}\|_1\le C/k$ applies.
Using \eqref{eq:Rnear-kernel}, $|f_\Gamma'|\le Ch$, and the
length $8h$ of the observation interval, we obtain
\[
 \|J_\Gamma\mathcal W_{k,f_\Gamma} q_{h} -\mathcal W_k^{\mathrm{flat}} q_{h}\|_2\le C\sqrt h\{h+kh^2(1+\sqrt{kh})\} \le Ck^{3/2}h^3.
\]
where the term $k^2 f_\Gamma'(s)f_\Gamma'(t)
\mathcal V_{k,f_\Gamma}q_{h}$ is bounded pointwise
by $Ckh^2$ and is included in the displayed right-hand side.
Also $\|J_\Gamma^{-1}-1\|_\infty\le Ch^2$ and
$\|\mathcal W_k^{\mathrm{flat}} q_{h}\|_2\le Ck^{1/2}$ by \eqref{eq:W0dens}.
Thus
\begin{equation}\label{eq:Rnear-E2}
 \|\mathcal E_2\|_2\le C(k^{3/2}h^3+k^{1/2}h^2).
\end{equation}

\emph{(iii) Single-layer kernel displacement.}
Because $\mathcal S_k^\Gamma \psi|_\Gamma=\mathcal V_{k,f_\Gamma} q_{h}$ exactly,
\eqref{eq:Rnear-kernel} and $\|q_{h}\|_1\le C/k$ show
\[
 \|\mathcal E_3\|_2
 \le Ck^2\sqrt h\,h^2(1+\sqrt{kh})k^{-1}
 \le Ck^{3/2}h^3.
\]

\emph{(iv) Lower-order layer traces.}
The $C^2$ graph has
$|(y(s)-y(t))\cdot\nu(y(s))|+
 |(y(s)-y(t))\cdot\nu(y(t))|\le C|s-t|^2$.
With $r=|s-t|$ and $\rho=|y(s)-y(t)|\asymp r$, these graph bounds
and the radial representation of $\nabla\Phi_k$ give
$|\mathcal K_{k,f_\Gamma}(s,t)|+
 |\mathcal K'_{k,f_\Gamma}(s,t)|
 \le Cr^2\rho^{-1}|\Phi_k'(\rho)|
 \le Cr|\Phi_k'(\rho)|$.
For $kr\le1$, $|\Phi_k'(\rho)|\le C/r$, while for
$kr\ge1$, $|\Phi_k'(\rho)|\le C\sqrt{k/r}$.
Since $r\le6h_0$ and $h_0$ is fixed, these two bounds imply
$|\mathcal K_{k,f_\Gamma}(s,t)|+
 |\mathcal K'_{k,f_\Gamma}(s,t)|
 \le C(1+\sqrt{kr})$ for the regular kernels.
The two lower-order traces have different geometric mechanisms
when parameterized. For the adjoint double-layer trace, the density
cancels the arclength Jacobian exactly:
$\psi(y(t))J_\Gamma(t)=q_{h}(t)$.
For the double-layer trace, the scalar density is instead
$\varphi(y(t))=q_{h}(t)$; its Jacobian is
removed by the normal-vector measure identity
$\nu(y(t))\,ds_y=(-f_\Gamma'(t),1)\,dt$. Thus
\[
\begin{aligned}
\mathcal K'_{k,f_\Gamma}\psi(s)
 &=\int_{-2h}^{2h}
   \partial_{\nu(s)}\Phi_k(y(s),y(t))q_{h}(t)\,dt,\\
\mathcal K_{k,f_\Gamma}\varphi(s)
 &=\int_{-2h}^{2h}
   \bigl((-f_\Gamma'(t),1)\cdot
   \nabla_z\Phi_k(y(s),z)\big|_{z=y(t)}\bigr)
   q_{h}(t)\,dt.
\end{aligned}
\]
The graph bounds and the regular-kernel estimates therefore give,
for $|s|\le4h$,
\[
 |\mathcal E_4(s)|
 \le Ck\int_{-2h}^{2h}
 (1+\sqrt{k|s-t|})|q_{h}(t)|\,dt
 \le C(1+\sqrt{kh}),
\]
where the factor $k$ from the Robin trace cancels the
$O(k^{-1})$ density $L^1$ norm. Taking the $L^2$ norm on an
interval of length $8h$ gives
\[
 \|\mathcal E_4\|_2
 \le C\sqrt h(1+\sqrt{kh})
 \le Ck^{3/2}h^2.
\]

\emph{(v) Jacobian and half-jumps.}
The exact factor $\psi=\varphi/J_\Gamma$ gives
$\varphi-\psi=q_{h}(1-J_\Gamma^{-1})$ on the graph.
Since $J_\Gamma-1=O(h^2)$,
\[
 \|\mathcal E_5\|_2\le Ckh^2\|q_{h}\|_2
 \le Ck^{1/2}h^2.
\]
The additional $J_\Gamma^{-1}-1$ factor in $\mathcal W_{k,f_\Gamma} q_{h}-\mathcal W_k^{\mathrm{flat}} q_{h}$
was already estimated in (ii).

\emph{(vi) The flat truncation tail.}
The Fourier multiplier of $\mathcal W_k^{\mathrm{flat}} $ is $i\kappa(\xi)/2$.
Lemma~\ref{lem:Rdens} therefore gives
$\|\mathcal W_k^{\mathrm{flat}} q^{\rm tail}\|_2\le Ck^{-1}h^{-3/2}$.
The full-line multiplier of $\mathcal V_k^{\mathrm{flat}} $ is $i/(2\kappa)$,
so a global $L^2(\mathbb R)$ estimate for $\mathcal V_k^{\mathrm{flat}} q^{\rm tail}$
near grazing is in general invalid.  Instead we use its
\emph{physical} one-dimensional kernel on the finite interval:
\[
 \begin{aligned}
 |q^{\rm tail}(t)|&\le Ck^{-2}|t|^{-2}\mathbf1_{|t|\ge h},\\
 |\Phi_k((s,0),(t,0))|&\le
 C\begin{cases}
 1+|\log(k|s-t|)|,& k|s-t|\le1,\\
 (k|s-t|)^{-1/2},&k|s-t|>1.
 \end{cases}
 \end{aligned}
\]
Split the integral at $|s-t|=k^{-1}$.  The first part is
bounded pointwise by $Ck^{-3}h^{-2}$; in the second part
set $s=hX$, $t=hu$ and use
\[
 \sup_{|X|\le4}\int_{|u|\ge1}
   |u|^{-2}|X-u|^{-1/2}\,du<\infty.
\]
The second part is at most $Ck^{-5/2}h^{-3/2}$ pointwise;
thus
\begin{equation}\label{eq:Rnear-tail}
 k^2\|\mathcal V_k^{\mathrm{flat}} q^{\rm tail}\|_{L^2(|s|\le4h)}
 \le Ck^{-1/2}h^{-1},\qquad
 \|\mathcal E_6\|_2\le Ck^{-1/2}h^{-1}.
\end{equation}

\emph{(vii) Variable impedance.}
The variable-impedance term uses the exterior value trace
of the proxy,
\[
 (u^i+w_{h})(y(s))
 =u^i(y(s))+\mathcal K_{k,f_\Gamma}\varphi(s)
   +\frac12\varphi(s)
   +\ii k\lambda_0(\mathcal V_{k,f_\Gamma}q_{h})(s),
 \qquad |s|\le4h.
\]
The regular-kernel estimate in (iv), together with
$\|q_{h}\|_{L^1}\le C/k$ and
$\|q_{h}\|_{L^\infty}\le C$, bounds the double-layer
trace uniformly: $|\mathcal K_{k,f_\Gamma}\varphi(s)|
\le Ck^{-1}(1+\sqrt{kh})\le C$ for $kh\ge1$ and $h\le1$.
The incident field is bounded by \eqref{eq:Rnear-incident}, and the
single-layer term is bounded by
$k|\mathcal V_{k,f_\Gamma}q_{h}(s)|\le C$.
Thus $\sup_{|s|\le4h}|u^i(y(s))+w_{h}(y(s))|\le C$.
Since $|\lambda(y(s))-\lambda_0|\le C|s|$,
\[
 \|\mathcal E_7\|_2\le Ckh^{3/2}.
\]
Adding (i)--(vii), using $kh\ge1$ and $h\le h_0\le1$,
and recalling $ds_y=J_\Gamma(s)\,ds$, proves \eqref{eq:Rnear}.
\end{proof}

\subsection{Moving the local layer to the curved boundary}

Let $z_0(t)=(t,0)$ and $z_{f_\Gamma}(t)=(t,f_\Gamma(t))$. For $R=|x-y_0|\ge4h$, define $E=w_{h}-\mathcal T_{k,\lambda_0}^{\mathrm{flat}} q_{h}$. The exact source-measure identity $\nu_y ds_y=(-f_\Gamma'(t),1)dt$ and $\psi=q_{h}/J_\Gamma$ give
\begin{align}\label{eq:Rsplit}
 E(x)={}&\int q_{h}(t)[\partial_{z_n}\Phi_k(x,z_{f_\Gamma}(t))-\partial_{z_n}\Phi_k(x,z_0(t))]dt\notag\\
 &-\int f_\Gamma'(t)q_{h}(t)\partial_{z_s}\Phi_k(x,z_{f_\Gamma}(t))dt\notag\\
 &+\ii k\lam_0\int q_{h}(t)[\Phi_k(x,z_{f_\Gamma}(t))-\Phi_k(x,z_0(t))]dt.
\end{align}
The density moments satisfy
\begin{equation}\label{eq:Rmoments}
 A_2:=\int|f_\Gamma(t)q_{h}(t)|dt\le Ck^{-2}h,\qquad
 A_1:=\int|f_\Gamma'(t)q_{h}(t)|dt\le Ck^{-2}\mathfrak L_k.
\end{equation}
Indeed, split each integral at $|t|=k^{-1}$.  On $|t|\le k^{-1}$
use $|q(t)|\le C$; on $k^{-1}\le|t|\le2h$
use $|q(t)|\le Ck^{-2}|t|^{-2}$ together with
$|f_\Gamma(t)|\le Ct^2$ and $|f_\Gamma'(t)|\le C|t|$.
This gives $A_2\le Ck^{-3}+Ck^{-2}h$ and
$A_1\le Ck^{-2}+Ck^{-2}\log(2kh)$, which imply
\eqref{eq:Rmoments} for $kh\ge1$.
The source displacement and one observation derivative together
require up to three derivatives of $\Phi_k$. For
$\Phi_k(r)=(\ii/4)H_0^{(1)}(kr)$ the Hankel recurrences give
\[
\begin{aligned}
 \Phi_k'(r)&=-\frac{\ii k}{4}H_1^{(1)}(kr),\quad \Phi_k''(r)=\frac{\ii k^2}{8}
             \bigl(H_2^{(1)}(kr)-H_0^{(1)}(kr)\bigr),\\
 \Phi_k'''(r)&=\frac{\ii k^3}{16}
             \bigl(3H_1^{(1)}(kr)-H_3^{(1)}(kr)\bigr).
\end{aligned}
\]
For $m=1,2,3$, the small- and large-argument Hankel bounds
therefore imply
\[
 |\Phi_k^{(m)}(r)|\le C_m
 \bigl(r^{-m}+k^{m-1/2}r^{-1/2}\bigr),\qquad r>0.
\]
The same upper bound holds for every Cartesian mixed derivative
of total order $m$ in the source and observation coordinates:
radial differentiation produces terms bounded by
$|\Phi_k^{(\ell)}(r)|r^{-(m-\ell)}$, $1\le\ell\le m$,
which are controlled by the displayed expression separately
on $kr\le1$ and $kr\ge1$.

For $|t|\le2h$ the source segment
$z_\theta(t)=z_0(t)+\theta f_\Gamma(t)\nu_0$,
$0\le\theta\le1$, satisfies
$|z_\theta(t)-y_0|\le2h+Ch^2$.
If $R=|x-y_0|\ge4h$, reducing $h_0$ if needed ensures
$|x-z_\theta(t)|\ge cR$ uniformly in $t$ and $\theta$.
Applying the fundamental theorem of calculus in the source
normal coordinate gives, for $j=0,1$,
\[
 \left|\nabla_x^j\bigl[ \partial_{z_n}\Phi_k(x,z_{f_\Gamma}(t)) -\partial_{z_n}\Phi_k(x,z_0(t))\bigr]\right| \le C|f_\Gamma(t)| \left(R^{-j-2}+k^{j+3/2}R^{-1/2}\right).
\]
The rotation term in \eqref{eq:Rsplit} requires only derivatives
of order $j+1$, and the single-layer source displacement,
including its prefactor $k$, also uses order $j+1$.
After integration against $|q_{h}(t)|$ and using
\eqref{eq:Rmoments}, the three contributions yield
\begin{align}\label{eq:Rpointcurv}
 |\nabla_x^jE(x)|\le C\big[&A_2(R^{-j-2}+k^{j+3/2}R^{-1/2})\notag\\
 &+A_1(R^{-j-1}+k^{j+1/2}R^{-1/2})\notag\\
 &+kA_2(R^{-j-1}+k^{j+1/2}R^{-1/2})\big].
\end{align}

\begin{lemma}\label{lem:Rcurv}
For a fixed embedded convex $C^2$ obstacle and
$k\ge2$, $k^{-1}\le h\le h_0$ as above,
\begin{equation}\label{eq:Rcurv}
 \|\nabla E\|_{L^2(\Gamma\setminus\widetilde\Gamma_h)}
 +k\|E\|_{L^2(\Gamma\setminus\widetilde\Gamma_h)}
 \le C\mathcal C(k,h),
\end{equation}
where $\mathcal C(k,h)$ is defined in \eqref{eq:offarc-budget}.
\end{lemma}
\begin{proof}
On the fixed embedded chart, $R\asymp |s|$ outside the removed arc, and away from the chart $R$ is bounded below. Hence
\[
 \|R^{-q}\|_{L^2(\Gamma\setminus\widetilde\Gamma_h)}
 \le Ch^{1/2-q}\quad(q>1/2),\qquad
 \|R^{-1/2}\|_{L^2(\Gamma\setminus\widetilde\Gamma_h)}
 \le C\sqrt{\mathfrak L_k}.
\]
For $j=1$ in \eqref{eq:Rpointcurv}, the six resulting contributions are bounded by
\[
 \begin{array}{ll}
 A_2h^{-5/2}\le Ck^{-2}h^{-3/2},&
 A_2k^{5/2}\sqrt{\mathfrak L_k}\le Ck^{1/2}h\sqrt{\mathfrak L_k},\\
 A_1h^{-3/2}\le Ck^{-2}h^{-3/2}\mathfrak L_k,&
 A_1k^{3/2}\sqrt{\mathfrak L_k}\le Ck^{-1/2}\mathfrak L_k^{3/2},\\
 kA_2h^{-3/2}\le Ck^{-1}h^{-1/2},&
 kA_2k^{3/2}\sqrt{\mathfrak L_k}\le Ck^{1/2}h\sqrt{\mathfrak L_k}.
 \end{array}
\]
For $j=0$ multiplied by $k$, the corresponding terms are bounded by
\[
 \begin{array}{ll}
 kA_2h^{-3/2}\le Ck^{-1}h^{-1/2},&
 kA_2k^{3/2}\sqrt{\mathfrak L_k}\le Ck^{1/2}h\sqrt{\mathfrak L_k},\\
 kA_1h^{-1/2}\le Ck^{-1}h^{-1/2}\mathfrak L_k,&
 kA_1k^{1/2}\sqrt{\mathfrak L_k}\le Ck^{-1/2}\mathfrak L_k^{3/2},\\
 k^2A_2h^{-1/2}\le Ch^{1/2},&
 k^2A_2k^{1/2}\sqrt{\mathfrak L_k}\le Ck^{1/2}h\sqrt{\mathfrak L_k}.
 \end{array}
\]
Here we used $A_2\le Ck^{-2}h$ and $A_1\le Ck^{-2}\mathfrak L_k$. Since $\mathfrak L_k\ge1$, the sum is bounded by the five terms in $\mathcal C(k,h)$. This proves \eqref{eq:Rcurv}. The calculation depends on the fixed $C^2$ chart bounds and source--observation separation.
\end{proof}

\subsection{Global residual and correct-focus far-field error}\label{app:correct-focus-section}

\begin{proof}[Proof of Proposition~\ref{prop:Rfullres}]
Lemma~\ref{lem:Rnear} bounds $\mathfrak r_\lambda$ on
$\widetilde\Gamma_h$. At a point of $\Gamma\setminus\widetilde\Gamma_h$
strictly below the supporting line, the lower-side branch of
\eqref{eq:exactflat} gives $u^i+\mathcal T_{k,\lambda_0}^{\mathrm{flat}}q=0$.
At a contact point outside $\widetilde\Gamma_h$, the cutoff density
$q_h$ vanishes, so the physical boundary value of $w_h$ agrees with its
lower-side trace. Define the displacement term
$E=w_h-\mathcal T_{k,\lambda_0}^{\mathrm{flat}}q_h$. The resulting
physical trace on $\Gamma\setminus\widetilde\Gamma_h$ is
\[
 u^i+w_{h}
 =E-
   \mathcal T_{k,\lambda_0}^{\mathrm{flat}}q^{\rm tail}.
\]
The flat Robin trace of the combined potential has no jump across the
tangent line. For a common flat density $q$, the jumps
$[\partial_n\mathcal D_k^{\mathrm{flat}}q]=0$,
$[\mathcal D_k^{\mathrm{flat}}q]=q$,
$[\partial_n\mathcal S_k^{\mathrm{flat}}q]=-q$, and
$[\mathcal S_k^{\mathrm{flat}}q]=0$ cancel in
\[
[ (\partial_n+\ii k\lambda_0)
(\mathcal D_k^{\mathrm{flat}}+\ii k\lambda_0
\mathcal S_k^{\mathrm{flat}})q]=0.
\]
Thus the lower-side representation of
$\mathcal T_{k,\lambda_0}^{\mathrm{flat}}q^{\rm tail}$ gives its physical
frozen Robin trace at contact points. On
$\Gamma\setminus\widetilde\Gamma_h$, the $L^2$ norm of the frozen Robin
trace of $u^i+w_h$ is bounded by
$\|\nabla E\|_2+k\|E\|_2+
\|\nabla \mathcal T_{k,\lambda_0}^{\mathrm{flat}}
q^{\rm tail}\|_2+
k\|\mathcal T_{k,\lambda_0}^{\mathrm{flat}}
q^{\rm tail}\|_2$, with all four norms taken on that part of $\Gamma$.
The variable-coefficient term $\ii k(\lambda-\lambda_0)(u^i+w_h)$
uses the physical trace of $u^i+w_h$. At contact points this trace
agrees with the lower-side value because the cutoff proxy has no jump
there. Since $\|\lambda-\lambda_0\|_{L^\infty(\Gamma)}\le C$, the same
$kL^2$ bound controls this term.
Lemma~\ref{lem:Rcurv} bounds the terms with $E$.
Proposition~\ref{prop:Rprop} and Lemma~\ref{lem:Rgrazing} bound the
propagating and evanescent parts of
$\mathcal T_{k,\lambda_0}^{\mathrm{flat}}q^{\rm tail}$, respectively.
Adding the estimate on $\widetilde\Gamma_h$ gives \eqref{eq:Rfullres}.
\end{proof}

The exact far-field formula for the proxy gives
\[
 w_{h}^\infty(\widehat x)=\ii k\gamma_ke^{-\ii k\widehat x\cdot y_0}
 \int_{-2h}^{2h}(\lambda_0-a+bf_\Gamma'(t))q_{h}(t)
 e^{-\ii k(bt+af_\Gamma(t))}\,dt,
\]
where $a=\widehat x\cdot\nu_0$ and $b=\widehat x\cdot\tau_0$. Adding and subtracting the full flat density gives three terms:
the truncated-density tail, the curved phase, and the tangential-normal
correction.  The first is bounded using
$\|q^{\rm tail}\|_{L^1}\le Ck^{-2}h^{-1}$.
For the phase term, $|f_\Gamma(t)|\le Ct^2$ and
$|q(t)|\le C(1+k|t|)^{-2}$ imply, uniformly in
$a\in[-1,1]$ and $b\in[-1,1]$,
\[
 \int_{|t|\le2h}|q(t)| |e^{-\ii ka f_\Gamma(t)}-1|\,dt \le C\int_0^{2h}(1+kt)^{-2} \min\{1,kt^2\}\,dt \le Ck^{-3/2}.
\]
Indeed, split the integral at $t=k^{-1}$ and $t=k^{-1/2}$;
the three pieces are respectively $O(k^{-2})$, $O(k^{-3/2})$,
and $O(k^{-3/2})$.  Multiplication by $k|\gamma_k|\asymp
k^{1/2}$ therefore gives an $O(k^{-1})$ far-field contribution.
Finally, $|f_\Gamma'|\le Ch$ and
$\|q_{h}\|_{L^1}\le Ck^{-1}$ give an
$O(k^{-1/2}h)$ contribution from the tangential-normal correction.
Consequently,
\[
 \|w_{h}^\infty-B\|_2
 \le C\big(k^{-3/2}h^{-1}+k^{-1}+k^{-1/2}h\big).
\]
At $h=c_hk^{-4/7}$ these terms are $O(k^{-13/14})$, $O(k^{-1})$
and $O(k^{-15/14})$. This bounds the proxy error in the proof of
Theorem~\ref{thm:physical-consistency}.

\section{Defocus and sampled tangent-model error}
\label{app:uniform-defocus}
The comparison in Appendix~\ref{app:robintech} extends uniformly to
$|ks|\le Z$ for fixed $Z>0$. The position searches in Step~2 use $Z=3$.
In this section, $s$ denotes the signed normal displacement of the focus
from the comparison boundary point, as specified below.

\subsection{Exact displaced tangent density}\label{app:defocus-density}
For the boundary point $y_0$ and its outward normal $\nu_0$, the focus
is $p=y_0+s\nu_0$ and $\zeta=ks$. In tangent coordinates
$x=y_0+t\tau_0+n\nu_0$, the incident field is
\begin{equation}\label{eq:defocus-incident}
 u^i_{k;p,\nu_0}(t,n)=\frac2\pi\int_{-\pi/2}^{\pi/2}
 \cos^2\theta\,e^{\ii\zeta\cos\theta}
 e^{\ii k(t\sin\theta-n\cos\theta)}\,d\theta.
\end{equation}
Consequently its trace and exact Robin density satisfy
\begin{align}
 \widehat f_{k,\zeta}(\xi)&=\frac{4\kappa(\xi)}{k^2}
 e^{\ii\zeta\kappa(\xi)/k}\mathbf1_{|\xi|<k},\notag\\
 \widehat q_{\zeta}(\xi)&=\frac8k
 \frac{1-(\xi/k)^2}{\sqrt{1-(\xi/k)^2}+\lambda_0}
 e^{\ii\zeta\sqrt{1-(\xi/k)^2}}\mathbf1_{|\xi|<k}.
 \label{eq:defocus-density}
\end{align}
The common phase preserves the lower-side branch of
\eqref{eq:exactflat} and the upper-side Robin trace \eqref{eq:Rflat-Robin}
for the displaced incidence. Define $q_{\zeta,L}(t)=\chi(t/L)q_\zeta(t)$
with the cutoff of Theorem~\ref{thm:tangent-far-field}. By the uniform
density decay proved in Lemma~\ref{lem:defocus-symbol}, for $kL\ge1$,
\[
 \sup_{|\zeta|\le Z}\|q_{\zeta,L}-q_\zeta\|_{L^1(\R)}
 \le C_Z\int_{|t|\ge L}(1+k|t|)^{-2}\dd t\le C_Z k^{-2}L^{-1}.
\]
The compactly supported auxiliary layers with density $q_{\zeta,L}$
have far fields $B_{\zeta,L}$ given by the same compact-support formula
as in the proof of Theorem~\ref{thm:tangent-far-field}. Let $B_\zeta$
be their uniform limit. Then
$\sup_{|\zeta|\le Z}\|B_{\zeta,L}-B_\zeta\|_{L^\infty(\mathbb S^1)}
\le C_Zk^{-3/2}L^{-1}$, using $k|\gamma_k|\asymp k^{1/2}$.
Here $L\to\infty$ at fixed $k$; the physical comparison below uses the
separate local cutoff length $h$. Substitution of $\xi=kb$ into the
limit formula gives the auxiliary template
\begin{align}
 B_{\zeta}(\widehat x;y_0,\nu_0)
 &=8\ii\gamma_k A_{\lambda_0}(a)e^{-\ii k\widehat x\cdot y_0}
                         e^{\ii\zeta|a|}\notag\\
 &=8\ii\gamma_k A_{\lambda_0}(a)e^{-\ii k\widehat x\cdot p}
                         e^{\ii(a+|a|)\zeta},\qquad
 a=\widehat x\cdot\nu_0.
 \label{eq:defocus-exact-pattern}
\end{align}
The last expression gives the template phase in \eqref{eq:vp-defocus}.
Its modulus is independent of $\zeta$, so \eqref{eq:norms} applies.

\subsection{Uniform endpoint and density estimates}
\begin{lemma}
\label{lem:defocus-symbol}
For fixed $Z>0$ and $-1<\eta<1$, let $W_{\lambda,\zeta}(\eta)=W_\lambda(\eta)
e^{\ii\zeta\sqrt{1-\eta^2}}$. Uniformly for $|\zeta|\le Z$ and
$\lambda\in\mathcal A_\lambda$, this symbol satisfies
\[
 |\partial_u^r W_{\lambda,\zeta}(\pm(1-u))|
 \le C_{Z,r}u^{1-r},\qquad 0<u<u_0,
\]
for every fixed integer $r\ge0$. Its first derivative has finite endpoint
limits, and its second derivative is uniformly integrable. These assertions
remain valid after any fixed number of $\lambda$ or $\zeta$ derivatives.
Hence Lemmas~\ref{lem:Rendpoint}, \ref{lem:Rtail} and \ref{lem:Rdens}
hold with $q$ replaced by $q_{\zeta}$ and constants
uniform for $|\zeta|\le Z$.
\end{lemma}
\begin{proof}
At either endpoint put $v(u)=\sqrt{u(2-u)}$. Then
\[
 W_{\lambda,\zeta}(\pm(1-u))
 =\frac{u(2-u)e^{\ii\zeta v(u)}}{\lambda+v(u)}
 =:v(u)^2 F_{\lambda,\zeta}(v(u)).
\]
The function $F_{\lambda,\zeta}(v)=e^{\ii\zeta v}/(\lambda+v)$
has uniformly bounded derivatives of every fixed order on the compact
range $0\le v\le1$, because $\Re\lambda\ge\lambda_*>0$.
Also $|v^{(r)}(u)|\le C_ru^{1/2-r}$. Taylor expansion in $v$ yields
\[
 W_{\lambda,\zeta}(\pm(1-u))
 =\frac{u(2-u)}{\lambda}+u^{3/2}G_{\lambda,\zeta}(\sqrt u),
\]
where $G$ has uniformly bounded derivatives on the fixed endpoint chart.
The polynomial first term has finite first derivative, while the second
has first derivative $O_Z(u^{1/2})$ and second derivative $O_Z(u^{-1/2})$.
Higher derivatives are $O_{Z,r}(u^{1-r})$; differentiating in the bounded
parameters preserves the same conclusions. Away from the endpoints all
symbol derivatives are uniformly bounded.

The dyadic oscillatory argument in Lemma~\ref{lem:Rendpoint} therefore
gives carriers $e^{\pm\ii kt}b_{\zeta,\pm}(t)$ with
$|\partial_t^j b_{\zeta,\pm}(t)|\le C_{Z,j}k^{-2}|t|^{-2-j}$.
The cutoff and integration-by-parts argument in Lemma~\ref{lem:Rtail}
gives the Fourier bound \eqref{eq:Rtail} for $(1-\zeta_h)q_\zeta$.
Finally two integrations by parts give $|q_{\zeta}^{(j)}(t)|
\le C_{Z,j}k^j(1+k|t|)^{-2}$ for $j=0,1,2$.
Integration and the flat hypersingular multiplier prove every bound in
Lemma~\ref{lem:Rdens}, with the same powers of $k$ and $h$.
\end{proof}

\subsection{Uniform physical comparison on the curved obstacle}
\begin{proposition}
\label{prop:defocus-physical}
Under the geometric and impedance hypotheses of
Theorem~\ref{thm:physical-consistency}, for $p=y_0+(\zeta/k)\nu_0$,
\[
 \sup_{|\zeta|\le Z}
 \|U(\cdot;p,\nu_0)
                  -B_{\zeta}(\cdot;y_0,\nu_0)\|_2
 \le C_Z k^{-9/14}.
\]
The relative error is at most $C_Z k^{-1/7}$.
\end{proposition}
\begin{proof}
Use the cutoff density $\zeta_h q_\zeta$ in the curved proxy
\eqref{eq:wRproxy}. For the displaced incidence, the upper-side
flat Robin trace \eqref{eq:Rflat-Robin} with $q_\zeta$ from
\eqref{eq:defocus-density} gives the decomposition \eqref{eq:Rseven}
on the near arc.

The angular estimate \eqref{eq:Rnear-incident} at focus $p$ gives
\[
 |\nabla^j u^i_{k;p,\nu_0}(x)|
 \le C_j k^j(1+k|x-p|)^{-1/2}
 \le C_{Z,j} k^j(1+k|x-y_0|)^{-1/2}.
\]
The second inequality follows from $k|p-y_0|\le Z$ and the triangle
inequality. This gives the bound for $\mathcal E_1$. Lemma~\ref{lem:defocus-symbol}
supplies the density norms for the layer terms $\mathcal E_2$--$\mathcal E_5$,
the decay for the finite-interval tail $\mathcal E_6$, and the proxy value
bound used with the Lipschitz impedance in $\mathcal E_7$. Hence
\eqref{eq:Rnear} holds uniformly in $\zeta$.

Equation~\eqref{eq:defocus-density} gives
$|\widehat q_\zeta|=|\widehat q|$ for the uncut density.
Lemma~\ref{lem:defocus-symbol} gives \eqref{eq:Rtail} for the tail
$(1-\zeta_h)q_\zeta$ uniformly in $\zeta$. The propagating and evanescent
estimates use that tail bound with the flat multiplier
\eqref{eq:T0symbol}. The off-arc source displacement uses the moments
$A_2\le C_Zk^{-2}h$ and $A_1\le C_Zk^{-2}\log(2+k)$, which follow from
the uniform density decay. The lower-side branch of
\eqref{eq:exactflat} for the displaced incidence and the contact-set
jump cancellation give \eqref{eq:Rfullres} for the displaced proxy.
Consequently
\[
 \sup_{|\zeta|\le Z}\|\mathfrak r_{\lambda,\zeta}\|_{L^2(\Gamma)}
 \le C_Z\mathfrak R(k,h).
\]
At $h=c_hk^{-4/7}$, the global residual is at most $C_Zk^{5/14}$
and \eqref{eq:enorm} gives $\|U-w_{h,\zeta}^\infty\|_2\le C_Zk^{-9/14}$.

The proxy far-field comparison uses the same pointwise density decay and
moments and thus remains
\[
 \sup_{\widehat x,\ |\zeta|\le Z}
 |w_{h,\zeta}^\infty-B_{\zeta}|
 \le C_Z(k^{-3/2}h^{-1}+k^{-1}+k^{-1/2}h).
\]
All three terms at the chosen $h$ are smaller than $k^{-9/14}$.
For the remaining compact frequency interval, the incident Robin data
are uniformly bounded for $|\zeta|\le Z$; the energy estimate
\eqref{eq:enorm} and the flat norm bound give the same estimate after
increasing $C_Z$. Adding the comparisons and dividing by
$\|B_{\zeta}\|_2\ge\sqrt{3/k}$ proves the assertion.
\end{proof}

\subsection{From continuous error to uniform receiving samples}
For a uniform receiving grid, set
$\|v\|_N^2=(2\pi/N)\sum_{\ell=1}^N|v_\ell|^2$.
\begin{lemma}
\label{lem:defocus-sampling}
Suppose $\Gamma\subset\overline{B(x_c,R)}$, $R>0$, and $w$ is outgoing
with $(\partial_\nu+\ii k\lambda)w=r\in L^2(\Gamma)$.
On an even uniform receiving grid with $N\ge4kR+4$, for $k\ge k_0>0$,
\[
 \|w^\infty|_N\|_N\le C\|r\|_{L^2(\Gamma)}/k.
\]
The constant depends on the fixed obstacle, $R,k_0$, and the impedance bounds.
\end{lemma}
\begin{proof}
For the dephased far field
$F(\varphi)=e^{\ii k\widehat x(\varphi)\cdot x_c}w^\infty(\widehat x(\varphi))$,
Green representation gives
\[
 F(\varphi)=-\gamma_k\int_\Gamma
 \{\partial_\nu w(y)+\ii k\widehat x(\varphi)\cdot\nu(y)w(y)\}
 e^{-\ii k\widehat x(\varphi)\cdot(y-x_c)}\,ds_y.
\]
The energy estimate \eqref{eq:enorm} bounds
$\|w|_\Gamma\|_{L^2(\Gamma)}\le C\|r\|_{L^2(\Gamma)}/k$.
The Robin condition then gives
$\|\partial_\nu w\|_{L^2(\Gamma)}\le C\|r\|_{L^2(\Gamma)}$.
The Fourier coefficients $F_n$ therefore satisfy
\[
 |F_n|\le Ck^{-1/2}\|r\|_2
 \max_{j\in\{n-1,n,n+1\}}\sup_{0\le t\le kR}|J_{|j|}(t)|.
\]
Here the shifted Bessel orders arise from the factor
$\widehat x\cdot\nu$. The elementary Poisson integral for integer-order
Bessel functions gives $|J_m(t)|\le(t/2)^m/m!$ for real $t\ge0$.
Using $m!\ge(m/e)^m$, for $|n|-1\ge2kR$ we obtain
$|F_n|\le Ck^{-1/2}\|r\|_2 q^{|n|-1}$, $q=e/4<1$.

Let $F^{\rm lo}$ contain the modes $|n|<N/2$. The angular modes of
$|F^{\rm lo}|^2$ have order strictly below $N$, so uniform quadrature
on the $N$ receiving directions gives
$\|F^{\rm lo}|_N\|_N=\|F^{\rm lo}\|_2\le\|F\|_2$.
The remaining Fourier series has sup norm at most
$Ck^{-1/2}\|r\|_2q^{N/2-1}$. Hence
\[
 \|F|_N\|_N\le\|F\|_2+
 Ck^{-1/2}\|r\|_2q^{N/2-1}\le C\|r\|_2/k.
\]
The last step uses $N\ge4kR+4$, fixed $R>0$ and the energy far-field bound.
Multiplication by the dephasing factor preserves both norms.
\end{proof}

Lemma~\ref{lem:defocus-sampling} applies to the scattered field minus
the boundary proxy. The pointwise proxy-to-template estimate then
gives Proposition~\ref{prop:defocus-physical} in the sampled norm
when $N\ge\max\{12,4kR+4\}$ is even. The discrete template norm bounds
$3/k$ and $6/k$ follow exactly from the antipodal fourth angular moment.
On other grids the analysis uses a separate bound for the sampled
model error.

\subsection{Effect of a normal mismatch}
The normalized Hann weight from \eqref{eq:misfocused} is proportional to
$(-d\cdot\mu)_+^2$, with a normalization independent of $\mu$.
This weight is Lipschitz in $\mu$, uniformly in $d$. The plane-wave
phase at focus $p$ changes by at most $k|p-p'|$. Integrating these
bounds gives an incident-field and scaled-gradient change of at most
$C(k|p-p'|+|\mu-\mu'|)$. Thus the difference of the scattered fields
has Robin datum bounded in $L^2(\Gamma)$ by
$Ck(k|p-p'|+|\mu-\mu'|)$. Equation~\eqref{eq:enorm} gives
\begin{equation}\label{eq:misfocus-transfer}
 \|U(\cdot;p,\mu)-U(\cdot;p',\mu')\|_2
 \le C\bigl(k|p-p'|+|\mu-\mu'|\bigr).
\end{equation}
The same bound holds in $\|\cdot\|_N$ under Lemma~\ref{lem:defocus-sampling}.

Suppose $y_0=p-sn\in\Gamma$, $|ks|\le Z$, and
$\delta_\nu=|n-\nu(y_0)|$. The aligned focus
$p_*=y_0+s\nu(y_0)$ obeys $k|p-p_*|\le Z\delta_\nu$. Thus changing
the incidence from $(p,n)$ to $(p_*,\nu(y_0))$ contributes at most
$C_Z\delta_\nu$. Both tangent templates are referenced to $y_0$.
Writing their phases as in the first line of \eqref{eq:defocus-exact-pattern},
the change from $\nu(y_0)$ to $n$ is bounded by
$C_Z k^{-1/2}\delta_\nu$ in either norm, since $A_\lambda(a)$ and
$e^{\ii\zeta|a|}$ are uniformly Lipschitz in $a$. Consequently, the
sampled field under continuous Hann incidence differs from the
tangent template with normal $n$ by at most
$C_Z(k^{-9/14}+\delta_\nu)$ under the above sampling condition.

\section{Analytic circle model and pair correction}\label{app:circle-details}
\subsection{Incident and receiving phases}
At synthesis pair $(p,n)$, a trial signed normal displacement $s$ and radius $R$
give the center $c=p-(R+s)n$. In the coordinates $x=c+\rho e(\theta)$,
the Jacobi--Anger identity \cite{ColtonKress2019} gives
\[
 u^i_M(c+\rho e(\theta))=
 \sum_{m\in\mathbb Z}\ii^m J_m(k\rho)e^{\ii m\theta}
 \sum_h w_h(n)e^{-\ii k(R+s)d_h\cdot n}e^{-\ii m\theta_h}.
\]
The factor $e^{-\ii k(R+s)d_h\cdot n}$ comes from expressing the fixed
incident field at the trial center $c$.
For each angular mode the scattered field is its incident coefficient
times $T_m(kR,\lambda)H_m^{(1)}(k\rho)$.
Applying $\partial_\rho+\ii k\lambda$ at $\rho=R$ gives
\eqref{eq:circle-modes}. The denominator cannot vanish for an
admissible impedance: such a zero would give a nonzero outgoing
homogeneous Robin solution, contradicting the energy identity.

For the bounded comparison circle, the radiating scattered field
has the standard uniform far-field expansion in coordinates centered
at $c$. Taking its $m$th angular Fourier coefficient at each radius
and then its far-field limit is therefore justified for each fixed
$m$. The fixed-order asymptotics
\[
 H_m^{(1)}(k\rho)=\sqrt{\frac2{\pi k\rho}}
 e^{\ii(k\rho-m\pi/2-\pi/4)}(1+O_m(\rho^{-1})),\qquad \rho\to\infty,
\]
identify that coefficient, with the factor $\ii^m$ canceling
$e^{-\ii m\pi/2}$. The far-field pattern is smooth in its angular
variable by the bounded-obstacle far-field representation, so its
Fourier series converges absolutely and uniformly to the pattern.
This proves the series representation without interchanging an
infinite Hankel sum with a large-radius limit.
Returning from center $c$ to global far-field coordinates contributes
$e^{-\ii k\widehat x\cdot c}$; dephasing at $p$ gives
$e^{\ii k\widehat x\cdot(p-c)}=e^{\ii(kR+ks)\widehat x\cdot n}$.
Together these identities prove \eqref{eq:circle-field}, including
both occurrences of $K+\zeta$.

\subsection{Pair elimination and analytic derivatives}
Let $v=(V_+,V_-)^T$ and $w=(W_+,W_-)^T\ne0$.
The standard least-squares projection identity \cite{Bjorck1996} gives
\[
 \min_{g\in\C}\|v-gw\|^2
 =\|v\|^2-\frac{|w^*v|^2}{\|w\|^2}
 =\frac{|V_+W_--V_-W_+|^2}{|W_+|^2+|W_-|^2}.
\]
Each pair has its own complex scalar. All pairs at this node share
the displacement and impedance.
For any real coordinate $h$ of the fit, the residual
$r=(V_+W_--V_-W_+)/(d\sqrt{E_j})$ uses
$d=\sqrt{|W_+|^2+|W_-|^2}$ and the fixed measured energy $E_j$. Its derivative is
\begin{equation}\label{eq:circle-residual-derivative}
 \partial_h r=
 \frac{V_+\partial_hW_--V_-\partial_hW_+}{d\sqrt{E_j}}
 -r\frac{\Re(\overline W_+\partial_hW_+
                   +\overline W_-\partial_hW_-)}{d^2}.
\end{equation}
For the incident factor in \eqref{eq:circle-modes},
$\partial_\zeta F_m=\sum_h(-\ii d_h\cdot n)w_h
e^{-\ii(K+\zeta)d_h\cdot n}e^{-\ii m\theta_h}$.
If $G_m=H_m^{(1)\prime}+\ii\lambda H_m^{(1)}$, the Bessel Wronskian
$J_mH_m^{(1)\prime}-J_m'H_m^{(1)}=2\ii/(\pi K)$ gives
\begin{equation}\label{eq:circle-mode-derivative}
 \partial_\lambda T_m=\frac2{\pi K G_m^2}.
\end{equation}
Both the incident coefficients and the receiving phase contribute to
$\partial_\zeta W$. For derivatives with respect to the impedance parameters,
$\partial_{\lambda_I}W=\ii\partial_{\lambda_R}W$.
These formulas give the real-stacked Jacobian for the circle fit.
Dropping the common factor $C_k$ from the model leaves $\Psi_j$
unchanged. In comparisons of the two fields we use its physical value
from \eqref{eq:circle-field}.

\subsection{Continuous and sampled obstacle-to-circle comparisons}
At a node $j\in\mathcal J_{\rm c}$, take the second-VP pair
$(p_j,n_j)=(p_j^{(2)},n_j^{(2)})$ and the circle radius $R_j=1/\kappa_j$
from \eqref{eq:circle-radius} and \eqref{eq:algorithm-curvature-screen}.
For the sampled comparison in Theorem~\ref{thm:circle-position},
suppose $\Gamma\subset\overline{B(x_c,R)}$, $R_j\in[R_-,R_+]$, and the
receiving grid is even and uniform with $N\ge\max\{12,4kR+4,4kR_++4\}$.
For the obstacle, Lemma~\ref{lem:defocus-sampling} controls the outgoing
field left after subtracting the boundary proxy, and the
proxy-to-template estimate is pointwise. The same argument at
wavenumber $kR_j$ applies to the rescaled circle. Translation multiplies
the far field by a factor of unit modulus, and the scaled bound is uniform
over $[R_-,R_+]$. The sampled normal perturbation follows from \eqref{eq:misfocus-transfer}
and the angular template difference.
This proves \eqref{eq:circle-comparison} in $\|\cdot\|_N$ for continuous
Hann incidence sampled on the receiving grid.

At the comparison parameter $\theta_j^*$ in
Theorem~\ref{thm:circle-position}, let $V_*$ and $W_*$ be the
continuous-incidence obstacle and circle far fields sampled on the
receiving grid and multiplied by $e^{\ii k\widehat x_\ell\cdot p_j}$.
For the $M$-direction incidence with weights
\eqref{eq:discreteweights}, let $V$ and $V_{\rm disc}$ be the dephased
obstacle columns synthesized from $\mathsf M^{\rm meas}$ and
$\mathsf M^{\rm exact}$, respectively. Let $W_M$ be the dephased
circle values given by the full series \eqref{eq:circle-field} for
that incidence. Let $W$ be the circle values used in
\eqref{eq:circle-pair-objective}, with the implemented modal truncation.
The circle values retain the physical factor $C_k$ of
\eqref{eq:circle-field} for the field comparison.
All six vectors use the same receiving grid and the same pairs
indexed by $I_j$. Below, $\|\cdot\|_N$ is restricted to these pairs
with weight $2\pi/N$ on each entry, so
$S_{E,j}=\|V\|_N=\sqrt{(2\pi/N)E_j}$.
Taking the scalar in each pairwise least-squares problem to be one
gives
\[
 \varepsilon_j\le \|V-W\|_N/S_{E,j}.
\]
The normalized measurement and discretization errors in
\eqref{eq:circle-residual-budget} are
\[
 \epsilon^{\rm c}_{{\rm data},j}=\|V-V_{\rm disc}\|_N/S_{E,j},\qquad
 \epsilon^{\rm c}_{{\rm disc},j}=
 (\|V_{\rm disc}-V_*\|_N+\|W-W_*\|_N)/S_{E,j}.
\]
The measurement perturbation is $V-V_{\rm disc}$, and the obstacle
incident-angle quadrature error is $V_{\rm disc}-V_*$. For the circle,
\[
 \|W-W_*\|_N\le \|W-W_M\|_N+\|W_M-W_*\|_N,
\]
where $W-W_M$ is the circle-series truncation error and $W_M-W_*$
is the circle incident-angle quadrature error. Apply the triangle
inequality to $V-W$ using $V_{\rm disc}$, $V_*$ and $W_*$.
Bounding $\|V_*-W_*\|_N$ by the sampled comparison and using
$S_{E,j}\ge\sqrt{c_E/k}$ gives \eqref{eq:circle-residual-budget}.

\section{Discrete reconstruction estimates}
\label{app:numerical-error-details}
The scan and Fourier estimates support Step~1. The classification,
VP and curvature estimates support Step~2. The re-synthesis and
spline estimates apply to Step~3.

\subsection{Reference scale for the algorithmic tolerances}
For grids with $N\ge M$, define the reference matrix
$\mathsf E_{\rm ref}=d_\delta[I_M\;0]^T$, where $I_M$ is the
$M\times M$ identity and the zero block supplies the remaining rows.
Its columns are orthogonal and have norm $d_\delta$, so
\[
 \|\mathsf E_{\rm ref}\|_{\rm F}=\delta\|\mathsf M^{\rm meas}\|_{\rm F},
 \qquad \|\mathsf E_{\rm ref}A\|_{\rm F}=d_\delta\|A\|_{\rm F}
\]
for any matrix $A$ with $M$ rows. In particular, the reference
column norm at a focus is $d_\delta\|\boldsymbol\alpha_{\rm syn}\|_2$.
The energy tolerance \eqref{eq:algorithm-energy-tolerance} uses
$c_{\rm noise}$ times the squared reference norm together with its
numerical floor.
The absolute tolerance \eqref{eq:amplitude-type-decision} uses $9/N$
times the weighted sum of the squared relative reference column norms.
The regularization parameter $\tau_{\rm reg}$ in \eqref{eq:spline-material-objective}
is $\sqrt{0.1}\,\|\mathsf E_{\rm ref}\widehat\alpha\|_{\rm F}/\|\widehat U\|_{\rm F}$.
For the synthesized far-field matrix $\widehat U=\mathsf M^{\rm meas}\widehat\alpha$,
\begin{equation}\label{eq:vp-new-synthesis-bound}
 \|\mathsf E^{\rm meas}\widehat\alpha\|_{\rm F}
 \le\|\mathsf E^{\rm meas}\|_{\rm F}\|\widehat\alpha\|_{\rm op}.
\end{equation}
Under the matrix-noise assumption \eqref{eq:setup-relative-matrix-noise},
\begin{equation}\label{eq:relative-synthesis-bound}
 \frac{\|\mathsf E^{\rm meas}\widehat\alpha\|_{\rm F}}{\|\widehat U\|_{\rm F}}
 \le \frac{\delta}{1-\delta}
       \frac{\|\mathsf M^{\rm meas}\|_{\rm F}\|\widehat\alpha\|_{\rm op}}
            {\|\widehat U\|_{\rm F}}.
\end{equation}

\subsection{Step 1. Indicator and scan errors}\label{app:indicator-details}
The sampled norm is the one in Section~\ref{sec:error-scans}.
\begin{lemma}\label{lem:normalized}
Let $V,\phi\ne0$ and suppose $\|U-V\|\le\epsilon\|V\|$ with
$0\le\epsilon\le1/4$. Then
\begin{equation}\label{eq:error-normalized-indicator}
 \left|\frac{|\langle U,\phi\rangle|^2}{\|U\|^2\|\phi\|^2}
       -\frac{|\langle V,\phi\rangle|^2}{\|V\|^2\|\phi\|^2}\right|
 \le4\epsilon,\qquad
 \left|\frac{|\langle U,\phi\rangle|}{\|U\|\|\phi\|}
       -\frac{|\langle V,\phi\rangle|}{\|V\|\|\phi\|}\right|
 \le2\epsilon.
\end{equation}
\end{lemma}
\begin{proof}
Set $u=U/\|U\|$, $v=V/\|V\|$, $\psi=\phi/\|\phi\|$.
The triangle inequality gives $\|u-v\|\le2\|U-V\|/\|V\|\le2\epsilon$.
By Cauchy--Schwarz and $|\langle u,\psi\rangle|,|\langle v,\psi\rangle|\le1$,
\[
 \bigl||\langle u,\psi\rangle|-|\langle v,\psi\rangle|\bigr|\le\|u-v\|,\qquad
 \bigl||\langle u,\psi\rangle|^2-|\langle v,\psi\rangle|^2\bigr|\le2\|u-v\|.
\]
\end{proof}

For the scan $z(s)$ in Section~\ref{sec:error-scans}, $s$ is its local
scan coordinate. Let
$V^0(\widehat x;z,-d_\beta)$ denote the tangent comparison field. For an aligned scan
$z(s)=y_0+(s-s_0)\nu_0$, $-d_\beta=\nu_0$, it equals $B_\xi$
from Theorem~\ref{thm:uniform-defocus}. The corresponding indicators are
\begin{equation}\label{eq:reference-scan-indicator}
 \mathcal I_F^0(z;\beta)=
 \frac{\left|\langle V^0(\cdot;z,-d_\beta),
                  e^{-\ii k\widehat x\cdot z}\rangle\right|^2}
 {2\pi\|V^0(\cdot;z,-d_\beta)\|^2},\qquad
 I_{\rm ref}(\xi)=\mathcal I_F^0(z(s_0+\xi/k);\beta).
\end{equation}
Thus $I_{\rm ref}$ is the tangent indicator restricted to the scan line.

For $s\in I$, define the receiver-grid vectors for the continuous,
discrete-synthesis, and tangent-line reference fields by
\[
\begin{aligned}
\mathbf U_N^{\rm cont}(s)
&=(U(\widehat x_\ell;z(s),-d_\beta))_{\ell=1}^N,\qquad
\mathbf U_N^{\rm disc}(s)
=\mathsf M^{\rm exact}\boldsymbol\alpha_{\rm syn}(z(s),-d_\beta),\\
\mathbf V_N^0(s)
&=(V^0(\widehat x_\ell;z(s),-d_\beta))_{\ell=1}^N.
\end{aligned}
\]
The measured indicator is $\mathcal I_{F,N}$ in
\eqref{eq:focused-boundary-discrete}. Replacing its field vector with
$\mathbf V_N^0$ gives the sampled tangent indicator $\mathcal I_{F,N}^0$.
Set
\begin{equation}\label{eq:scan-error-components}
\begin{aligned}
 \epsilon_{\rm mod}
 &=\sup_{s\in I}\|\mathbf U_N^{\rm cont}(s)-\mathbf V_N^0(s)\|_N,\\
 \epsilon_{\rm ang}
 &=\sup_{s\in I}\|\mathbf U_N^{\rm disc}(s)-\mathbf U_N^{\rm cont}(s)\|_N,\\
 \epsilon_{\rm rec}
 &=\sup_{s\in I}\left|\mathcal I_{F,N}^0(z(s);\beta)
                    -\mathcal I_F^0(z(s);\beta)\right|,\\
 \epsilon_{\rm total}
 &=\epsilon_{\rm mod}+\epsilon_{\rm ang}+e_{\rm mat}.
\end{aligned}
\end{equation}
Here $e_{\rm mat}$ is the synthesis-error bound in
\eqref{eq:error-raw-matrix-budget}. If $\|\mathbf V_N^0(s)\|_N\ge S_*>0$ on $I$
and $\epsilon_{\rm total}\le S_*/4$, the triangle inequality,
\eqref{eq:error-raw-matrix-budget} and Lemma~\ref{lem:normalized} give
\[
 \sup_{s\in I}\left|
 \mathcal I_{F,N}(z(s);\beta)-\mathcal I_{F,N}^0(z(s);\beta)
 \right|\le4\epsilon_{\rm total}/S_*.
\]
Adding $\epsilon_{\rm rec}$ and using $\xi=k(s-s_0)$ gives
\eqref{eq:error-scan-budget} on $I_\xi$.
For a normally aligned scan with $|k(s-s_0)|\le Z$, Theorem~\ref{thm:uniform-defocus} gives $\epsilon_{\rm mod}\le C_Zk^{-9/14}$ under the sampling condition in Lemma~\ref{lem:defocus-sampling}.

\subsection{Parallel-scan center stability}\label{app:parallel-center-proof}
\begin{proposition}
	\label{prop:parallel-center-stability}
	Suppose the measured and reference profiles share the same eligible
nodes on each parallel scan line and agree on which lines to discard
at endpoints. The comparison uses the maxima over these common
sets. Let $\epsilon_I$ be a uniform bound for the indicator differences
on all these sets.
Let $m_{v,j}^0$ be the reference line maxima and
$m_{\max}^0=\max_{v,j}m_{v,j}^0$. If
	\begin{equation}\label{eq:center-selection-margin}
		|m_{v,j}^0-\eta_{\rm c}m_{\max}^0|
		>(1+\eta_{\rm c})\epsilon_I
	\end{equation}
	for every compared line, the same lines are retained for both profiles.
	
	Suppose the matched peak locations are within $\delta_{\rm pk}$ of
each other. The peak estimate in Theorem~\ref{thm:scan-error} can be
applied to both profiles, with the refinement displacements included
when the peak locations are refined.
	
	Let $K_h$ and $K_0$ be the convex hulls of the measured and reference selected peaks, with centroids $z_{\rm c}$ and $c_0$, and padded radii $R_h$ and $R_0$. Let $\mathcal W$ be the search window and $D_{\mathcal W}=\operatorname{diam}\mathcal W$. If $|K_h|,|K_0|\ge A_*>0$, then
	\begin{equation}\label{eq:center-hull-error}
		\begin{gathered}
			d_{\rm H}(K_h,K_0)\le\delta_{\rm pk},\qquad
			|z_{\rm c}-c_0|\le
			\frac{D_{\mathcal W}}{A_*}
			(2\pi D_{\mathcal W}\delta_{\rm pk}+2\pi\delta_{\rm pk}^2),\\
			|R_h-R_0|\le\delta_{\rm pk}+|z_{\rm c}-c_0|.
		\end{gathered}
	\end{equation}
	If $c_0\in D$, then $z_{\rm c}\in D$ whenever the centroid error bound is smaller than $\operatorname{dist}(c_0,\partial D)$.
\end{proposition}

\begin{proof}
Each reference line maximum and the maximum over all lines change by at most
$\epsilon_I$. Hence each relative-level score changes by at most
$(1+\eta_{\rm c})\epsilon_I$, and
\eqref{eq:center-selection-margin} preserves the selected-line labels.
The matched-peak bound implies
$d_{\rm H}(K_h,K_0)\le\delta_{\rm pk}$.

For convex planar sets at Hausdorff distance at most $\delta_{\rm pk}$, the
parallel-body area formula gives
\[
 |K_h\mathbin\triangle K_0|
 \le (\operatorname{per}K_h+\operatorname{per}K_0)\delta_{\rm pk}
       +2\pi\delta_{\rm pk}^2.
\]
Since both hulls lie in $\operatorname{conv}\mathcal W$,
$\operatorname{per}K_h,\operatorname{per}K_0\le\pi D_{\mathcal W}$,
so
\[
 |K_h\mathbin\triangle K_0|
 \le 2\pi D_{\mathcal W}\delta_{\rm pk}+2\pi\delta_{\rm pk}^2.
\]
Using the centroid identity and $c_0\in K_0\subset\operatorname{conv}\mathcal W$,
\[
 |K_h|(z_{\rm c}-c_0)
 =\int_{K_h\setminus K_0}(x-c_0)\,dx
  -\int_{K_0\setminus K_h}(x-c_0)\,dx,
\]
which yields
\[
 |z_{\rm c}-c_0|
 \le\frac{D_{\mathcal W}}{A_*}
       |K_h\mathbin\triangle K_0|.
\]
This proves the centroid bound. The matched-peak bound and the
centroid displacement give the radius estimate. The interior assertion
follows from the distance of $c_0$ to $\partial D$.
\end{proof}

\subsection{Fourier geometry and regularity}

Let $q$ be a reconstructed node and choose $y=c+r(t)e(t)$ with
$|q-y|\le e_{\rm node}<r_*/2$. Write $q=c+\rho e(\widehat t)$.
Then $|\rho-r(t)|\le e_{\rm node}$ and $\rho>0$. The normalization
inequality gives $|e(\widehat t)-e(t)|\le2e_{\rm node}/r_*$.
For the shorter angular distance $d_{\mathbb T}$,
$d_{\mathbb T}(\widehat t,t)\le(\pi/2)|e(\widehat t)-e(t)|$.
Consequently
\[
 |\rho-r(\widehat t)|
 \le |\rho-r(t)|+\|r'\|_\infty d_{\mathbb T}(\widehat t,t)
 \le (1+\pi\|r'\|_\infty/r_*)e_{\rm node}.
\]
Periodic linear interpolation preserves this nodal bound in the
supremum norm. Interpolating the true radii adds at most
$\|r''\|_\infty h_\theta^2/8$ on each interval, including the one
across $2\pi$. This gives $\varepsilon_r$ in Lemma~\ref{lem:fit-normal}.

For $q_j$ and $\mu_j$ in \eqref{eq:algorithm-second-scan}, set
\[
 z_j(s)=q_j+s\mu_j.
\]
Let $d_\Gamma(x)$ be the signed distance to $\Gamma$, positive outside
$D$ and negative inside. In a tubular neighborhood of $\Gamma$, let
$\pi_\Gamma(x)$ denote the closest boundary point. The signed distance
satisfies $\nabla d_\Gamma(x)=\nu(\pi_\Gamma(x))$, so along the scan
within this neighborhood,
\[
 \frac{d}{ds}d_\Gamma(z_j(s))
 =\nu(\pi_\Gamma(z_j(s)))\cdot\mu_j.
\]
Thus a positive lower bound on this derivative keeps the scan direction
away from the tangent at the closest boundary point.

Suppose the scan interval contains $[-E_1/\sigma,E_1/\sigma]$ and
\[
 \frac{d}{ds}d_\Gamma(z_j(s))\ge\sigma>0,
 \qquad |s|\le E_1/\sigma.
\]
Since $q_j=y^{\rm rad}(t_j)$ and
$\|y^{\rm rad}-y\|_\infty\le E_1$,
\[
 |d_\Gamma(q_j)|=\operatorname{dist}(q_j,\Gamma)
 \le |y^{\rm rad}(t_j)-y(t_j)|\le E_1.
\]
Integrating the derivative bound in the positive and negative scan
directions gives
\[
 d_\Gamma(z_j(E_1/\sigma))\ge d_\Gamma(q_j)+E_1\ge0,\quad d_\Gamma(z_j(-E_1/\sigma))\le d_\Gamma(q_j)-E_1\le0.
\]
Continuity therefore gives an intersection $z_j(s_{0,j})\in\Gamma$
with $|s_{0,j}|\le E_1/\sigma$. The derivative bound also makes this
intersection unique within this local interval. More precisely,
\[
 |d_\Gamma(q_j)|
 =\left|\int_0^{s_{0,j}}\frac{d}{ds}d_\Gamma(z_j(s))\,ds\right|
 \ge\sigma|s_{0,j}|,
 \qquad
 |s_{0,j}|\le\frac{|d_\Gamma(q_j)|}{\sigma}
 \le\frac{E_1}{\sigma}.
\]

\begin{lemma}\label{lem:fourier-certificate}
Let $r(t)=\beta_0+\sum_{m=1}^{m_{\rm v}}
(\beta_{2m-1}\cos mt+\beta_{2m}\sin mt)$ and define
\[
 r_{\rm lb}=\beta_0-\sum_{m=1}^{m_{\rm v}}
 \sqrt{\beta_{2m-1}^2+\beta_{2m}^2}.
\]
If $r_{\rm lb}>0$, then $Y=z_{\rm c}+r(t)(\cos t,\sin t)$
is an embedded regular counterclockwise polar curve, and its outward
normal is $(r e-r'e^\perp)/\sqrt{r^2+(r')^2}$.
\end{lemma}
\begin{proof}
The triangle inequality gives $r(t)\ge r_{\rm lb}>0$; distinct polar
angles represent distinct points and the winding is one. Moreover,
\[
 Y'=r'e+re^\perp,\qquad |Y'|=\sqrt{r^2+(r')^2}\ge r_{\rm lb}>0,
 \qquad \nu_Y=\frac{re-r'e^\perp}{\sqrt{r^2+(r')^2}},
\]
where the last identity follows by clockwise rotation and normalization.
\end{proof}
When positive, this lower bound gives regularity and orientation of
the curves obtained after the two VP fits and the final circle-pair Fourier fit.
A sufficient condition for positive curvature is given below.

\begin{lemma}
\label{lem:holder-Fourier}
Let $\mathcal T_{m,N_\Gamma}f$ be formed by retaining modes $|n|\le m$ in the discrete
Fourier coefficients of $f$ on $N_\Gamma$ equally spaced nodes, with $1\le m<N_\Gamma/2$.
For $f\in C^{2,\alpha}(\mathbb T)$, $0<\alpha\le1$, and $q=0,1,2$,
\[
 \|\partial_t^q(\mathcal T_{m,N_\Gamma}f-f)\|_\infty
 \le C_\alpha\|f\|_{C^{2,\alpha}}m^{q-2-\alpha}\log(2+m).
\]
\end{lemma}
\begin{proof}
Write the sampled operator with kernel $N_\Gamma^{-1}D_m(t-t_j)$, where
$D_m(u)=\sum_{|n|\le m}e^{\ii nu}$. The finite geometric sum gives
$|D_m(u)|\le C\min(m,1/|u|)$ for $0<|u|\le\pi$, after reduction modulo
$2\pi$. At each $t$, grouping nodes by their circular distance from $t$
in intervals of length $2\pi/N_\Gamma$ bounds the sum of magnitudes divided by
$N_\Gamma$ by $C[m/N_\Gamma+\int_0^\pi\min(m,1/u)\dd u]$. Thus
$\|\mathcal T_{m,N_\Gamma}\|_{\infty\to\infty}\le C\log(2+m)$. Discrete orthogonality
implies reproduction of all trigonometric polynomials of degree $m$.

Simultaneous Jackson approximation on the circle
\cite{DeVoreLorentz1993} supplies a trigonometric polynomial $Q_m f$
of degree at most $m$ such that, for $q=0,1,2$,
\[
 \|\partial_t^q(Q_m f-f)\|_\infty
 \le C_\alpha\|f\|_{C^{2,\alpha}}m^{q-2-\alpha}.
\]

Finally $\mathcal T_{m,N_\Gamma}f-f=\mathcal T_{m,N_\Gamma}(f-Q_m f)+(Q_m f-f)$. For the first term
apply the sampled operator bound and Bernstein's inequality for
trigonometric polynomials \cite{DeVoreLorentz1993}. This combines the
standard Fourier approximation argument \cite{Trefethen2019} with the
sampled operator. For the second term use the preceding
derivative bound.
\end{proof}

\subsection{Step 2. Amplitude classification with finite optimization error}
Section~\ref{sec:error-amplitude} treats exact minimization, with
$R_{\rm amp}=d_R(f)^2$ and $C_{\rm amp}=d_C(f)^2$.
Let $\widehat R_{\rm amp},\widehat C_{\rm amp}$ denote the pooled squared residuals from
feasible numerical fits. Suppose their global optimization errors
satisfy
\[
 0\le\widehat R_{\rm amp}-R_{\rm amp}\le\omega_R,\qquad
 0\le\widehat C_{\rm amp}-C_{\rm amp}\le\omega_C,
 \qquad \omega_R,\omega_C\ge0.
\]
The computed relative reduction is
$\widehat G=(\widehat R_{\rm amp}-\widehat C_{\rm amp})/\widehat R_{\rm amp}$
for $\widehat R_{\rm amp}>0$
and $\widehat G=0$ otherwise.

For ideal tangent-model data with $d_C(f^\dagger)=0$ and
$\|f-f^\dagger\|\le\epsilon_A$, \eqref{eq:amplitude-margin} gives
\[
 \widehat R_{\rm amp}\ge R_{\rm amp}\ge L_R=(\Delta_R-\epsilon_A)_+^2,
 \qquad
 \widehat C_{\rm amp}\le C_{\rm amp}+\omega_C\le U_C:=\epsilon_A^2+\omega_C.
\]
Thus
\[
 L_R-U_C>\max\{\gamma_N,0.10L_R\}
\]
implies $L_R>0$, $\widehat R_{\rm amp}-\widehat C_{\rm amp}>\gamma_N$ and
$\widehat G\ge1-U_C/L_R>0.10$, so the numerical classification selects
the complex constraint.
For ideal real data, $d_R(f^\dagger)=0$ gives
\[
 \widehat R_{\rm amp}-\widehat C_{\rm amp}\le\widehat R_{\rm amp}
 \le R_{\rm amp}+\omega_R\le\epsilon_A^2+\omega_R.
\]
Therefore $\epsilon_A^2+\omega_R\le\gamma_N$ ensures selection of the
real constraint.

Lower bounds $\underline R_{\rm amp}\le R_{\rm amp}$ and
$\underline C_{\rm amp}\le C_{\rm amp}$
provide valid choices
\[
 \omega_R=\widehat R_{\rm amp}-\underline R_{\rm amp},\qquad
 \omega_C=\widehat C_{\rm amp}-\underline C_{\rm amp}.
\]
The classification concerns the whole impedance profile and allows
its imaginary part to vanish on portions of the boundary.

\subsection{Tangent position VP}
For nonzero columns $u,u^\dagger$, the reverse triangle inequality gives
\[
 \left\|\frac{u}{\|u\|_2}
             -\frac{u^\dagger}{\|u^\dagger\|_2}\right\|_2
 \le\frac{2\|u-u^\dagger\|_2}{\|u^\dagger\|_2}.
\]
The same estimate holds for the magnitude columns because
$\||u|-|u^\dagger|\|_2\le\|u-u^\dagger\|_2$.
In particular, if $U_j^\dagger$ is a nonzero ideal tangent column with
normalized magnitude $f_j^\dagger$ from Section~\ref{sec:error-amplitude},
one may take
\[
 \epsilon_A^2=4\sum_j \omega_j^{(0)}
 \frac{\|U_j^{(0)}-U_j^\dagger\|_2^2}{\|U_j^\dagger\|_2^2}.
\]
The comparison uses the same angular labels as the amplitude fit.

The next identities are the one-column complex form of standard VP
differentiation \cite{GolubPereyra1973,GolubPereyra2003}.
\begin{lemma}\label{lem:vp-jacobian}
For $v\ne0$, the minimizer of $\|f-cv\|_2^2$ over $c\in\C$ is
$c=v^*f/(v^*v)$. If $\theta_h$ is real, $r=f-cv$ and
$v_h=\partial_hv$, then
\begin{equation}\label{eq:vp-jacobian}
 \partial_hc=\frac{v_h^*r-cv^*v_h}{v^*v},\qquad
 \partial_hr=-cv_h-v\partial_hc
 =-c(I-P_v)v_h-v\frac{v_h^*r}{v^*v},\qquad
 P_v=\frac{vv^*}{v^*v}.
\end{equation}
For the tangent template,
\begin{equation}\label{eq:vp-template-derivatives}
 \partial_\zeta v=\ii(a+|a|)v,\qquad
 \partial_\lambda A_\lambda(a)=
 \begin{cases}2a^3/(\lambda+a)^2,&a>0,\\0,&a\le0,\end{cases}
 \qquad \partial_{\lambda_I}v=\ii\partial_{\lambda_R}v.
\end{equation}
\end{lemma}
\begin{proof}
Completing the square yields
\[
 \|f-cv\|_2^2=\|f\|_2^2-\frac{|v^*f|^2}{v^*v}
 +(v^*v)\left|c-\frac{v^*f}{v^*v}\right|^2.
\]
Hence $c=v^*f/(v^*v)$ and $v^*r=0$. Differentiating the quotient,
\[
 (v^*v)\partial_hc=v_h^*f-c(v_h^*v+v^*v_h)=v_h^*r-cv^*v_h.
\]
Then $\partial_hr=-cv_h-v\partial_hc$ gives \eqref{eq:vp-jacobian};
the residual term $v_h^*r$ need not vanish. Differentiating the phase
and the rational factor gives $\partial_\zeta v=\ii(a+|a|)v$ and
$\partial_\lambda A_\lambda(a)=2a^3/(\lambda+a)^2$ for $a>0$, zero
otherwise. Holomorphic dependence on $\lambda$ gives
$\partial_{\lambda_I}v=\ii\partial_{\lambda_R}v$.
\end{proof}

To bound the smallest singular value of the projected Jacobian, assume an even uniform antipodal receiving grid with $N\ge12$ and set
$a_\ell=\widehat x_\ell\cdot n$, where $n=n_j^{(r)}$ is the current normal.
For $\lambda\in\mathcal A_\lambda$
and $c\ne0$, the demodulated template in Section~\ref{sec:error-vp}
has the form $v=\sqrt{2\pi/N}\,v_{\rm raw}$, where
$v_{{\rm raw},\ell}=A_\lambda(a_\ell)e^{\ii(a_\ell+|a_\ell|)\zeta}$.
The projections onto the two vectors coincide, and scaling converts
the sampled norm into the Euclidean norm. Let $\sigma$ be the smallest singular value of the real-stacked
matrix $c(I-P_v)D_\theta v$. Put
$S_i=(2\pi/N)\sum_{a_\ell>0}a_\ell^{6+2i}$ for $i=0,1,2$,
$\overline a_2=S_1/S_0$ and $D_a=S_2-S_1^2/S_0$. Then
\begin{equation}\label{eq:defocus-information-lower}
 \sigma\ge\frac{\sqrt2|c|}{(\Lambda+1)^2}
 \left[\frac{S_0D_a}{D_a+S_0\{1+(\Lambda^2+\overline a_2)^2\}}\right]^{1/2}.
\end{equation}
Indeed, $w=Dv_{\rm raw}h$ vanishes on the negative semicircle. Antipodal
pairing and $|A_\lambda(a)|\le a^2$ give
$\|(I-P_{v_{\rm raw}})w\|_N\ge\|w\|_N/\sqrt2$. For a direction $h=(h_\zeta,h_R,h_I)$, write $h_\lambda=h_R+\ii h_I$.
Equation~\eqref{eq:vp-template-derivatives} gives
\[
 \|w\|_N^2\ge\frac4{(\Lambda+1)^4}
 \{S_0|h_\lambda+\ii(\lambda^2-\overline a_2)h_\zeta|^2+D_a h_\zeta^2\}.
\]
The coupled real two-dimensional block has determinant $S_0D_a$ and trace
$D_a+S_0\{1+|\lambda^2-\overline a_2|^2\}$. Its smaller eigenvalue is at least
determinant divided by trace; the third eigenvalue is $S_0$.
Since $|\lambda^2-\overline a_2|\le\Lambda^2+\overline a_2$, the bound follows.
Antipodal pairing replaces each positive-half moment by half the
corresponding full-grid moment. Uniform quadrature integrates the even
powers of $a$ up to degree ten exactly for $N\ge12$, giving
$S_0=5\pi/16$, $\overline a_2=7/8$ and $D_a=7\pi/1024$. The bound
is uniform in $N\ge12$ and normal orientation. The real-impedance branch
restricts the derivative columns and obeys the same lower bound.
Bounded template derivatives and the negative-half norm lower bound
likewise give a uniform derivative Lipschitz constant on the compact
scaled parameter chart, independently of $N$.

For a tangent VP round, let $p=p_j^{(r)}$, $n=n_j^{(r)}$,
$\alpha=\boldsymbol\alpha_{\rm syn}(p,n)$ and
$\beta_j=\|\mathsf M^{\rm meas}\alpha\|_N$.
The normalized measured-column error satisfies
\[
 \epsilon_{{\rm data},j}:=\|\mathsf E^{\rm meas}\alpha\|_N/\beta_j
 \le\sqrt{2\pi/N}\,\|\mathsf E^{\rm meas}\|_{\rm op}\|\alpha\|_2/\beta_j .
\]
The difference $\mathsf M^{\rm exact}\alpha-\mathbf U_N(p,n)$,
measured in $\|\cdot\|_N/\beta_j$, gives $\epsilon_{{\rm ang},j}$.
Here $\mathbf U_N(p,n)$ samples the obstacle far-field pattern for
continuous Hann illumination.
These are the normalized measurement and incident-angle terms in
\eqref{eq:setup-synthesized-error-decomposition}.

For the comparison parameter of Corollary~\ref{cor:vp-frequency},
$\epsilon_j=\|f-c^\dagger v(\theta^\dagger)\|_2$ with
$c^\dagger=8\ii\gamma_k/\beta_j$. The sampled comparison in
Appendix~\ref{app:uniform-defocus} and $\beta_j\asymp k^{-1/2}$ give
\begin{equation}\label{eq:defocus-normal-budget}
 \epsilon_j\le C_Z(k^{-1/7}+\sqrt{k}\,\delta_{\nu,j})
 +\epsilon_{{\rm data},j}+\epsilon_{{\rm ang},j}.
\end{equation}
Here $\delta_{\nu,j}$ is the normal mismatch at the comparison
intersection for the current round. Since $|c^\dagger|\asymp1$,
\eqref{eq:defocus-information-lower} yields the uniform singular-value
bound used in Corollary~\ref{cor:vp-frequency}.
If the selected real constraint excludes the true impedance,
Theorem~\ref{thm:vp-local} can use its real part as an admissible
comparison. The normalized defect then also includes the change of
template caused by that replacement.

In the complex branch the solver uses $q=(\zeta,r,u)$ with
$h(r)=\sqrt{\Lambda^2-r^2}>0$ in the interior chart. For
$\theta=(\zeta,\lambda_R,\lambda_I)$,
\begin{equation}\label{eq:vp-coordinate-transform}
 \theta=(\zeta,r,uh(r)),\qquad
 D_q\theta=
 \begin{pmatrix}
 1&0&0\\0&1&0\\0&-ur/h(r)&h(r)
 \end{pmatrix}=:T(q),\qquad J_q=J_\theta T(q).
\end{equation}
In the real branch the solver already uses $\theta$.
In the complex interior, $T(q)$ is invertible and preserves rank.
The conversion bound is $\sigma_{\min}(J_\theta)\ge
\sigma_{\min}(J_q)/\|T(q)\|_{\rm op}$ at the same point.
To compare a measured Jacobian at $\widehat\theta$ with
$DR_0(\theta^\dagger)$ in Theorem~\ref{thm:vp-local}, the change
has two terms, $-DP_v(\widehat\theta)e$ and
$DR_0(\widehat\theta)-DR_0(\theta^\dagger)$. Both terms contribute to
the perturbation bound for the smallest singular value.

\phantomsection\label{app:vp-anchor-floor}
With the demodulation above, let $f_-$ be the restriction of $f$ to
$a_\ell<0$, with nonzero template $u_-=\sqrt{2\pi/N}(a_\ell^2)_{a_\ell<0}$.
The corresponding projection coefficient and residual are
\[
 c_-^0=\frac{u_-^*f_-}{u_-^*u_-},\qquad
 d_-^2=\|f_--c_-^0u_-\|^2.
\]
Let $T$ act as the orthogonal projection onto
$\operatorname{span}_{\mathbb C}\{u_-\}$ on the negative semicircle
and as the identity on its complement. Every admissible displaced
template satisfies $Tv=v$, since $v_-=u_-$ for every position and
impedance parameter. Consequently, for every $c,s,\lambda$,
\begin{equation}\label{eq:vp-anchor-decomposition}
 \|f-cv(s,\lambda)\|^2=d_-^2+\|Tf-cv(s,\lambda)\|^2.
\end{equation}
This follows by orthogonality of $(I-T)f$ and the range of $T$.
Thus $d_-$ is a lower bound on the optimal residual for the fixed
data column. Each re-synthesized column has its own bound.

If $f=c^\dagger v^\dagger+e$, then $d_-=\|(I-T)e\|$. A known bound
$\eta_{\rm nd}$ on measurement and discretization errors therefore gives
the lower bound $(d_--\eta_{\rm nd})_+$ for the remaining template defect.

For attained residual $\rho$ and projected defect bound $\|Te\|\le\epsilon_T$,
write $\rho_T=(\rho^2-d_-^2)^{1/2}$. Since $P_vT=TP_v=P_v$,
$\rho_T$ is the attained residual for data $Tf$.
The unperturbed residual $R_0(\theta)$ and its derivatives lie in the
range of $T$, so its comparison-point Jacobian and singular value are
unchanged. Applying the proof of Theorem~\ref{thm:vp-local} after $T$ gives
\begin{equation}\label{eq:vp-reduced-bound}
 |\widehat s-s^\dagger|\le\frac{2(\rho_T+\epsilon_T)}{k\sigma}.
\end{equation}
Since $\|Te\|^2=\|e\|^2-d_-^2$, a full defect bound
$\|e\|\le\epsilon$ gives $\epsilon_T=\sqrt{\epsilon^2-d_-^2}$.
The objective in \eqref{eq:vp-anchor-decomposition} changes by the
additive constant $d_-^2$ under this reduction.

\subsection{Curvature of the Fourier fits and the circle cutoff}
The convex boundary has $\kappa_\Gamma\ge0$. The discrete screens in
Steps~2 and~3 use the signed curvature of the corresponding Fourier fit.

\begin{proposition}\label{prop:curvature-error}
Under the hypotheses of Lemma~\ref{lem:fit-normal}, set
\begin{equation}\label{eq:error-fit-second}
 D_{m,N_\Gamma}=A_{m,N_\Gamma}^{(2)}+
 \frac{m(m+1)(2m+1)}3\varepsilon_r.
\end{equation}
Then $\|\widehat r''-r''\|_\infty\le D_{m,N_\Gamma}$.
Let $\kappa_\Gamma(t)$ be the true curvature at $y(t)$ and
$\widehat\kappa(t)$ the curvature of the fitted polar curve.
On a bounded $C^2$ neighborhood with $\widehat r,r\ge r_*/2$,
\begin{equation}\label{eq:curvature-error}
 \|\widehat\kappa-\kappa_\Gamma\|_\infty
 \le C\bigl(E_{m,N_\Gamma}+T_{m,N_\Gamma}+D_{m,N_\Gamma}\bigr)=:\epsilon_\kappa.
\end{equation}
If the fitted curve lies in a tubular neighborhood of $\Gamma$, then
\begin{equation}\label{eq:curvature-closest-error}
 \sup_t|\widehat\kappa(t)-\kappa_\Gamma(\pi_\Gamma(\widehat y(t)))|
 \le\epsilon_\kappa+C E_{m,N_\Gamma}^{\alpha},
\end{equation}
where $\pi_\Gamma$ is the closest-point projection and curvature on
$\Gamma$ is interpreted intrinsically.
\end{proposition}
\begin{proof}
As in Lemma~\ref{lem:fit-normal}, the retained error coefficients have
modulus at most $\varepsilon_r$. Thus
\[
 \|\widehat r''-r''\|_\infty\le A_{m,N_\Gamma}^{(2)}+\varepsilon_r\sum_{|n|\le m}n^2=D_{m,N_\Gamma}.
\]
The map $(r,p,q)\mapsto(r^2+2p^2-rq)/(r^2+p^2)^{3/2}$ has bounded first
derivatives on the stated neighborhood, giving \eqref{eq:curvature-error}.
The curvature $\kappa_\Gamma$ is $\alpha$-H\"older continuous on
$\Gamma$. The chord--arc bound controls its variation between
$y(t)$ and $\pi_\Gamma(\widehat y(t))$, giving
\[
 |\widehat\kappa(t)-\kappa_\Gamma(\pi_\Gamma(\widehat y(t)))|
 \le\epsilon_\kappa+C|\pi_\Gamma(\widehat y(t))-y(t)|^\alpha
 \le\epsilon_\kappa+C'E_{m,N_\Gamma}^\alpha.
\]
\end{proof}
At points where $\kappa_\Gamma\ge\kappa_{\rm loc}>0$ and
$\epsilon_\kappa\le\kappa_{\rm loc}/2$, this also gives
$|\widehat\kappa^{-1}-\kappa_\Gamma^{-1}|
\le2\epsilon_\kappa/\kappa_{\rm loc}^2$.
If
$\widehat\kappa(t)\le0$, convexity and
\eqref{eq:curvature-closest-error} imply
\[
 0\le\kappa_\Gamma(\pi_\Gamma(\widehat y(t)))
 \le\epsilon_\kappa+C E_{m,N_\Gamma}^{\alpha}.
\]

\begin{proposition}
\label{prop:curvature-screen-skip}
The sets $\mathcal J_{\rm c}$ and $\mathcal J_{\rm m}$ are the nodes
passing the curvature tests in Steps~2 and~3, respectively, with the
same cutoff $\kappa_{\min}>0$.
For $j\notin\mathcal J_{\rm c}$,
\[
 \operatorname{dist}(q_j^{\rm c},\Gamma)\le E^{(2)}.
\]
For $j\notin\mathcal J_{\rm m}$ and $\lambda_j^\dagger\in\mathcal K$,
$|\widetilde\lambda_j-\lambda_j^\dagger|=e_{0,j}\le b_j$, with
$b_j$ as in Lemma~\ref{thm:paired-material}.
The position bound applies to the input of the final Fourier fit,
and the impedance bound to the input of the spline fit.
\end{proposition}
\begin{proof}
By \eqref{eq:two-vp-fourier-bound}, for $j\notin\mathcal J_{\rm c}$,
$\operatorname{dist}(q_j^{\rm c},\Gamma)=\operatorname{dist}(p_j^{(2)},\Gamma)\le E^{(2)}$.
By \eqref{eq:paired-material-bound}, for $j\notin\mathcal J_{\rm m}$,
$|\widetilde\lambda_j-\lambda_j^\dagger|=|\lambda_j^{(0)}-\lambda_j^\dagger|=e_{0,j}\le b_j$.
\end{proof}

For a fitted polar curve, put
$G(t)=r(t)^2+2r'(t)^2-r(t)r''(t)$.
Its derivative is $G'=2rr'+3r'r''-rr'''$. On a uniform grid of spacing
$h$, the inequality
$\min_jG(t_j)-(h/2)\|G'\|_\infty>0$ implies $G>0$ everywhere.
Coefficient sums bound the derivatives of the finite Fourier series.
Similarly $r\ge\beta_0-\sum_{m\ge1}\sqrt{\beta_{2m-1}^2+\beta_{2m}^2}$.

\subsection{Step 3. Re-synthesis and the antipodal reflection defect}
At node $j$, the comparison point is $y_j^\dagger=y(t_j)$, with
normal $\nu_j^\dagger=\nu(y_j^\dagger)$ and impedance
$\lambda_j^\dagger=\lambda(y_j^\dagger)$. Its synthesis vector and
exact-matrix column are
$\alpha^\dagger=\boldsymbol\alpha_{\rm syn}(y_j^\dagger,\nu_j^\dagger)$
and $U^\dagger=\mathsf M^{\rm exact}\alpha^\dagger$.
The measured column $\widehat U_j$ from Step~3 and the reference
column $U^\dagger$ use the receiving indices $\mathcal S_j$ and their
antipodal partners. On these pairs,
$a=\widehat x_\ell\cdot\widehat n_j$ and
$a^\dagger=\widehat x_\ell\cdot\nu_j^\dagger$. Write $V_\pm$ for
the paired values of $\widehat U_j$ dephased at $\widehat p_j$ in
\eqref{eq:vp-pairs} and $V_\pm^\dagger$ for the paired values of
$U^\dagger$ dephased at $y_j^\dagger$. Set
$\delta V_\pm=V_\pm-V_\pm^\dagger$. Form $D^\dagger,H^\dagger$ from
$V_\pm^\dagger$ and $a^\dagger$ by the same formula, and set
$m_j=H^\dagger-\lambda_j^\dagger D^\dagger$.
The term $m_j$ contains the tangent reflection-model and incident-angle
quadrature errors of the reference column $U^\dagger$. The normal
projection enters through $a-a^\dagger$. Substituting
$V_\pm=V_\pm^\dagger+\delta V_\pm$ into $H_j-\lambda_j^\dagger D_j$ gives
\begin{equation}\label{eq:reflection-defect-expansion}
 e_j=H_j-\lambda_j^\dagger D_j = m_j-(a+\lambda_j^\dagger)\delta V_+ -(a-\lambda_j^\dagger)\delta V_- -(a-a^\dagger)(V_+^\dagger+V_-^\dagger).
\end{equation}
All angular products are componentwise. For $|\lambda_j^\dagger|\le\Lambda$,
Lemma~\ref{thm:paired-material} therefore uses the bound
\[
 b_j\le\frac{\|m_j\|_2+(1+\Lambda)(\|\delta V_+\|_2+\|\delta V_-\|_2)
       +\epsilon_{\nu,\Gamma}\|V_+^\dagger+V_-^\dagger\|_2}{\sqrt{Q_j}} .
\]

Both re-synthesis and receiving dephasing depend on the final geometry.
For the coefficient vector, $\sum_h(-d_h\cdot n)_+^2=M/4$
on the even uniform incident grid, and $u\mapsto(u_+)^2$ is
$2$-Lipschitz on $[-1,1]$. It follows that
$\|w(n)-w(n')\|_2\le8|n-n'|/\sqrt M$. Together with $\|w(n)\|_2=\sqrt{3/M}$
and $|e^{\ii t}-e^{\ii t'}|\le|t-t'|$, this gives
\[
 \|\widehat\alpha_j-\alpha^\dagger\|_2
 \le (8\epsilon_{\nu,\Gamma}+\sqrt3\,kE_\Gamma)/\sqrt M .
\]
The synthesized column difference is the sum of the propagated
matrix perturbation and the contribution from the change in synthesis
weights,
\[
 \widehat U_j-U^\dagger=\mathsf E^{\rm meas}\widehat\alpha_j+
 \mathsf M^{\rm exact}(\widehat\alpha_j-\alpha^\dagger).
\]
For either sign the change in the receiving phase is bounded by
$kE_\Gamma$. Hence
\[
 \|\delta V_\pm\|_2\le
 \|\mathsf E^{\rm meas}\|_{\rm op}\|\widehat\alpha_j\|_2
 +\|\mathsf M^{\rm exact}\|_{\rm op}\|\widehat\alpha_j-\alpha^\dagger\|_2
 + kE_\Gamma\|U^\dagger\|_2 .
\]
The bound for $b_j$ uses the denominator $Q_j$ in the test
\eqref{eq:algorithm-pair-energy} and the receiving index set
$\mathcal S_j$ of Step~3.

For two nonzero-denominator data pairs $(D,H)$ and $(D',H')$, define
the local raw impedance scalars
$z=D^*H/\|D\|_2^2$, $z'=D'^*H'/\|D'\|_2^2$.
Set $r=H-zD$, $\Delta D=D'-D$ and $\Delta H=H'-H$. Then
\begin{equation}\label{eq:paired-data-stability}
 |\Pi_{\mathcal K}z'-\Pi_{\mathcal K}z|
 \le\frac{\|\Delta H\|_2+|z|\|\Delta D\|_2}{\|D'\|_2}
 +\frac{\|\Delta D\|_2\|r\|_2}{\|D'\|_2^2}.
\end{equation}

\begin{proof}
Least-squares orthogonality \cite{Bjorck1996} gives $D^*r=0$.
Direct subtraction yields
\[
 z'-z=\frac{D'^*(\Delta H-z\Delta D)+(\Delta D)^*r}
 {\|D'\|_2^2}.
\]
Cauchy--Schwarz and projection nonexpansiveness
\cite{BauschkeCombettes2017} prove \eqref{eq:paired-data-stability}.
\end{proof}

In Proposition~\ref{prop:circle-material-error}, the measured and
circle estimates $\lambda_j^{\rm raw}$ and $\mathcal P_j(\lambda_j^\dagger)$ are
unconstrained. The subtraction identity in the proof of
\eqref{eq:paired-data-stability} bounds their difference $d_j$ using
the two sets of paired columns. The circle map is smooth where the
paired denominator is positive. On a compact segment in that region
one may take $L_{b,j}=\sup\|D(\mathcal P_j-\mathrm{id})\|_{\rm op}$,
with derivatives in real coordinates.

\subsection{Conditioning and objective error of the impedance fit}
\begin{lemma}
\label{lem:spline-gap-certificate}
Let $F$ be the objective in \eqref{eq:spline-material-objective}, let
$\omega=(\omega_j)_{j=0}^{J-1}$ be the vector of normalized weights for the impedance fit, and put
$A=P^*\operatorname{diag}(\omega)P+(\tau_{\rm reg}^2/K_{\rm spl})L^*L$ and
$b=P^*\operatorname{diag}(\omega)\widetilde\lambda$.
For any admissible computed control $\widehat{\boldsymbol\eta}$, define
\begin{equation}\label{eq:spline-vi-certificate}
 \varepsilon_{\rm spl}^{\rm VI}=
 2\max_{\zeta\in\mathcal K^{K_{\rm spl}}}
 \Re\langle A\widehat{\boldsymbol\eta}-b,\widehat{\boldsymbol\eta}-\zeta\rangle.
\end{equation}
Then $0\le F(\widehat{\boldsymbol\eta})-\min_{\mathcal K^{K_{\rm spl}}}F\le\varepsilon_{\rm spl}^{\rm VI}$.
In particular $F(\widehat{\boldsymbol\eta})\le F(\boldsymbol\eta^\dagger)+\varepsilon_{\rm spl}^{\rm VI}$
for every admissible comparison control. If $J=qK_{\rm spl}$ with integer $q\ge1$,
$K_{\rm spl}\ge4$ and all weights positive, then
\[
 \sigma_{\min}(\operatorname{diag}(\sqrt\omega)P)
 \ge\frac{\sqrt{\min_j \omega_j}}3.
\]
\end{lemma}
\begin{proof}
The first-order convexity inequality \cite{BauschkeCombettes2017} gives
$F(\zeta)\ge F(\widehat{\boldsymbol\eta})+
2\Re\langle A\widehat{\boldsymbol\eta}-b,\zeta-\widehat{\boldsymbol\eta}\rangle$.
At an optimal $\zeta$, the resulting upper bound is at most
the maximum over the product prior. Each scalar linear minimization is explicit for a real interval
or for the complex half-disk. For the singular-value bound keep only
the rows at the impedance spline knots. Their real symmetric circulant matrix
has eigenvalues $2/3+(1/3)\cos(2\pi r/K_{\rm spl})\ge1/3$.
Weighting these rows by at least $\sqrt{\min_j \omega_j}$ and retaining
the other nonnegative squared row norms proves the claim.
\end{proof}

For the pullback approximant with $h=2\pi/K_{\rm spl}$, the controls
are $\eta_r^\dagger=\Pi_{\mathcal K}\ell(rh)$.
Projection nonexpansiveness \cite{BauschkeCombettes2017} and the support
radius $2h$ of the periodic B-spline basis \cite{deBoor2001} give
$\|\ell_{\boldsymbol\eta^\dagger}-\ell\|_\infty
\le2h\operatorname{Lip}(\ell)+
\sup_t\operatorname{dist}(\ell(t),\mathcal K)$.
Since $\sum_j\omega_j=1$, this also bounds the nodal approximation error $a$
in Proposition~\ref{prop:spline-error}.

\FloatBarrier

\Needspace{6\baselineskip}

\end{document}